\documentclass[11pt]{amsart}
\usepackage[margin=1.15in]{geometry}
\usepackage{amsmath,amssymb,amsfonts,amsthm,mathrsfs}
\usepackage[colorlinks=true,linkcolor=blue,citecolor=blue,urlcolor=black]{hyperref}
\newcommand{\R}{\mathbb{R}}
\newcommand{\Z}{\mathbb{Z}}
\newcommand{\Q}{\mathbb{Q}}
\newcommand{\E}{\mathbb{E}}
\newcommand{\Prob}{\mathbb{P}}
\newcommand{\Var}{\operatorname{Var}}
\newcommand{\Cov}{\operatorname{Cov}}
\newcommand{\dist}{\operatorname{dist}}
\newcommand{\dir}{\operatorname{dir}}
\newcommand{\hgt}{\operatorname{ht}}
\newcommand{\gap}{\operatorname{gap}}
\newcommand{\bal}{\operatorname{bal}}
\newcommand{\conv}{\operatorname{conv}}
\newcommand{\cl}{\overline}
\newcommand{\cD}{\mathcal{D}}
\newcommand{\cF}{\mathcal{F}}
\newcommand{\cG}{\mathcal{G}}
\newcommand{\cL}{\mathcal{L}}
\newcommand{\cM}{\mathcal{M}}
\newcommand{\cN}{\mathcal{N}}
\newcommand{\cP}{\mathcal{P}}
\newcommand{\cT}{\mathcal{T}}
\newcommand{\cU}{\mathcal{U}}
\newcommand{\cV}{\mathcal{V}}
\newcommand{\cW}{\mathcal{W}}
\newcommand{\sC}{\mathscr{C}}
\newcommand{\sD}{\mathsf{D}}
\newcommand{\sP}{\mathsf{P}}
\newcommand{\Dgm}{\mathsf{Dgm}}
\newcommand{\ent}{\mathsf{e}}
\newcommand{\hent}{\hat{\mathsf{e}}}

\newcommand{\btr}{\bar{\mathsf{t}}}
\newcommand{\wit}{\mathsf{w}}
\newcommand{\fW}{\mathfrak{W}}
\newcommand{\Av}{\mathrm{Av}}
\newcommand{\ctot}{c_{\mathrm{tot}}}
\newcommand{\cin}{c_{\mathrm{in}}}
\newcommand{\Nin}{N_{\mathrm{in}}}
\newcommand{\Nsp}{N_{\mathrm{split}}}
\newcommand{\Nd}{N^{\dagger}}
\newcommand{\Nb}{N^{\ast}}
\newcommand{\Wout}{W_{\infty}}
\newcommand{\Wle}{W_{\le Q}}
\newcommand{\Wgt}{W_{>Q}}
\newcommand{\Osh}{\Omega_{\mathrm{sh}}}
\newcommand{\Ofg}{\Omega_{\mathrm{fg}}}
\newcommand{\loc}{\mathrm{loc}}
\newcommand{\late}{\mathrm{late}}
\newcommand{\op}{\mathrm{op}}
\newcommand{\ang}[1]{|#1|_{\angle}}
\newcommand{\CA}[1]{(\mathrm{C}_{#1})}

\theoremstyle{plain}
\newtheorem{theorem}{Theorem}[section]
\newtheorem{lemma}[theorem]{Lemma}
\newtheorem{proposition}[theorem]{Proposition}
\newtheorem{corollary}[theorem]{Corollary}
\newtheorem{maintheorem}{Theorem}

\theoremstyle{definition}
\newtheorem{definition}[theorem]{Definition}

\numberwithin{equation}{section}

\begin{document}

\title[Holes of the planar Wiener sausage]{Strong laws for the holes of the planar Wiener sausage}
\author{Tristan Guillaume}
\address{Laboratoire Thema, CY Cergy Paris Universit\'e, 33 boulevard du Port, F-95011 Cergy-Pontoise Cedex, France}
\email{tristan.guillaume@cyu.fr}

\begin{abstract}
Let $N(\varepsilon)$ be the number of holes of the Wiener sausage of radius $\varepsilon$ about a planar Brownian path of unit duration, and $N^{>\kappa}(\varepsilon)$ the number of those that are not yet filled at the radius $\kappa\varepsilon$. We prove that $\varepsilon^{2}\log^{2}(1/\varepsilon)\,N^{>\kappa}(\varepsilon)$ converges almost surely and in $L^{1}$ to a deterministic profile $c(\kappa)$, uniformly in $\kappa\ge1$. The profile is explicit in terms of Werner's law for the shapes of the complementary components of the path. The case $\kappa=1$, a strong law of large numbers for the number of holes, is the difficult one. The births and the deaths of the holes as the radius varies form a diagram whose rescaling converges almost surely to a deterministic homogeneous measure. The intensity $L$ of the deaths is finite, the numbers of deaths and of births in a band of radii obey strong laws, and $c$ has the right derivative $-2L$ at $\kappa=1$. The proof controls the holes that die soon after their birth by finite-horizon estimates for two Brownian arms. A first-moment bound at each small radius, and an almost sure bound on the upper limit obtained by a localisation in time, extend the laws for $\kappa>1$ to the end point. At a fixed radius $r$, the number of holes of the sausage about a path of duration $T$, multiplied by $(\log T)^{2}/T$, converges in $L^{1}$ to $4c(1)/r^{2}$ as $T\to\infty$.
\end{abstract}

\maketitle

\section{Introduction}\label{s:intro}

\subsection{The problem}
Let $B$ be a standard planar Brownian motion, $K:=B[0,1]$ its trace up to time $1$ and $d:=\dist(\cdot,K)$. For $\varepsilon>0$ the \emph{Wiener sausage} of radius $\varepsilon$ is $K^{(\varepsilon)}:=\{d\le\varepsilon\}$. It is connected, and the bounded components of its complement are its holes: a \emph{hole at the level $\varepsilon$} is a bounded component $U$ of $\{d>\varepsilon\}$, and the number $N(\varepsilon)$ of these holes is, by Alexander duality, the first Betti number of the sausage for \v{C}ech cohomology with coefficients in a field. The \emph{depth} $M_{U}:=\max_{\cl U}d$ of a hole is the radius at which it has disappeared. For $\kappa\ge1$ let $N^{>\kappa}(\varepsilon)$ be the number of the holes at the level $\varepsilon$ of depth larger than $\kappa\varepsilon$, which are the holes not yet filled at the radius $\kappa\varepsilon$; so $N^{>1}=N$. We write
\[
\ell_{\varepsilon}:=\log(1/\varepsilon),\qquad b_{\varepsilon}:=\varepsilon^{2}\ell_{\varepsilon}^{2}.
\]
This paper determines the behaviour of $N^{>\kappa}(\varepsilon)$ as $\varepsilon\downarrow0$, almost surely, for all $\kappa\ge1$ at once. By Brownian scaling, the sausage of radius $r$ about $B[0,T]$ is, in law, the image of $K^{(r/\sqrt T)}$ under a dilation; so small radii at unit time correspond to a fixed radius and a long time.

The holes at a small level $\varepsilon$ are found in the \emph{cavities} of the path, the bounded components of $\R^{2}\setminus K$, and the leading contribution comes from the cavities of area of the order of $\varepsilon^{2}$. Two classical theorems describe the cavities. Le Gall \cite{LG91,LG92}, refining an estimate of Mountford \cite{Mo89}, proved that the number $M(u)$ of the cavities of area larger than $u$ satisfies $u\log^{2}(1/u)\,M(u)\to2\pi$ almost surely as $u\downarrow0$. Werner \cite{We94} proved that the shapes of the cavities, ranked by decreasing area and rescaled to unit area, are equidistributed according to a probability measure $\cL$ on a space of shapes: the empirical averages of every bounded measurable function of the shape converge almost surely to its integral under $\cL$. For a shape $\sigma$, with a representative $D_{\sigma}$ of unit area, let $D_{\sigma}(t):=\{z\in D_{\sigma}:\dist(z,\partial D_{\sigma})>t\}$ be its erosion at the depth $t$, $\ m(\sigma,t)$ the number of the components of $D_{\sigma}(t)$, and, for $t<s$, $\ R_{\sigma}(t,s)$ the number of those that meet $D_{\sigma}(s)$. By Le Gall's theorem the cavities of area about $\varepsilon^{2}/t^{2}$ have the intensity $\frac\pi2\,b_{\varepsilon}^{-1}\,2t\,dt$; such a cavity, rescaled to unit area, is eroded at the depth $t$; and by Werner's theorem the averages over these cavities of a bounded function of the shape are governed by $\cL$. This suggests that $b_{\varepsilon}N^{>\kappa}(\varepsilon)$ converges to
\begin{equation}\label{i:c}
\begin{aligned}
c(\kappa)&:=\frac\pi2\int\cL(d\sigma)\int_{0}^{\infty}2t\,R_{\sigma}(t,\kappa t)\,dt\qquad(\kappa>1),\\
\ctot=c(1)&:=\frac\pi2\int\cL(d\sigma)\int_{0}^{\infty}2t\,m(\sigma,t)\,dt .
\end{aligned}
\end{equation}
For $\kappa>1$ this heuristic can be made rigorous with moderate effort, because a hole of depth larger than $\kappa\varepsilon$ contains a disc of radius $(\kappa-1)\varepsilon$, which bounds the number of such holes in a cavity by its area. At the end point $\kappa=1$ there is no such bound: two almost tangent pieces of the path enclose holes of almost vanishing size. A cavity can contain many holes that are about to disappear, the finiteness of $\ctot$ is not clear, and the limit theorems for the shapes say nothing of a count that is not a bounded function of the shape. The end point is the subject of this paper.

Earlier results on the holes of the planar sausage concern a fixed radius, or counts restricted by area. Rataj, Spodarev and Meschenmoser \cite[Proposition~4.1]{RSM09} proved that the expected number of the holes is finite for every radius and every time. Honzl \cite[Theorem~2]{Ho14} extended Le Gall's law to the holes of area at least $u$ of the sausage of radius $\varepsilon$, uniformly for $\varepsilon<(u/\pi)^{b}$ with a fixed $b>\frac12$. In this range $u>\pi\varepsilon^{1/b}$ exceeds $\varepsilon^{2}$ by a power, and the number of these holes is at most the area of the convex hull of the path divided by $u$, which is $O(\varepsilon^{-1/b})$ almost surely: by Theorem~\ref{t:introA} below, they are a vanishing fraction of all the holes. Honzl \cite[p.~332]{Ho14} left open the small-radius asymptotic for the Euler characteristic $\chi$ of the sausage. Since $\chi(K^{(\varepsilon)})=1-N(\varepsilon)$, Theorem~\ref{t:introA} gives
\[
b_{\varepsilon}\,\chi\bigl(K^{(\varepsilon)}\bigr)\ \longrightarrow\ -\ctot\qquad\text{almost surely and in }L^{1}.
\]
The identity holds for \v{C}ech cohomology, because the sausage is connected and its cohomology vanishes above the degree $1$, by Alexander duality.

\subsection{Results}
\begin{maintheorem}[Uniform strong law]\label{t:introA}
The constant $\ctot$ is finite, the function $c$ is continuous on $[1,\infty)$, and there is an event of probability one on which
\[
\sup_{\kappa\ge1}\bigl|\,b_{\varepsilon}\,N^{>\kappa}(\varepsilon)-c(\kappa)\bigr|\ \longrightarrow\ 0\qquad\text{as }\varepsilon\downarrow0 .
\]
The supremum also tends to $0$ in $L^{1}$. In particular $b_{\varepsilon}N(\varepsilon)\to\ctot$ almost surely and in $L^{1}$; and for each fixed $\kappa>1$ the convergence holds in $L^{2}$.
\end{maintheorem}

The births and the deaths of the holes as the radius grows are recorded by the \emph{diagram of holes}: a multiset $\Dgm$ of points $(b,\delta)$, $0\le b<\delta$, the \emph{bars}, such that for every $u\ge0$ the holes at the level $u$ are in bijection with the bars with $b\le u<\delta$, the depth of a hole being the death $\delta$ of its bar (Lemma~\ref{l:dgm}). The bars born at the radius $0$ are the cavities, and their deaths are the inradii. The diagram is constructed directly from the components of the sets $\{d>u\}$, and the paper uses only this construction and the counting identity that it satisfies; no identification with a persistence diagram of the sausage filtration is needed or claimed. Let $\cD:=\{(\alpha,\beta):0\le\alpha<\beta<\infty\}$ and let $\xi_{\varepsilon}$ be the counting measure on $\cD$ of the points $(b/\varepsilon,\delta/\varepsilon)$, $(b,\delta)\in\Dgm$.

\begin{maintheorem}[The limit of the diagram; deaths and births]\label{t:introB}
There are a deterministic Radon measure $\mu$ on $\cD$ and a positive measure $\rho$ on $[0,1)$, of finite total mass $L$, with $\mu=\rho(dq)\,2\beta^{-3}d\beta$ in the coordinates $q=\alpha/\beta$ and $\beta$, such that on one event of probability one:
\begin{itemize}
\item[(i)] $b_{\varepsilon}\,\xi_{\varepsilon}\to\mu$ as $\varepsilon\downarrow0$, vaguely on the closed wedge $\overline{\cD}:=\{(\alpha,\beta):0\le\alpha\le\beta,\ \beta>0\}$, on which $\mu$ and $\xi_{\varepsilon}$ are regarded as measures that do not charge the diagonal; in particular vaguely on $\cD$;
\item[(ii)] for every $a>1$,
\begin{align*}
b_{\varepsilon}\,\#\{(b,\delta)\in\Dgm:\ \varepsilon<\delta\le a\varepsilon\}&\ \longrightarrow\ (1-a^{-2})\,L,\\
b_{\varepsilon}\,\#\{(b,\delta)\in\Dgm:\ \varepsilon<b\le a\varepsilon\}&\ \longrightarrow\ (1-a^{-2})\,(L-\ctot);
\end{align*}
\item[(iii)] for every $a>1$ and every $\theta\in(0,1)$ with $\rho(\{\theta\})=0$, $\ b_{\varepsilon}\,\#\{(b,\delta)\in\Dgm:\varepsilon<\delta\le a\varepsilon,\ b>\theta\delta\}\to(1-a^{-2})\,\rho((\theta,1))$.
\end{itemize}
For fixed $a$ and $\theta$ the convergences of (ii) and (iii) also hold in $L^{1}$. Moreover there is $s_{1}>0$ such that, almost surely, only finitely many bars have their birth or their death in any given compact interval of $(0,s_{1}]$, and $\E\sum_{\delta\le s_{1}}\delta^{2}<\infty$.
\end{maintheorem}

So $L$ is the intensity of the deaths, in the units in which $\ctot$ is the intensity of the holes, and $L-\ctot$ is that of the births at positive radii: a hole that is not a cavity is born when a hole splits, or when it is cut off from the unbounded component.

\begin{maintheorem}[The coefficients]\label{t:introC}
The measure $\rho$ has the atom $\rho(\{0\})=\cin=\frac\pi2\int G^{2}d\cL$ at $0$, and
\begin{gather*}
c(\kappa)=\int_{[0,1)}\bigl(\kappa^{-2}-q^{2}\bigr)_{+}\,\rho(dq)\quad(\kappa\ge1),\\
0<\cin\le\ctot\le L<\infty,\qquad L-\ctot=\int_{[0,1)}q^{2}\,\rho(dq).
\end{gather*}
There are absolute constants $C$ and $\theta_{0}<1$ with $\rho((\theta,1))\le C(1-\theta)^{1/6}$ for $\theta_{0}\le\theta<1$. For $\kappa>1$ and $h:=1-\kappa^{-2}$,
\[
\ctot\,h\ \le\ \ctot-c(\kappa)\ \le\ L\,h,\qquad0\ \le\ L\,h-\bigl(\ctot-c(\kappa)\bigr)\ \le\ C\,h^{7/6};
\]
in particular $c$ has the right derivative $-2L$ at $\kappa=1$. In terms of the bars $(B_{i},H_{i})$ of the erosion of a shape,
\[
c(\kappa)=\frac\pi2\int\cL(d\sigma)\sum_{i}\Bigl(\frac{H_{i}^{2}}{\kappa^{2}}-B_{i}^{2}\Bigr)_{+},\qquad L=\frac\pi2\int\cL(d\sigma)\sum_{i}H_{i}^{2};
\]
more generally, $\rho(E)=\frac\pi2\int\cL(d\sigma)\sum_{i}H_{i}^{2}\,\mathbf 1\{B_{i}/H_{i}\in E\}$ for every Borel set $E\subseteq[0,1)$.
\end{maintheorem}

The two inequalities $\cin\le\ctot\le L$ are strict or not together: each is strict if and only if $\rho((0,1))>0$, that is, if and only if bars are born at positive radii with a positive intensity. This is the case: it follows from a lower bound of \cite{GuII} for the expected number of the holes produced by the splitting of the cavities, as explained after Corollary~\ref{c:hosts}. The strictness is not used in the present paper, and we do not reprove it.

The end point is governed by the bars that die soon after their birth.

\begin{maintheorem}[Short-lived holes]\label{t:introD}
There are absolute constants $C$, $\theta_{0}<1$ and $\varepsilon_{0}>0$ such that, for $\theta_{0}\le\theta<1$ and $0<\varepsilon\le\varepsilon_{0}$,
\[
b_{\varepsilon}\,\E\Bigl[\#\bigl\{(b,\delta)\in\Dgm:\ \varepsilon<\delta\le2\varepsilon,\ b>\theta\,\delta\bigr\}\Bigr]\ \le\ C\,(1-\theta)^{1/6};
\]
and on one event of probability one, for every $\theta\in[\theta_{0},1)$,
\[
\limsup_{\varepsilon\downarrow0}\ b_{\varepsilon}\,\#\bigl\{(b,\delta)\in\Dgm:\ \varepsilon<\delta\le2\varepsilon,\ b>\theta\,\delta\bigr\}\ \le\ C\,(1-\theta)^{1/6}.
\]
\end{maintheorem}

These are two statements. The bound in mean holds at every radius $\varepsilon\le\varepsilon_{0}$, uniformly in $\theta$. The almost sure bound is on the upper limit as $\varepsilon\downarrow0$ along all real radii, on one event for all $\theta\in[\theta_{0},1)$. Both cover every relative lifetime $1-b/\delta$ below a fixed threshold, however short, with no remainder. The exponent $\frac16$ is not claimed to be optimal.

For $T>0$ and $r>0$ let $\beta_{1}^{T}(r)$ be the number of the holes of the Wiener sausage of radius $r$ about $B[0,T]$, and $\beta_{1}^{T,>\kappa}(r)$ the number of those of depth larger than $\kappa r$.

\begin{maintheorem}[Fixed radius, growing time]\label{t:introE}
For all $0<r_{0}<r_{1}<\infty$, as $T\to\infty$,
\[
\E\Bigl[\ \sup_{r_{0}\le r\le r_{1}}\ \sup_{\kappa\ge1}\ \Bigl|\frac{(\log T)^{2}}{T}\,\beta_{1}^{T,>\kappa}(r)-\frac{4\,c(\kappa)}{r^{2}}\Bigr|\ \Bigr]\ \longrightarrow\ 0 .
\]
In particular $(\log T)^{2}\,T^{-1}\,\E[\beta_{1}^{T}(r)]\to4\,\ctot/r^{2}$.
\end{maintheorem}

Theorem~\ref{t:introE} is a statement in mean. The strong law at unit time does not transfer to $T\to\infty$ along one path, because the traces $B[0,T]$ for different $T$ are not dilations of one another. Section~\ref{s:db} contains further consequences: the holes hosted by the unbounded component of $\R^{2}\setminus K$ are negligible, almost surely and in $L^{1}$; the holes produced by the splitting of the cavities have the normalised limit $\ctot-\cin$; and the holes hosted by the cavities of area at most $Q\varepsilon^{2}$ have a limit for every $Q$.

Theorem~\ref{t:introA} is Theorem~\ref{t:A}, with Theorem~\ref{t:gap}(a) for the convergence in $L^{2}$ at a fixed $\kappa>1$ and Theorem~\ref{t:rho}(b) for the finiteness of $\ctot$ and the continuity of $c$ at $1$. Theorem~\ref{t:introB} is Theorem~\ref{t:dgm}, Proposition~\ref{p:rho}, Theorem~\ref{t:rho}(b) for the finiteness of $L$, Theorems~\ref{t:crit}(a) and~\ref{t:D} for the convergence on the closed wedge, Theorem~\ref{t:db} and Corollary~\ref{c:finite}. Theorem~\ref{t:introC} is Proposition~\ref{p:rho}, Theorem~\ref{t:gap}(b),(c), Theorem~\ref{t:rho} and Proposition~\ref{p:shape}, with Proposition~\ref{p:inr} for the atom at $0$. Theorem~\ref{t:introD} is Theorems~\ref{t:mean} and~\ref{t:D}. Theorem~\ref{t:introE} is Corollary~\ref{c:time}.

\subsection{The method}\label{i:method}
The proof has two parts of different natures.

\emph{Away from the end point} (Sections~\ref{s:shell} and~\ref{s:fg}). For $\kappa>1$ the holes of depth larger than $\kappa\varepsilon$ in the cavities of area at most $Q\varepsilon^{2}$ are counted by the theorems of Le Gall and of Werner, through the erosion ranks of the shapes. The other hosts, the large cavities and the unbounded component, are removed without any estimate on Brownian paths near their boundary: a hole of depth larger than $\kappa\varepsilon$ contributes a fixed area to the \emph{shell} $\{\varepsilon<d\le\kappa\varepsilon\}$, the area of the shell is known to the second order by Le Gall's expansion of the area of the sausage \cite{LG90}, and the part of it that lies in the small cavities is given by the same two theorems. This gives the limits of the counts across a positive gap between two levels, hence the vague limit $\mu$ of the rescaled diagram on the compact subsets of $\cD$, which stay away from the diagonal, and the measure $\rho$.

\emph{At the end point} (Sections~\ref{s:crit} to~\ref{s:loc}). The diagram shows what the limits across a gap miss: the holes at the level $\varepsilon$ are the bars with $b\le\varepsilon<\delta$, a set that reaches the diagonal of the rescaled diagram, where the bars born shortly before the level $\varepsilon$ that die shortly after it may accumulate. One truncation shows that this is the only obstruction (Theorem~\ref{t:crit}): if the bars that die in $(\varepsilon,2\varepsilon]$ after a short relative lifetime are few, uniformly in $\varepsilon$, then the rescaled diagrams converge on the closed wedge $\{0\le\alpha\le\beta,\ \beta>0\}$, the diagonal included, and the end point, the deaths and the births in a band of radii follow. The strong law thus reduces to Theorem~\ref{t:introD}. Its proof has three steps.

\emph{(1) Geometry} (Section~\ref{s:geo}). A hole that dies soon after its birth is \emph{balanced}: at its deepest point, the points of the path at the least distance leave free an arc of directions that is almost a half-circle, so two of them are opposite up to an angle of the order of the square root of the relative lifetime. The maximality of the depth gives a third point of the path near the same circle. Around a deterministic time near the first visit to that circle, the path consists of two independent Brownian \emph{arms}; so the hole is detected, from the nodes of a fixed lattice near its deepest point, by the event that the two arms avoid a disc and visit three thin sectors just outside it. A hole that is long in one direction is seen in the same way from many nodes, and each of them is then counted with a small weight.

\emph{(2) Two prices} (Section~\ref{s:prices}). The probability of such an event is bounded by a product of an entrance factor, a transition factor for each passage from a sector to the next, and, for each arm of duration $T$, a factor $\lambda_{T}$ of the order of $1/\log(T/\varepsilon^{2})$ for not hitting the disc. The \emph{finite-horizon price} has no additive error and holds for every duration down to $64\,\varepsilon^{2}$: when a sector is visited close to the end of an arm, the arm is cut at a time in an interval that contains none of the selected times of visit, and its last part is read backwards. The \emph{late price} states that a visit to a sector after a time $\varsigma$ costs a further factor, at most $C(1+\log(T/\varsigma))\,\lambda_{\varsigma}^{2}$; it holds for $2^{12}\varepsilon^{2}\le\varsigma\le T$, also when $\varsigma$ is close to $T$, with an entrance factor increased by a term proportional to the height of the starting point, which is bounded at the nearby nodes and is removed at the others by a restart. Summed over the sectors, the nodes and the times, the first price gives the bound in mean of Theorem~\ref{t:introD}.

\emph{The exponent.} The exponent $\frac16$ comes from the choice between two descriptions of the third point according to the elongation of the hole, as follows. Consider the holes at a level $u$ that disappear between the levels $(1+q)u$ and $(1+2q)u$. The nodes form a lattice of mesh of the order of $qu$, so a root has of the order of $q^{-2}$ nodes within a distance of the order of $u$. At a node the two almost opposite points cost a factor of the order of $q\cdot q\cdot\sqrt q$: each lies in a sector of height of the order of $q$, and the second is opposite to the first up to an angle of the order of $\sqrt q$. A third point in a sector of height $h_{3}$, at an angular distance at least $\varphi$ from the first two, costs $h_{3}/\varphi$. Let the hole extend along its axis over $A$ times its margin. The third point is then found in one of two ways: at an angle of the order of $1/A$ and at a height of the order of $Aq$, the \emph{thick} description, or at an angle of the order of $Aq$ and at a height of the order of $q$, the \emph{thin} one (Lemma~\ref{l:third}); and the hole is seen from about $A$ nodes, each of which is counted with a weight of the order of $1/A$. So the weighted cost at a node is of the order of $q^{7/2}A$ in the thick description and of $q^{5/2}A^{-2}$ in the thin one. The two are equal at $A=q^{-1/3}$. With the thick description below this value and the thin one above it, the sum over the dyadic $A$ is of the order of $q^{2+7/6}$ (Lemma~\ref{l:list}), and the sum over the nodes and the roots gives a normalised mean of the order of $q^{7/6}$ at one level (Theorem~\ref{t:level}). Finally, a bar that dies in $(\varepsilon,2\varepsilon]$ after a relative lifetime of the order of $a$ is seen as such a hole, with $q$ of the order of $a$, at one of about $1/a$ levels of a grid (Proposition~\ref{p:grid}). The grid costs the factor $1/a$, and $a^{-1}\cdot a^{7/6}=a^{1/6}$, summed over the dyadic $a<2(1-\theta)$, is of the order of $(1-\theta)^{1/6}$. Either description alone would give at best the order of $q$ at one level, which the factor $1/a$ does not allow; this is why both are used, with the weights.

\emph{(3) Localisation in time} (Section~\ref{s:loc}). To pass from the mean to an almost sure bound we do not estimate the joint probability of two such events. An event of this kind depends on the path far in time from its root only through the avoidance of the disc and through visits to the sectors at those times. Such an event is contained in the union of a \emph{local} event, in which the arms are cut at a time $\varsigma$, and of a \emph{late} event, in which one of the sectors is visited only after the time $\varsigma$ (Lemma~\ref{l:loclate}). The local events give a majorant that is a sum over blocks of time of variables independent at distance three, for which a crude second moment of one block suffices. The late events are bounded by the late price: their normalised mean, of the order of $\log(1/\varsigma)/\ell_{\varepsilon}^{2}$, is summable along the radii $2^{-n}$ when $\varsigma$ is a power of $1/n$. So the almost sure bound rests on first-moment prices and on an elementary second moment for local blocks.

\subsection{Related work}\label{i:related}
\emph{The inputs.} The results on Brownian motion that this paper uses from outside are three: Le Gall's law for the areas of the cavities \cite{LG91,LG92}, Werner's law for their shapes \cite{We94}, and Le Gall's expansion of the area of the sausage \cite{LG90}; see Section~\ref{ss:inputs}. The measurability of the objects to which Werner's theorem is applied is proved in the supplement.

\emph{The cavities.} Beyond the two laws above, the geometry of the cavities is studied by Holden, Nacu, Peres and Salisbury \cite{HNPS19}, who compare their inradii and their outradii and show that, in a precise sense, most cavities are round. In the diagram of holes the cavities are the bars born at the radius $0$. The number $\Nin(\varepsilon)$ of the cavities of inradius larger than $\varepsilon$ obeys $b_{\varepsilon}\Nin(\varepsilon)\to\cin$ (Proposition~\ref{p:inr}); this gives the lower bound $\liminf b_{\varepsilon}N(\varepsilon)\ge\cin$ and the value of the limit of the diagram on the axis $\alpha=0$. The bars born at positive radii are components created by the erosion of a cavity, or cut off from the unbounded component, and they are the subject of Theorems~\ref{t:introB} to~\ref{t:introD}.

\emph{The outer holes and the splitting of the cavities.} In \cite{GuII} it is proved that the expected number of the holes hosted by the unbounded component is $O(\varepsilon^{-2+\theta})$ for some $\theta>0$, that the expected number of the holes produced by splitting is at least of the order of $b_{\varepsilon}^{-1}$, and that, for $0<a\le1$, the expected number of the bars that die between the radii $\varepsilon$ and $2\varepsilon$ after a relative lifetime smaller than $a$ is at least of the order of $\sqrt a\,b_{\varepsilon}^{-1}$. The proofs of the present paper do not use \cite{GuII}. The polynomial rate for the outer term is not reproved, and the lower bound for the splitting term is cited after Corollary~\ref{c:hosts}, for the strictness of the inequalities of Theorem~\ref{t:introC}; the lower bound for the short-lived bars is mentioned among the questions below.

\emph{Persistence.} Limit theorems for persistence diagrams of stationary point processes are due to Hiraoka, Shirai and Trinh \cite{HST18}. The setting here is different: one compact random set, at small scales, with a normalisation that carries the logarithm of the planar Brownian motion; the limit $\mu$ is homogeneous of degree $-2$, so its mass is infinite towards $\beta=0$, and the finiteness of its mass in a band of deaths $1<\beta<2$ up to the diagonal, that is, the finiteness of $L$, is part of what has to be proved. For real-valued continuous processes on an interval, filtered by their values, Perez \cite{Pe23} obtains the asymptotic number of the bars of length at least $\varepsilon$ as $\varepsilon\to0$.

\subsection{Questions}
The fluctuations of $N(\varepsilon)$ about $\ctot/b_{\varepsilon}$ and the rate of convergence in Theorem~\ref{t:introA} are open; so are the values of $\ctot$ and $L$, the best exponent in Theorem~\ref{t:introD} and the true behaviour of $\rho((\theta,1))$ as $\theta\uparrow1$, for which Theorem~\ref{t:introC} gives an upper bound only, and the almost sure behaviour of $\beta_{1}^{T}(r)$ as $T\to\infty$ at a fixed radius. For the bars of short lifetime, lower bounds of the order of $(1-\theta)^{1/2}$ are proved in \cite[Theorem~1.7 and Corollary~1.8]{GuII}, for the mean and the lower limit of the counts of Theorem~\ref{t:introD} and for $\rho((\theta,1))$; so the best exponent in Theorem~\ref{t:introD} lies between $\frac16$ and $\frac12$.

\subsection{Organisation}
Section~\ref{s:conv} contains the notation, the three inputs, the erosion ranks and the diagram of holes. Sections~\ref{s:shell} and~\ref{s:fg} prove the laws across a positive gap, the limit of the diagram and the properties of $\rho$. Section~\ref{s:crit} extends the convergence of the diagram to the diagonal, under a condition on the short-lived bars. Section~\ref{s:geo} is deterministic: balance, tubes, third points, and the pathwise domination of the short-lived bars by weighted counts of nodes. Section~\ref{s:prices} contains the estimates for Brownian arms. Section~\ref{s:first} proves the first part of Theorem~\ref{t:introD} and the finiteness of $L$, Section~\ref{s:loc} the second part and Theorem~\ref{t:introA}, and Section~\ref{s:db} the laws for the deaths and the births and the corollaries. The supplement, at the end, contains the proofs of the measurability statements, the facts on the cavities, and four deferred proofs. Throughout, $C$ denotes absolute constants whose value may change from line to line; numbered constants keep their value.

\section{Preliminaries}\label{s:conv}

\subsection{Notation}
$B$ is a standard planar Brownian motion, $K:=B[0,1]$, $d:=\dist(\cdot,K)$, $K^{(\varepsilon)}:=\{d\le\varepsilon\}$ and $V(\varepsilon):=|K^{(\varepsilon)}|$. Throughout, $\varepsilon\downarrow0$, through real values, is the radius for the unit-time path; the letter $r$ is kept for a fixed radius in the corollary on growing time horizons. We write $\ell=\ell_{\varepsilon}:=\log(1/\varepsilon)$, $\ell_{u}:=\log(1/u)$, $b_{\varepsilon}:=\varepsilon^{2}\ell_{\varepsilon}^{2}$ and $a_{\varepsilon}:=\pi/(2b_{\varepsilon})$. Discs $B(x,\rho)$ are open and $|\cdot|$ is planar Lebesgue measure. The components of $\R^{2}\setminus K$ are the unbounded one, $A_{\infty}$, and the \emph{cavities} $A_{1},A_{2},\dots$, ranked by nonincreasing area, with areas $L_{1}\ge L_{2}\ge\dots>0$ and shapes $\sigma_{i}$; $M(u):=\#\{i:L_{i}>u\}$, and $t_{i}:=\varepsilon/\sqrt{L_{i}}$. A \emph{hole at level $u\ge0$} is a bounded component $U$ of $\{d>u\}$; its \emph{depth} is $M_{U}:=\max_{\cl U}d>u$ and its \emph{host} is the component of $\R^{2}\setminus K$ that contains it. The holes at level $0$ are the cavities, and their depths are their inradii. $N(u)\in\{0,1,\dots\}\cup\{\infty\}$ is the number of holes at level $u$; its finiteness is not assumed. For $\kappa>1$, $Q>0$ and $0\le\alpha<\beta$:
\begin{align*}
N^{>\kappa}(\varepsilon)&:=\#\{U\text{ hole at level }\varepsilon:\ M_{U}>\kappa\varepsilon\},\\
N^{>\kappa}_{\le Q}(\varepsilon)&:=\#\{U\text{ counted by }N^{>\kappa}(\varepsilon),\text{ hosted by a cavity of area}\le Q\varepsilon^{2}\},\\
N(\varepsilon;\alpha,\beta)&:=\#\{U\text{ hole at level }\alpha\varepsilon:\ M_{U}>\beta\varepsilon\}.
\end{align*}
So $N(\varepsilon;\alpha,\beta)=N^{>\beta/\alpha}(\alpha\varepsilon)$ for $\alpha>0$, and $N(\varepsilon;0,\beta)=\Nin(\beta\varepsilon)$, the number of cavities of inradius larger than $\beta\varepsilon$.

\subsection{Inputs}\label{ss:inputs}
\begin{itemize}
\item[(I)] \emph{Le Gall's law for the areas of the cavities} \cite{LG91,LG92}, refining \cite{Mo89}: almost surely, $u\,\ell_{u}^{2}\,M(u)\to2\pi$ as $u\downarrow0$.
\item[(II)] \emph{Werner's law for the shapes} \cite[Th\'eor\`eme~14]{We94}. $\sC$ is the set of bounded simply connected open sets containing the origin, with the $\sigma$-field $\cT$ generated by the indicators of $\{R\subseteq C\}$, $R$ a closed rational rectangle; the set $\sC'$ of shapes is its quotient by translations and dilations, with the induced $\sigma$-field. There is a probability measure $\cL$ on $\sC'$ such that for every bounded measurable $H:\sC'\to\R$, almost surely $\frac1n\sum_{i\le n}H(\sigma_{i})\to\int H\,d\cL$. The null set may depend on $H$. Each shape $\sigma$ has a representative $D_{\sigma}$ of unit area, unique up to translation.
\item[(III)] \emph{Le Gall's expansion of the area of the sausage} \cite[Theorem~5.2]{LG90}: there is a square-integrable random variable $Z$ such that $\ell_{\varepsilon}^{2}\bigl(V(\varepsilon)-\pi/\ell_{\varepsilon}-Z/\ell_{\varepsilon}^{2}\bigr)\to0$ almost surely and in $L^{2}$. We write $\Omega_{\mathrm{III}}$ for the event where this holds. This is an expansion to the second order, and it is a different input from (I): the first-order asymptotic $V(\varepsilon)\sim\pi/\ell_{\varepsilon}$ does not give the area of a shell.
\end{itemize}
These three theorems are the results on Brownian motion that this paper uses from outside; beyond them it uses only standard topology and measure theory.

\smallskip
\noindent\emph{Two facts proved in this paper}, referred to by the labels (IV) and (V).
\begin{itemize}
\item[(IV)] \emph{The cavities} (Lemma~\ref{l:cav} of the supplement). The cavities are simply connected; for $y\in A_{i}$, $d(y)=\dist(y,\partial A_{i})$; two points lie in the same component of $\R^{2}\setminus K$ if and only if they are joined by a polygonal path with rational interior vertices at positive rational distance from $K$; the sets $\{(x,\omega):x\in A_{i}(\omega)\}$ and $\{(x,\omega):x\in A_{\infty}(\omega)\}$ are measurable, the ranked cavities are obtained from the cavities of the rational points by a measurable reindexing, the $L_{i}$ are random variables and the shapes $\sigma_{i}$ random elements of $\sC'$, defined for every outcome by the convention of Lemma~\ref{l:cav}(d) at the ranks beyond the number of the cavities, which is infinite almost surely; and Inputs (I) and (II) hold for the ranking used.
\item[(V)] \emph{The inradius law} (Proposition~\ref{p:inr}): $b_{\eta}\Nin(\eta)\to\cin:=\frac\pi2\int G^{2}\,d\cL\in(0,\frac12]$ almost surely as $\eta\downarrow0$, where $G(\sigma)$ is the inradius of $D_{\sigma}$. The almost sure proof uses Inputs (I) and (II); the convergence in $L^{2}$ follows from the positive-gap law of Theorem~\ref{t:gap}(a). The law is used only for the bars born at the radius $0$: the value of the rank function on the axis and the atom of the ratio measure.
\end{itemize}

\subsection{Erosions and ranks}
For a bounded open set $D$ and $t>0$ let $D(t):=\{z\in D:\dist(z,\partial D)>t\}$, an open set, nonincreasing in $t$; let $m_{D}(t)\in\{0,1,\dots\}\cup\{\infty\}$ be the number of its components; and for $0<t<s$ let
\[
R_{D}(t,s):=\#\bigl\{V\text{ component of }D(t):\ V\cap D(s)\ne\emptyset\bigr\},
\]
the number of the components of $D(t)$ that survive to the level $s$. For a shape, $R_{\sigma}:=R_{D_{\sigma}}$ and $m(\sigma,\cdot):=m_{D_{\sigma}}$; these do not depend on the representative, by the invariance under translations.

\begin{lemma}[Ranks]\label{l:ranks}
Let $D$ be a bounded open set and $0<t<s$.
\begin{itemize}
\item[(R1)] $R_{D}(t,s)\le|D|/(\pi(s-t)^{2})$; $R_{D}(t,s)$ is nondecreasing in $t$ and nonincreasing in $s$; it is invariant under translations of $D$, and $R_{\lambda D}(\lambda t,\lambda s)=R_{D}(t,s)$ for $\lambda>0$. If $|D|=1$ and $s\ge\pi^{-1/2}$, then $D(s)=\emptyset$ and $R_{D}(t,s)=0$. As $\kappa\downarrow1$, $R_{D}(t,\kappa t)\uparrow m_{D}(t)$.
\end{itemize}
\end{lemma}

\begin{proof}
Each component of $D(t)$ that meets $D(s)$ contains a point $z$ with $\dist(z,\partial D)>s$, hence the disc $B(z,s-t)\subseteq D(t)$, the distance to the boundary being $1$-Lipschitz; these discs are disjoint and contained in $D$. This gives the bound. Let $t<t'<s$. A component $V$ of $D(t)$ that meets $D(s)$ contains a component of $D(t')$ that meets $D(s)$, namely the one that contains a point of $V\cap D(s)$; distinct $V$ give distinct components. So $R_{D}(t,s)\le R_{D}(t',s)$. Monotonicity in $s$ and the invariances are clear. If $z\in D(s)$, then $B(z,\dist(z,\partial D))\subseteq D$ gives $|D|>\pi s^{2}$; so $D(s)=\emptyset$ if $|D|=1$ and $s\ge\pi^{-1/2}$. Finally, on the boundary of a component $V$ of $D(t)$ the distance to $\partial D$ is $t$, so $\sup_{V}\dist(\cdot,\partial D)>t$ and $V$ meets $D(\kappa t)$ for all $\kappa$ close to $1$.
\end{proof}

\begin{lemma}[Measurability and the rank identity]\label{l:rankfacts}
\begin{itemize}
\item[(R2)] For $0<u<s$, $\sigma\mapsto R_{\sigma}(u,s)$ is measurable on $\sC'$. The map $(\sigma,t,s)\mapsto R_{\sigma}(t,s)$ is measurable on $\sC'\times\{0<t<s\}$ for the product $\sigma$-field; hence so are $(\sigma,t)\mapsto R_{\sigma}(t,\kappa t)$, for $\kappa>1$, and $(\sigma,t)\mapsto m(\sigma,t)$ on $\sC'\times(0,\infty)$.
\item[(R3)] For $u\ge0$ the holes at level $u$ hosted by $A_{i}$ are the components of $A_{i}(u)$, with $A_{i}(0):=A_{i}$, and for $0<u<v$ the number of those of depth larger than $v$ is
\[
R_{A_{i}}(u,v)=R_{\sigma_{i}}\bigl(u/\sqrt{L_{i}},\,v/\sqrt{L_{i}}\bigr),
\]
a random variable. For $\kappa>1$, $Q>0$ and $\varepsilon>0$, the counts $N^{>\kappa}(\varepsilon)$ and $N^{>\kappa}_{\le Q}(\varepsilon)$, and the number of the holes counted by $N^{>\kappa}(\varepsilon)$ whose host is $A_{\infty}$, are random variables.
\end{itemize}
\end{lemma}

\begin{proof}[Proof of the identity in (R3)]
By (IV), $d=\dist(\cdot,\partial A_{i})$ on $A_{i}$, so $\{d>u\}\cap A_{i}=A_{i}(u)$, whose components are bounded components of $\{d>u\}$; and a hole $U$ hosted by $A_{i}$ has $M_{U}>v$ if and only if it meets $A_{i}(v)$. The set $L_{i}^{-1/2}(A_{i}-z)$, $z\in A_{i}$, is a representative of $\sigma_{i}$ of unit area, so the scaling of (R1) gives the formula. The measurability statements are proved in the supplement.
\end{proof}

\subsection{The diagram of holes}
The births and the deaths of the holes are defined directly, for an arbitrary compact set. Let $\cD:=\{(\alpha,\beta):0\le\alpha<\beta<\infty\}$.

\begin{lemma}[The diagram; property (D)]\label{l:dgm}
Let $A\subset\R^{2}$ be nonempty and compact, $f:=\dist(\cdot,A)$, and for $u\ge0$ let $\mathcal H_{u}$ be the set of the bounded components of $\{f>u\}$; the depth of $U\in\mathcal H_{u}$ is $\max_{\cl U}f$. There is a multiset $\Dgm(A)$ of points of $\cD$ such that, for every $u\ge0$, the elements of $\mathcal H_{u}$ are in bijection with the points $(b,\delta)$ of $\Dgm(A)$ with $b\le u<\delta$, the depth of a component being the coordinate $\delta$ of its point. In particular:
\begin{itemize}
\item[(D)] for all $0\le u<v$,\quad $\#\{(b,\delta)\in\Dgm(A):\ b\le u,\ \delta>v\}=\#\{U\in\mathcal H_{u}:\ \max_{\cl U}f>v\}<\infty$.
\end{itemize}
$\Dgm(A)$ has finitely many points in every compact subset of $\cD$, and it is the only multiset with this property that satisfies (D).
\end{lemma}

\begin{proof}
\emph{Selected points.} Let $U\in\mathcal H_{u}$. On $\partial U$, $f=u$, and $\cl U$ is compact; so $\max_{\cl U}f>u$ is attained in $U$, on a compact set, and we let $p(U)$ be the point of this set that is least in the lexicographic order. If $u<v<f(p(U))$, the component $U'$ of $\{f>v\}$ that contains $p(U)$ is contained in $U$, so it is bounded, its maximum is $f(p(U))$, and its maximisers are maximisers of $U$; hence $p(U')=p(U)$. Let $P$ be the set of the points $p(U)$, $U\in\mathcal H_{u}$, $u\ge0$. By the consistency just proved, each point of $P$ is selected at a rational level, and an open set has countably many components; so $P$ is countable.

\emph{Intervals.} For $p\in P$ let $\delta_{p}:=f(p)$ and let $I_{p}\subseteq[0,\delta_{p})$ be the set of the levels $u$ at which $p=p(U)$ for some $U\in\mathcal H_{u}$. By consistency, $u\in I_{p}$ and $u<v<\delta_{p}$ imply $v\in I_{p}$. Let $b_{p}:=\inf I_{p}<\delta_{p}$; we show that $b_{p}\in I_{p}$, so that $I_{p}=[b_{p},\delta_{p})$. Let $U$ be the component of $\{f>b_{p}\}$ that contains $p$. Suppose that $U$ is unbounded, and let $A\subseteq B(0,\varrho)$. Join $p$ inside $U$ by a compact path $\gamma$ to a point $z$ with $|z|>\varrho+\delta_{p}$. Then $\min_{\gamma}f>b_{p}$, and for every $v$ with $b_{p}<v<\min(\min_{\gamma}f,\delta_{p})$ the point $p$ is joined in $\{f>v\}$ to $z$, which lies in the connected unbounded set $\{|x|>\varrho+v\}\subseteq\{f>v\}$; so $p$ lies in the unbounded component of $\{f>v\}$, although $v\in I_{p}$. Hence $U$ is bounded. Suppose that $p\ne p(U)=:p'$. Then $f(p')>f(p)$, or $f(p')=f(p)$ and $p'$ precedes $p$. Join $p$ to $p'$ by a compact path in $U$; for $v>b_{p}$ close to $b_{p}$ the two points lie in one component $U_{v}$ of $\{f>v\}$, which is bounded because $U_{v}\subseteq U$, and $p(U_{v})\ne p$ because of $p'$; this contradicts $v\in I_{p}$. So $p=p(U)$ and $b_{p}\in I_{p}$, also when $b_{p}=0$.

\emph{The multiset.} Let $\Dgm(A)$ be the multiset of the points $(b_{p},\delta_{p})$, $p\in P$, with multiplicities. For $u\ge0$ the map $U\mapsto p(U)$ is injective on $\mathcal H_{u}$, distinct components being disjoint, and its image is $\{p\in P:u\in I_{p}\}=\{p:b_{p}\le u<\delta_{p}\}$; the depth of $U$ is $\delta_{p(U)}$. This is the bijection, and (D) follows. Finiteness: every bounded component of $\{f>u\}$ lies in $\cl B(0,\varrho+u)$, since the points outside this closed disc belong to the connected unbounded set $\{|x|>\varrho+u\}\subseteq\{f>u\}$. A component $U\in\mathcal H_{u}$ of depth larger than $v$ contains the disc $B(p(U),v-u)$; these discs are disjoint, and they lie in $B(0,\varrho+v)$. Every compact subset of $\cD$ is covered by finitely many sets $[0,u]\times(v,\infty)$ with $u<v$, which gives the local finiteness. Uniqueness: by (D) the numbers of points in the rectangles $(u_{1},u_{2}]\times(v_{1},v_{2}]$ and $[0,u_{2}]\times(v_{1},v_{2}]$, $u_{2}<v_{1}$, are determined, and these rectangles, with the empty set, form a $\pi$-system that generates the Borel sets of $\cD$.
\end{proof}

We write $\Dgm:=\Dgm(K)$. \emph{Throughout, the diagram of holes means this intrinsically constructed multiset of birth--death pairs $(b,\delta)$, with the end-point conventions specified by the rank identity (D).} A bar is alive at the levels $b\le u<\delta$; its \emph{lifetime} is $\delta-b$. Three remarks. (1) For $A=K$ and $u=0$, the right side of (D) is $\Nin(v)$: the bars born at $0$ are the cavities. (2) No level is exceptional, and the convention at a level where a hole splits or dies is a consequence of the construction. The number $N(u)=\#\{(b,\delta)\in\Dgm:b\le u<\delta\}$ may be infinite; only the counts across a positive gap are finite in general. By the uniqueness, the multiset does not depend on the rule that selects $p(U)$. (3) The construction applies in the same way to the erosions $D(t)$ of a bounded open set, with $f=\dist(\cdot,\partial D)$ on $D$; this gives the bars of a shape, used in Section~\ref{s:first}. By (D) and (R3), the numbers of points of $\Dgm$ in the rectangles with rational corners are random variables. These rectangles determine a locally finite measure on $\cD$ and generate the $\sigma$-field of the evaluations; so $\Dgm$ defines a random locally finite counting measure on $\cD$. The selected points $p(U)$ need not be chosen measurably.

\begin{lemma}[Joint measurability]\label{l:joint}
Let $\Pi$ be the counting measure of $\Dgm$, with multiplicities, and let $f:P\times\cD\to[0,\infty]$ be measurable, where $P$ is a measurable space of parameters. Then $(p,\omega)\mapsto\int_{\cD}f(p,x)\,\Pi_{\omega}(dx)$ is measurable on $P\times\Omega$. In particular the map
\[
(u,\kappa,\omega)\ \longmapsto\ N^{>\kappa}(u)=\Pi_{\omega}\bigl(\{(b,\delta):\ b\le u,\ \delta>\kappa u\}\bigr),\qquad u>0,\ \kappa\ge1,
\]
with $N^{>1}:=N$, is measurable, with values in $[0,\infty]$.
\end{lemma}

\begin{proof}
Let $\mathcal K_{n}$ be compact sets increasing to $\cD$. By Lemma~\ref{l:dgm}, $\Pi_{\omega}(\mathcal K_{n})<\infty$, and $\omega\mapsto\Pi_{\omega}(S)$ is measurable for every Borel set $S$, as just said; so $\Pi^{n}:=\Pi(\cdot\cap\mathcal K_{n})$ is a finite kernel from $\Omega$ to $\cD$. The class of the bounded measurable $f$ for which $(p,\omega)\mapsto\int f(p,x)\,\Pi^{n}_{\omega}(dx)$ is measurable contains the products $\mathbf 1_{E}(p)\mathbf 1_{S}(x)$ and is closed under linear combinations and bounded monotone limits; by the monotone class theorem it contains all the bounded measurable $f$. Let $n\to\infty$, and then truncate a general $f$, by monotone convergence. The formula for $N^{>\kappa}(u)$ is the bijection of Lemma~\ref{l:dgm}, and the indicator of $\{b\le u,\ \delta>\kappa u\}$ is a Borel function of $(u,\kappa,b,\delta)$.
\end{proof}

The lemma covers $\kappa=1$ and the levels at which the count is infinite. It is used in Section~\ref{s:db} for the suprema and the integrals over the radius.

\section{The shell decomposition by hosts}\label{s:shell}

In this section we compute how the area of a thin shell $\{s_{1}\varepsilon<d\le s_{2}\varepsilon\}$ around the path is shared between the hosts. The total is given by Input~(III). The part carried by the cavities of area at most $Q\varepsilon^{2}$ is a sum over these cavities of a bounded function of their shapes, to which Inputs~(I) and~(II) apply. The remainder, carried by the large cavities and by the unbounded component, is obtained by subtraction, and tends to $0$ as $Q\to\infty$. No Brownian estimate is used beyond the stated inputs. A hole whose depth exceeds its level by a fixed factor contains a disc inside the shell, so the persistent holes hosted by large cavities or by the unbounded component are negligible; this is what the fixed-gap laws of Section~\ref{s:fg} need.

\subsection{Shells and the collar profile}
For $0<s_{1}<s_{2}$, $Q>0$ and $\varepsilon>0$ let
\begin{gather*}
W(\varepsilon):=\bigl|\{s_{1}\varepsilon<d\le s_{2}\varepsilon\}\bigr|=V(s_{2}\varepsilon)-V(s_{1}\varepsilon),\\
W_{i}(\varepsilon):=\bigl|\{y\in A_{i}:\ s_{1}\varepsilon<d(y)\le s_{2}\varepsilon\}\bigr|,\\
\Wout(\varepsilon):=\bigl|\{y\in A_{\infty}:\ s_{1}\varepsilon<d(y)\le s_{2}\varepsilon\}\bigr|,\\
\Wle(\varepsilon):=\sum_{i:\,L_{i}\le Q\varepsilon^{2}}W_{i}(\varepsilon),\qquad
\Wgt(\varepsilon):=\sum_{i:\,L_{i}>Q\varepsilon^{2}}W_{i}(\varepsilon).
\end{gather*}
We write $W(\varepsilon;s_{1},s_{2})$, and so on, when the dependence matters. The shell is contained in $\R^{2}\setminus K$, so pathwise
\begin{equation}\label{e:split}
W(\varepsilon)\ =\ \Wout(\varepsilon)+\Wle(\varepsilon)+\Wgt(\varepsilon),
\end{equation}
with nonnegative terms. On $\Omega_{\mathrm{III}}$, for all $0<s_{1}<s_{2}$,
\begin{equation}\label{e:shell}
\ell_{\varepsilon}^{2}\,W(\varepsilon;s_{1},s_{2})\ \longrightarrow\ \pi\log(s_{2}/s_{1}),
\end{equation}
and the convergence also holds in $L^{2}$. Indeed $\ell_{s\varepsilon}=\ell_{\varepsilon}-\log s$, so $\pi/\ell_{s_{2}\varepsilon}-\pi/\ell_{s_{1}\varepsilon}=\pi\log(s_{2}/s_{1})/(\ell_{s_{1}\varepsilon}\ell_{s_{2}\varepsilon})$, while $\ell_{\varepsilon}^{2}Z(\ell_{s_{2}\varepsilon}^{-2}-\ell_{s_{1}\varepsilon}^{-2})\to0$ and the remainders of (III) at the radii $s_{j}\varepsilon$ are $o(\ell_{\varepsilon}^{-2})$, almost surely and in $L^{2}$.

For a nonempty bounded open set $D$ and $u\ge0$ let $\kappa_{D}(u):=|\{z\in D:\dist(z,\partial D)\le u\}|/|D|$, the fraction of $D$ within the distance $u$ of its boundary. For a shape let $\kappa(\sigma,u):=\kappa_{D_{\sigma}}(u)$, and define the \emph{collar profile} and its logarithmic integrals
\[
k(u):=\int\kappa(\sigma,u)\,\cL(d\sigma),\qquad
h_{Q}(s_{1},s_{2}):=\pi\int_{s_{1}Q^{-1/2}}^{s_{2}Q^{-1/2}}k(u)\,\frac{du}{u},
\]
for $u\ge0$, $0<s_{1}\le s_{2}$ and $Q>0$.

\begin{lemma}[The collar profile]\label{l:profile}
\begin{itemize}
\item[(i)] For every nonempty bounded open $D$, $\kappa_{D}$ is nondecreasing and continuous on $[0,\infty)$, $\kappa_{D}(0)=0$, and $\kappa_{D}(u)=1$ for $u\ge(|D|/\pi)^{1/2}$. For $\lambda>0$ and $z\in\R^{2}$, $\kappa_{\lambda D+z}(\lambda u)=\kappa_{D}(u)$.
\item[(ii)] For every $u\ge0$, $\kappa(\cdot,u)$ is measurable on $\sC'$. The function $k$ is nondecreasing and continuous on $[0,\infty)$, $k(0)=0$, and $k(u)=1$ for $u\ge\pi^{-1/2}$.
\item[(iii)] For $i\ge1$ and $v\ge0$, $|\{y\in A_{i}:d(y)\le v\}|=L_{i}\,\kappa(\sigma_{i},v/\sqrt{L_{i}})$. Hence
\begin{equation}\label{e:Wi}
W_{i}(\varepsilon)\ =\ L_{i}\,\bigl[\kappa(\sigma_{i},s_{2}t_{i})-\kappa(\sigma_{i},s_{1}t_{i})\bigr],\qquad W_{i}(\varepsilon)=0\ \text{ if }\ L_{i}\le\pi s_{1}^{2}\varepsilon^{2},
\end{equation}
and $W_{i}(\varepsilon)$, $\Wout(\varepsilon)$, $\Wle(\varepsilon)$, $\Wgt(\varepsilon)$ are random variables.
\item[(iv)] $0\le h_{Q}(s_{1},s_{2})\le\pi\log(s_{2}/s_{1})\,k(s_{2}Q^{-1/2})$; $h_{Q}$ is continuous in $(s_{1},s_{2},Q)$ and nonincreasing in $Q$; and $h_{Q}(s_{1},s_{2})\to0$ as $Q\to\infty$.
\end{itemize}
\end{lemma}

The proof is in the supplement; (i) uses that the level sets of a distance function are Lebesgue-null, and the measurability statements are routine. Only the convergence $k(u)\to0$ as $u\downarrow0$, which is dominated convergence, enters the truncation of the hosts. No rate of decay of the collar profile is needed, and neither is the integrability of $k(u)/u$ at $0$: the Frullani identity of Lemma~\ref{l:frullani} is truncated at $\tau=Q^{-1/2}>0$. This is what keeps the quantitative theory of the collars out of this paper.

\subsection{The shell in small hosts, in large hosts and in the outer host}
Let $\Omega_{0}$ be the intersection of the almost sure event of Input~(I) with those of Input~(II) for the countably many functions $\kappa(\cdot,u)$, $u\in\Q_{>0}$, and let $\Osh:=\Omega_{0}\cap\Omega_{\mathrm{III}}$. These events have probability one and do not depend on $s_{1}$, $s_{2}$ or $Q$.

\begin{theorem}[The shell in small hosts]\label{t:small}
On $\Omega_{0}$, for all real $0<s_{1}<s_{2}$ and $Q>0$,
\begin{align*}
\ell_{\varepsilon}^{2}\ \Wle(\varepsilon;s_{1},s_{2})\ \xrightarrow[\varepsilon\downarrow0]{}\ &\pi\int_{Q^{-1/2}}^{\infty}\bigl[k(s_{2}t)-k(s_{1}t)\bigr]\frac{dt}{t}\\
=\ &\pi\log(s_{2}/s_{1})-h_{Q}(s_{1},s_{2}).
\end{align*}
\end{theorem}

\begin{theorem}[Large hosts and the outer host]\label{t:large}
On $\Osh$, for all real $0<s_{1}<s_{2}$ and $Q>0$:
\begin{itemize}
\item[(a)] $\ell_{\varepsilon}^{2}\,\Wgt(\varepsilon;s_{1},s_{2})\to h_{Q}(s_{1},s_{2})$;
\item[(b)] $\ell_{\varepsilon}^{2}\,\Wout(\varepsilon;s_{1},s_{2})\to0$.
\end{itemize}
For fixed $(s_{1},s_{2},Q)$ the convergences of Theorem~\ref{t:small}, (a) and (b) also hold in $L^{2}$.
\end{theorem}

Thus, of the area $\pi\log(s_{2}/s_{1})\,\ell_{\varepsilon}^{-2}$ of the shell, the fraction carried by the cavities of area larger than $Q\varepsilon^{2}$ tends to $h_{Q}(s_{1},s_{2})/(\pi\log(s_{2}/s_{1}))\le k(s_{2}Q^{-1/2})$, and the unbounded component carries a vanishing fraction.

For $\kappa>1$ and $Q>0$ let $J_{Q,\kappa}(\varepsilon)$ be the number of holes $U$ at level $\varepsilon$ with $M_{U}>\kappa\varepsilon$ whose host is $A_{\infty}$ or a cavity of area larger than $Q\varepsilon^{2}$, and $J_{\infty,\kappa}(\varepsilon)$ the number of those whose host is $A_{\infty}$. Let
\[
d_{Q}(\kappa)\ :=\ \frac{4\,h_{Q}(1,\kappa)}{\pi(\kappa-1)^{2}}\ \le\ \frac{4\log\kappa}{(\kappa-1)^{2}}\,k\bigl(\kappa Q^{-1/2}\bigr).
\]

\begin{corollary}[Persistent holes in large hosts and in the outer host]\label{c:robust}
Pathwise, for all $\kappa>1$, $Q>0$ and $\varepsilon>0$,
\begin{equation}\label{e:packhost}
\begin{aligned}
J_{Q,\kappa}(\varepsilon)\ &\le\ \frac{4}{\pi(\kappa-1)^{2}\varepsilon^{2}}\,\bigl[\Wout+\Wgt\bigr](\varepsilon;1,\kappa),\\
N^{>\kappa}(\varepsilon)\ &\le\ \frac{4}{\pi(\kappa-1)^{2}\varepsilon^{2}}\,W(\varepsilon;1,\kappa),
\end{aligned}
\end{equation}
and the first inequality holds for $J_{\infty,\kappa}$ with $\Wout$ alone on the right. Consequently, on $\Osh$, for all $\kappa>1$ and $Q>0$,
\[
\limsup_{\varepsilon\downarrow0}\ b_{\varepsilon}\,J_{Q,\kappa}(\varepsilon)\ \le\ d_{Q}(\kappa)\ \xrightarrow[Q\to\infty]{}\ 0,\qquad b_{\varepsilon}\,J_{\infty,\kappa}(\varepsilon)\ \xrightarrow[\varepsilon\downarrow0]{}\ 0 ;
\]
for fixed $\kappa$ and $Q$, $\ \limsup_{\varepsilon\downarrow0}\|b_{\varepsilon}J_{Q,\kappa}(\varepsilon)\|_{L^{2}}\le d_{Q}(\kappa)$ and $\|b_{\varepsilon}J_{\infty,\kappa}(\varepsilon)\|_{L^{2}}\to0$; and $b_{\varepsilon}N^{>\kappa}(\varepsilon)$ is dominated by a family that converges, on $\Osh$ and in $L^{2}$, to $4\log\kappa/(\kappa-1)^{2}$.
\end{corollary}

\subsection{Proofs}

\begin{lemma}[Block averages]\label{l:block}
Fix an outcome at which Input~(I) holds, and let $(h_{i})_{i\ge1}$ be a bounded real sequence with $\frac1n\sum_{i\le n}h_{i}\to\bar h$. For $0<q<q'<\infty$ let $J(\varepsilon;q,q'):=\{i:q\le t_{i}<q'\}$. Then $\varepsilon^{2}/q'^{2}<L_{i}\le\varepsilon^{2}/q^{2}$ for $i\in J(\varepsilon;q,q')$, and
\[
\frac{1}{a_{\varepsilon}}\sum_{i\in J(\varepsilon;q,q')}h_{i}\ \xrightarrow[\varepsilon\downarrow0]{}\ \bigl(q'^{2}-q^{2}\bigr)\,\bar h .
\]
\end{lemma}

\begin{proof}
Since the $L_{i}$ are nonincreasing, $L_{i}>u$ if and only if $i\le M(u)$; so $J(\varepsilon;q,q')=\{i:M(\varepsilon^{2}/q^{2})<i\le M(\varepsilon^{2}/q'^{2})\}$. For fixed $q>0$ put $u:=\varepsilon^{2}/q^{2}$, so that $\ell_{u}=2\ell+2\log q$; by Input~(I),
\[
\frac{M(\varepsilon^{2}/q^{2})}{a_{\varepsilon}}\ =\ q^{2}\,\frac{4\ell^{2}}{\ell_{u}^{2}}\cdot\frac{u\,\ell_{u}^{2}\,M(u)}{2\pi}\ \longrightarrow\ q^{2}.
\]
Write $\sum_{i\le n}h_{i}=n\bar h+n\alpha_{n}$ with $\alpha_{n}\to0$, and $n_{1}:=M(\varepsilon^{2}/q^{2})$, $n_{2}:=M(\varepsilon^{2}/q'^{2})$, which tend to infinity. Then $\sum_{n_{1}<i\le n_{2}}h_{i}=(n_{2}-n_{1})\bar h+n_{2}\alpha_{n_{2}}-n_{1}\alpha_{n_{1}}$; divide by $a_{\varepsilon}$.
\end{proof}

\begin{lemma}[Truncated Frullani identity]\label{l:frullani}
For $c_{1},c_{2}>0$ and $\tau>0$,
\[
I(c_{1},c_{2};\tau)\ :=\ \int_{\tau}^{\infty}\bigl[k(c_{2}t)-k(c_{1}t)\bigr]\frac{dt}{t}\ =\ \log\frac{c_{2}}{c_{1}}-\int_{c_{1}\tau}^{c_{2}\tau}k(u)\,\frac{du}{u},
\]
the integrand on the left vanishing for $t\ge\pi^{-1/2}/\min(c_{1},c_{2})$; and $I$ is continuous in $(c_{1},c_{2},\tau)$.
\end{lemma}

\begin{proof}
Let $T\ge\pi^{-1/2}/\min(c_{1},c_{2})$, $T>\tau$. The integrand vanishes beyond $T$ by Lemma~\ref{l:profile}(ii), and the substitutions $u=c_{j}t$ give
\[
I(c_{1},c_{2};\tau)=\int_{c_{2}\tau}^{c_{2}T}k(u)\frac{du}{u}-\int_{c_{1}\tau}^{c_{1}T}k(u)\frac{du}{u}=\int_{c_{1}T}^{c_{2}T}k(u)\frac{du}{u}-\int_{c_{1}\tau}^{c_{2}\tau}k(u)\frac{du}{u}.
\]
Between $c_{1}T$ and $c_{2}T$, $k=1$, so the first integral is $\log(c_{2}/c_{1})$. Continuity follows from that of $k$.
\end{proof}

\begin{proof}[Proof of Theorem~\ref{t:small}]
\emph{Real levels.} Fix an outcome in $\Omega_{0}$. For real $u>0$ and rational $u'<u<u''$, the monotonicity of $\kappa(\sigma,\cdot)$ shows that the lower and upper limits of $\frac1n\sum_{i\le n}\kappa(\sigma_{i},u)$ lie between $k(u')$ and $k(u'')$, and $k$ is continuous. Hence $\frac1n\sum_{i\le n}\kappa(\sigma_{i},u)\to k(u)$ for every real $u>0$. Fix also $0<s_{1}<s_{2}$ and $Q>0$. The two expressions of the limit agree by Lemma~\ref{l:frullani} with $\tau=Q^{-1/2}$. If $Q\le\pi s_{1}^{2}$, then $\Wle(\varepsilon)=0$ by \eqref{e:Wi}, and $h_{Q}(s_{1},s_{2})=\pi\log(s_{2}/s_{1})$ because $k=1$ on the range of integration. Let $Q>\pi s_{1}^{2}$.

\emph{Level blocks.} Fix $\theta>0$ with $(1+\theta)^{2}\le s_{2}/s_{1}$, and put $q_{j}:=Q^{-1/2}(1+\theta)^{j}$, $J_{j}(\varepsilon):=J(\varepsilon;q_{j},q_{j+1})$ for $j\ge0$, and $j_{\max}:=\max\{j\ge0:s_{1}q_{j}<\pi^{-1/2}\}$. The condition $L_{i}\le Q\varepsilon^{2}$ is $t_{i}\ge q_{0}$, and $W_{i}(\varepsilon)=0$ if $t_{i}\ge q_{j_{\max}+1}$, by \eqref{e:Wi}. Hence $\Wle(\varepsilon)=\sum_{j=0}^{j_{\max}}\sum_{i\in J_{j}(\varepsilon)}W_{i}(\varepsilon)$, a sum over a fixed finite set of blocks. For $i\in J_{j}(\varepsilon)$, by the monotonicity of $\kappa(\sigma_{i},\cdot)$,
\begin{align*}
h^{-}_{i,j}:=\kappa(\sigma_{i},s_{2}q_{j})-\kappa(\sigma_{i},s_{1}q_{j+1})\ &\le\ \kappa(\sigma_{i},s_{2}t_{i})-\kappa(\sigma_{i},s_{1}t_{i})\\
&\le\ \kappa(\sigma_{i},s_{2}q_{j+1})-\kappa(\sigma_{i},s_{1}q_{j})=:h^{+}_{i,j},
\end{align*}
and $h^{-}_{i,j}\ge0$ because $s_{1}q_{j+1}\le s_{2}q_{j}$. The numbers $h^{\pm}_{i,j}$ are defined for all $i$ by fixed levels and lie in $[0,1]$; their Ces\`aro limits are $k(s_{2}q_{j})-k(s_{1}q_{j+1})$ and $k(s_{2}q_{j+1})-k(s_{1}q_{j})$. By \eqref{e:Wi}, the bounds on $L_{i}$ in Lemma~\ref{l:block} and $\varepsilon^{2}\ell^{2}=\pi/(2a_{\varepsilon})$,
\[
\frac{\pi}{2q_{j+1}^{2}}\cdot\frac{1}{a_{\varepsilon}}\sum_{i\in J_{j}(\varepsilon)}h^{-}_{i,j}
\ \le\ \ell^{2}\sum_{i\in J_{j}(\varepsilon)}W_{i}(\varepsilon)\ \le\
\frac{\pi}{2q_{j}^{2}}\cdot\frac{1}{a_{\varepsilon}}\sum_{i\in J_{j}(\varepsilon)}h^{+}_{i,j}.
\]
Lemma~\ref{l:block}, with $(q_{j+1}^{2}-q_{j}^{2})/q_{j+1}^{2}=1-(1+\theta)^{-2}$ and $(q_{j+1}^{2}-q_{j}^{2})/q_{j}^{2}=(1+\theta)^{2}-1$, gives
\begin{align}
\liminf_{\varepsilon\downarrow0}\ \ell^{2}\,\Wle(\varepsilon)\ &\ge\ \frac{\pi}{2}\bigl(1-(1+\theta)^{-2}\bigr)\sum_{j=0}^{j_{\max}}\bigl[k(s_{2}q_{j})-k(s_{1}q_{j+1})\bigr],\label{e:lower}\\
\limsup_{\varepsilon\downarrow0}\ \ell^{2}\,\Wle(\varepsilon)\ &\le\ \frac{\pi}{2}\bigl((1+\theta)^{2}-1\bigr)\sum_{j=0}^{j_{\max}}\bigl[k(s_{2}q_{j+1})-k(s_{1}q_{j})\bigr].\label{e:upper}
\end{align}

\emph{From the grid to the integral.} For $t\in[q_{j},q_{j+1}]$, $k(s_{2}q_{j+1})-k(s_{1}q_{j})\le k((1+\theta)s_{2}t)-k((1+\theta)^{-1}s_{1}t)$, a nonnegative function of $t>0$, and $\int_{q_{j}}^{q_{j+1}}\frac{dt}{t}=\log(1+\theta)$. So the sum in \eqref{e:upper} is at most $I((1+\theta)^{-1}s_{1},(1+\theta)s_{2};Q^{-1/2})/\log(1+\theta)$. In the other direction, $k(s_{2}q_{j})-k(s_{1}q_{j+1})\ge k((1+\theta)^{-1}s_{2}t)-k((1+\theta)s_{1}t)$ on $[q_{j},q_{j+1}]$, and the last function vanishes for $t\ge q_{j_{\max}+1}$, where $(1+\theta)^{-1}s_{2}t\ge(1+\theta)s_{1}t\ge\pi^{-1/2}$. So the sum in \eqref{e:lower} is at least $I((1+\theta)s_{1},(1+\theta)^{-1}s_{2};Q^{-1/2})/\log(1+\theta)$. Let $\theta\downarrow0$: the factors $(1-(1+\theta)^{-2})/\log(1+\theta)$ and $((1+\theta)^{2}-1)/\log(1+\theta)$ tend to $2$, and both values of $I$ tend to $I(s_{1},s_{2};Q^{-1/2})$ by Lemma~\ref{l:frullani}.
\end{proof}

\begin{proof}[Proof of Theorem~\ref{t:large}]
Fix an outcome in $\Osh$ and $0<s_{1}<s_{2}$, $Q>0$. By \eqref{e:split}, \eqref{e:shell} and Theorem~\ref{t:small},
\begin{equation}\label{e:sum}
\ell^{2}\bigl[\Wout(\varepsilon)+\Wgt(\varepsilon)\bigr]\ =\ \ell^{2}\,W(\varepsilon)-\ell^{2}\,\Wle(\varepsilon)\ \longrightarrow\ h_{Q}(s_{1},s_{2}).
\end{equation}
Both terms on the left are nonnegative, and $\Wout(\varepsilon)$ does not depend on $Q$. So the upper limit of $\ell^{2}\Wout(\varepsilon)$ is at most $h_{Q}(s_{1},s_{2})$ for every $Q>0$, and $h_{Q}(s_{1},s_{2})\to0$ as $Q\to\infty$ by Lemma~\ref{l:profile}(iv). This is (b), and (a) follows from \eqref{e:sum} and (b). For the convergence in $L^{2}$: each of $\ell^{2}\Wle$, $\ell^{2}\Wgt$, $\ell^{2}\Wout$ lies between $0$ and $\ell^{2}W$, which converges in $L^{2}$ by \eqref{e:shell}; so along any sequence $\varepsilon_{n}\downarrow0$ the squares of the three families are uniformly integrable, and they converge almost surely.
\end{proof}

\begin{proof}[Proof of Corollary~\ref{c:robust}]
Let $U$ be a hole at level $\varepsilon$ with $M_{U}>\kappa\varepsilon$, and $\mu:=\frac12(1+\kappa)\varepsilon$. On the boundary of $U$, $d=\varepsilon<\mu$, and $U$ contains a point with $d>\kappa\varepsilon>\mu$; being connected, $U$ contains a point $z_{U}$ with $d(z_{U})=\mu$. Since $d$ is $1$-Lipschitz, $\varepsilon<d<\kappa\varepsilon$ on the disc $B_{U}:=B(z_{U},\frac12(\kappa-1)\varepsilon)$; this disc is a connected subset of $\{d>\varepsilon\}$ that meets $U$, so $B_{U}\subseteq U$, and $B_{U}$ lies in the host of $U$. Distinct holes are disjoint, so the discs $B_{U}$ are disjoint, each of area $\frac14\pi(\kappa-1)^{2}\varepsilon^{2}$. Those of the holes counted by $N^{>\kappa}(\varepsilon)$ lie in the shell $\{\varepsilon<d\le\kappa\varepsilon\}$; those of the holes counted by $J_{Q,\kappa}(\varepsilon)$ lie in its intersection with $A_{\infty}$ and the cavities of area larger than $Q\varepsilon^{2}$, a set of area $[\Wout+\Wgt](\varepsilon;1,\kappa)$; and those counted by $J_{\infty,\kappa}(\varepsilon)$ in a set of area $\Wout(\varepsilon;1,\kappa)$. This gives \eqref{e:packhost}. Multiply by $b_{\varepsilon}=\varepsilon^{2}\ell^{2}$ and apply \eqref{e:sum}, Theorem~\ref{t:large} and \eqref{e:shell} with $(s_{1},s_{2})=(1,\kappa)$. The counts are random variables by (R3).
\end{proof}

\section{Fixed-gap laws and the limiting diagram}\label{s:fg}

We now prove the law of large numbers for the holes whose depth exceeds their level by a fixed factor $\kappa>1$. By (R3), the number of such holes hosted by the cavities of area at most $Q\varepsilon^{2}$ is a sum over these cavities of the two-level rank of their shapes, evaluated at a level that moves with the cavity; Inputs~(I) and~(II) give its limit, by the method of level blocks of Section~\ref{s:shell}. The other hosts are removed by Corollary~\ref{c:robust}. The limits at all pairs of levels are the values of a deterministic measure on rectangles, the limit of the rescaled diagram of holes; its homogeneity gives a measure $\rho$ on the ratios of births to deaths, in terms of which the limiting profile $c(\kappa)$ has a convex representation. The end point $\kappa=1$, the number of all holes, is not reached here: $c(\kappa)$ increases to a constant $\ctot\in(0,\infty]$ as $\kappa\downarrow1$, and at this stage we know neither that $\ctot$ is finite nor that it is the limit of $b_{\varepsilon}N(\varepsilon)$. Sections~\ref{s:crit} to~\ref{s:loc} are devoted to this.

\subsection{Statements}
Let $r(u,s):=\int R_{\sigma}(u,s)\,\cL(d\sigma)$ for $0<u<s$, and for $\kappa>1$ and $0<Q\le\infty$, with $\infty^{-1/2}:=0$,
\begin{gather*}
C(Q,\kappa):=\frac{\pi}{2}\int\cL(d\sigma)\int_{Q^{-1/2}}^{\infty}2t\,R_{\sigma}(t,\kappa t)\,dt,\qquad c(\kappa):=C(\infty,\kappa),\\
\ctot:=\frac{\pi}{2}\int\cL(d\sigma)\int_{0}^{\infty}2t\,m(\sigma,t)\,dt,
\end{gather*}
with values in $[0,\infty]$. The two-level rank $R_{\sigma}(t,s)$ is defined for $t<s$ only; on the diagonal the count $m(\sigma,t)$ of the components is used, and we put $c(1):=\ctot$ and $N^{>1}:=N$. By (R1), $c(1)$ is the monotone limit of $c(\kappa)$ as $\kappa\downarrow1$. Let $\Ofg$ be the intersection of $\Osh$ with the almost sure events of Input~(II) for the functions $R_{\cdot}(u,s)$, $u<s$ rational, which are bounded and measurable by (R1) and (R2), and for the indicators of $\{G>q\}$, $q>0$ rational, which are measurable by Lemma~\ref{l:cav}(f). It has probability one and depends on no parameter.

\begin{theorem}[Rank transfer in small hosts]\label{t:rank}
On $\Ofg$, for all real $\kappa>1$ and $Q>0$, $\ b_{\varepsilon}\,N^{>\kappa}_{\le Q}(\varepsilon)\to C(Q,\kappa)<\infty$ as $\varepsilon\downarrow0$.
\end{theorem}

\begin{theorem}[Holes at a fixed gap]\label{t:gap}
\begin{itemize}
\item[(a)] On $\Ofg$, for every real $\kappa>1$, $\ b_{\varepsilon}\,N^{>\kappa}(\varepsilon)\to c(\kappa)$ as $\varepsilon\downarrow0$, uniformly for $\kappa$ in compact subsets of $(1,\infty)$. For each fixed $\kappa$ the convergence also holds in $L^{2}$.
\item[(b)] $c$ is continuous and nonincreasing on $(1,\infty)$, and for all $\kappa>1$ and $Q>0$,
\[
\frac{\cin}{\kappa^{2}}\ \le\ c(\kappa)\ \le\ \frac{4\log\kappa}{(\kappa-1)^{2}},\qquad 0\ \le\ c(\kappa)-C(Q,\kappa)\ \le\ d_{Q}(\kappa).
\]
\item[(c)] $c(\kappa)\uparrow\ctot\in(0,\infty]$ as $\kappa\downarrow1$, and $\kappa^{2}c(\kappa)\downarrow\cin$ as $\kappa\to\infty$.
\end{itemize}
\end{theorem}

\begin{corollary}[The rank function]\label{c:two}
Let $F(\alpha,\beta):=\alpha^{-2}c(\beta/\alpha)$ for $0<\alpha<\beta$ and $F(0,\beta):=\cin/\beta^{2}$. Then $F$ is continuous on $\cD$, nondecreasing in $\alpha$, nonincreasing in $\beta$, $F(\lambda\alpha,\lambda\beta)=\lambda^{-2}F(\alpha,\beta)$, $F(\alpha,\beta)\to0$ as $\beta\to\infty$, and on $\Ofg$, for every $(\alpha,\beta)\in\cD$, $\ b_{\varepsilon}\,N(\varepsilon;\alpha,\beta)\to F(\alpha,\beta)$ as $\varepsilon\downarrow0$.
\end{corollary}

A \emph{rectangle} is a set $(\alpha_{1},\alpha_{2}]\times(\beta_{1},\beta_{2}]$ with $0<\alpha_{1}<\alpha_{2}<\beta_{1}<\beta_{2}$, or a set $[0,\alpha_{2}]\times(\beta_{1},\beta_{2}]$ with $0<\alpha_{2}<\beta_{1}<\beta_{2}$. Let $\xi_{\varepsilon}$ be the counting measure of the diagram of holes rescaled by $1/\varepsilon$, that is, of the points $(b/\varepsilon,\delta/\varepsilon)$, $(b,\delta)\in\Dgm$; it is a measure on $\cD$, finite on compact sets, and by Lemma~\ref{l:dgm}, $\xi_{\varepsilon}([0,\alpha]\times(\beta,\infty))=N(\varepsilon;\alpha,\beta)$ for all $(\alpha,\beta)\in\cD$.

\begin{theorem}[The limit of the diagram of holes]\label{t:dgm}
There is a unique Radon measure $\mu$ on $\cD$ with $\mu([0,\alpha]\times(\beta,\infty))=F(\alpha,\beta)$ for all $(\alpha,\beta)\in\cD$. It is deterministic and $\mu(\lambda B)=\lambda^{-2}\mu(B)$ for $\lambda>0$. On $\Ofg$, $\ b_{\varepsilon}\,\xi_{\varepsilon}\to\mu$ vaguely on $\cD$ as $\varepsilon\downarrow0$. The measure $\mu$ gives no mass to the lines $\{\alpha=\alpha_{0}\}$, $\alpha_{0}>0$, and $\{\beta=\beta_{0}\}$; $\ \mu(\{0\}\times(\beta,\infty))=\cin/\beta^{2}$; and $\mu(\{(\alpha',\beta'):\alpha'\le\alpha<\beta'\})=\ctot/\alpha^{2}$ for $\alpha>0$.
\end{theorem}

The axis $\{\alpha=0\}$ belongs to $\cD$ and carries the holes born at the radius $0$, which are the cavities. The last identity is a statement about $\mu$; that $\mu$ charges the set of the bars alive at a level with the mass that the count of the holes has in the limit is the content of the strong law. Likewise, vague convergence on $\cD$ concerns compact sets, which stay away from the diagonal: Theorem~\ref{t:dgm} gives no control of the bars close to the diagonal, and the finiteness of the births and deaths in a compact interval of radii is proved in Section~\ref{s:db}, not here.

\begin{proposition}[The ratio measure]\label{p:rho}
For a Borel set $E\subseteq[0,1)$ let $\rho(E):=\mu(\{(\alpha,\beta)\in\cD:\ \alpha/\beta\in E,\ \beta>1\})$. Then:
\begin{itemize}
\item[(i)] $\rho$ is a positive measure on $[0,1)$ with $\rho(\{0\})=\cin$, and $\rho([0,q])<\infty$ for every $q<1$: for $0<q<1$ and $1<\eta<1/q$,
\[
\rho([0,q])\ \le\ F(q\eta,1)\sum_{j\ge0}\eta^{-2j}.
\]
\item[(ii)] In the coordinates $q=\alpha/\beta$ and $\beta$, $\ \mu=\rho(dq)\,2\beta^{-3}d\beta$.
\item[(iii)] For every $\kappa>1$,
\[
c(\kappa)=\int_{[0,1)}\bigl(\kappa^{-2}-q^{2}\bigr)_{+}\,\rho(dq),\qquad\ctot=\int_{[0,1)}(1-q^{2})\,\rho(dq)\in(0,\infty].
\]
Hence $x\mapsto c(x^{-1/2})$ is convex on $(0,1)$, and $c$ is strictly decreasing: $c(\kappa_{1})-c(\kappa_{2})\ge\cin(\kappa_{1}^{-2}-\kappa_{2}^{-2})>0$ for $1<\kappa_{1}<\kappa_{2}$.
\end{itemize}
\end{proposition}

The total mass $L:=\rho([0,1))$ may be infinite at this stage; $L<\infty$, and with it $\ctot<\infty$, is proved in Section~\ref{s:first} from the estimate for balanced pockets. The local finiteness (i) uses no estimate on thin margins.

\begin{corollary}[For later use]\label{c:later}
On $\Ofg$: (a) $\liminf_{\varepsilon\downarrow0}b_{\varepsilon}N(\varepsilon)\ge\ctot$; (b) for every $\kappa>1$, the number $O^{>\kappa}(\varepsilon)=J_{\infty,\kappa}(\varepsilon)$ of the holes of depth larger than $\kappa\varepsilon$ hosted by the unbounded component satisfies $b_{\varepsilon}O^{>\kappa}(\varepsilon)\to0$, also in $L^{2}$.
\end{corollary}

\begin{proof}
(a) $N(\varepsilon)\ge N^{>\kappa}(\varepsilon)$, so the lower limit is at least $c(\kappa)$ for every $\kappa>1$; let $\kappa\downarrow1$ and use Theorem~\ref{t:gap}(c). (b) is Corollary~\ref{c:robust}.
\end{proof}

\subsection{Depths and continuity}

\begin{lemma}[Depths]\label{l:depth}
Let $D$ be a bounded open set, $f:=\dist(\cdot,\partial D)$ on $D$, and $\Lambda_{D}$ the set of the values of $f$ at its local maxima.
\begin{itemize}
\item[(i)] $\Lambda_{D}$ is countable.
\item[(ii)] For $t>0$, $s\mapsto R_{D}(t,s)$ is nonincreasing, right-continuous and integer valued on $(t,\infty)$, and continuous at every $s\notin\Lambda_{D}$.
\item[(iii)] If $D$ is connected, then for every $s>0$, $R_{D}(u,s)\downarrow\mathbf 1\{D(s)\ne\emptyset\}$ as $u\downarrow0$.
\end{itemize}
\end{lemma}

\begin{proof}
(i) If $\lambda=f(x)$ with $x$ a local maximum, there is an open disc $B\ni x$ with rational centre and radius, $B\subseteq D$, on which $f\le\lambda$; then $\lambda=\sup_{B}f$, so $\lambda\mapsto B$ is injective. (ii) Let $V$ be a component of $D(t)$. On $\partial V$ we have $f=t$, so $M_{V}:=\sup_{V}f>t$ is attained in $V$, at a local maximum of $f$, and $M_{V}\in\Lambda_{D}$. Now $R_{D}(t,s)=\#\{V:M_{V}>s\}$, finite by (R1): a right-continuous step function of $s$ that jumps only at the values $M_{V}$. (iii) $R_{D}(u,s)$ is nonincreasing as $u\downarrow0$ by (R1), integer valued, and at least $1$ if $D(s)\ne\emptyset$. Fix $u_{0}<s$ and a point $z_{j}\in V_{j}\cap D(s)$ in each of the finitely many components $V_{j}$ of $D(u_{0})$ that meet $D(s)$. As $D$ is open and connected, the $z_{j}$ are joined in $D$ by a compact connected set $\Gamma$, and $\min_{\Gamma}f>0$. For $u<\min(u_{0},\min_{\Gamma}f)$, all the $z_{j}$ lie in one component of $D(u)$, which contains every $V_{j}$; and every component of $D(u)$ that meets $D(s)$ contains one of the $V_{j}$. So $R_{D}(u,s)=1$.
\end{proof}

\begin{lemma}[Continuity]\label{l:cont}
$C$ is finite and continuous on $(0,\infty)\times(1,\infty)$, nondecreasing in $Q$ and nonincreasing in $\kappa$. If $c(\kappa_{1})<\infty$ for some $\kappa_{1}>1$, then $c$ is finite and continuous on $(\kappa_{1},\infty)$.
\end{lemma}

\begin{proof}
Monotonicity is (R1). Let $(Q',\kappa')\to(Q,\kappa)$ with $Q'\le Q_{1}$ and $\kappa'\ge\kappa_{1}>1$. For every $\sigma$ and every $t>0$ with $t\ne Q^{-1/2}$ and $\kappa t\notin\Lambda_{D_{\sigma}}$, $\ \mathbf 1\{t\ge Q'^{-1/2}\}R_{\sigma}(t,\kappa't)\to\mathbf 1\{t\ge Q^{-1/2}\}R_{\sigma}(t,\kappa t)$ by Lemma~\ref{l:depth}(ii) and the scaling of (R1); the excluded set of $t$ is countable by Lemma~\ref{l:depth}(i). The integrands are dominated by $2t\,\mathbf 1\{Q_{1}^{-1/2}\le t\le\pi^{-1/2}\}/(\pi(\kappa_{1}-1)^{2}t^{2})$, by (R1). Dominated convergence in $t$ for each $\sigma$, then in $\sigma$, gives the finiteness and the continuity of $C$. For $c$, the inner integrands $2tR_{\sigma}(t,\kappa't)$ are dominated by $2tR_{\sigma}(t,\kappa_{1}t)$, whose integral over $t$ is $\cL$-integrable because $c(\kappa_{1})<\infty$; dominated convergence applies twice in the same way.
\end{proof}

\subsection{The cavities of inradius larger than the level}
The bars born at the radius $0$ are the cavities, and their deaths are the inradii. Their number is obtained by the method of the next subsection, for a simpler functional of the shape. The almost sure statement uses Inputs (I) and (II), and no limit of an inradius count.

\begin{proposition}[Cavities of inradius larger than $\varepsilon$]\label{p:inr}
Let $G(\sigma)\in(0,\pi^{-1/2}]$ be the inradius of $D_{\sigma}$. On $\Ofg$, as $\varepsilon\downarrow0$,
\[
b_{\varepsilon}\,\Nin(\varepsilon)\ \longrightarrow\ \cin=\frac\pi2\int G^{2}\,d\cL\in(0,\tfrac12],
\]
and, for every $Q>0$, the number of the cavities of area at most $Q\varepsilon^{2}$ and of inradius larger than $\varepsilon$, multiplied by $b_{\varepsilon}$, converges to $\frac\pi2\int(G^{2}-Q^{-1})_{+}\,d\cL$. The first convergence also holds in $L^{2}$.
\end{proposition}

The proof is that of Theorem~\ref{t:rank}, with the indicator of $\{G>t\}$ in place of the rank, and Input~(I) for the cavities of area larger than $Q\varepsilon^{2}$; it is given in the supplement. The convergence in $L^{2}$ is deduced from Theorem~\ref{t:gap}(a). The logical order is: Theorems~\ref{t:rank} and~\ref{t:gap}, which do not use the inradius count; then this proposition; then the value of the rank function on the axis in Corollary~\ref{c:two}. The numbering reflects the order in which the statements were added, not this order.

\subsection{Proof of Theorem~\ref{t:rank}}
Fix an outcome in $\Ofg$, $\kappa>1$ and $Q>0$. By (R3), $N^{>\kappa}_{\le Q}(\varepsilon)=\sum_{i:\,t_{i}\ge Q^{-1/2}}R_{\sigma_{i}}(t_{i},\kappa t_{i})$, and the summand vanishes if $\kappa t_{i}\ge\pi^{-1/2}$. If $\kappa Q^{-1/2}\ge\pi^{-1/2}$ both sides of the statement are $0$. Otherwise fix $\theta>0$ with $(1+\theta)^{4}<\kappa$, and let $q_{j}:=Q^{-1/2}(1+\theta)^{j}$, $J_{j}(\varepsilon):=\{i:q_{j}\le t_{i}<q_{j+1}\}$ and $j_{\max}:=\max\{j\ge0:\kappa q_{j}<\pi^{-1/2}\}$, so that $N^{>\kappa}_{\le Q}(\varepsilon)=\sum_{j=0}^{j_{\max}}\sum_{i\in J_{j}(\varepsilon)}R_{\sigma_{i}}(t_{i},\kappa t_{i})$. For each $j$ choose rational numbers
\begin{align*}
u_{j}^{-}&\in\bigl[\tfrac{q_{j}}{1+\theta},q_{j}\bigr],& s_{j}^{-}&\in\bigl[\kappa q_{j+1},(1+\theta)\kappa q_{j+1}\bigr],\\
u_{j}^{+}&\in\bigl[q_{j+1},(1+\theta)q_{j+1}\bigr],& s_{j}^{+}&\in\bigl[\tfrac{\kappa q_{j}}{1+\theta},\kappa q_{j}\bigr];
\end{align*}
then $u_{j}^{\pm}<s_{j}^{\pm}$, because $(1+\theta)^{3}<\kappa$, and for $i\in J_{j}(\varepsilon)$, by (R1),
\[
R_{\sigma_{i}}(u_{j}^{-},s_{j}^{-})\ \le\ R_{\sigma_{i}}(t_{i},\kappa t_{i})\ \le\ R_{\sigma_{i}}(u_{j}^{+},s_{j}^{+}).
\]
The sequences $(R_{\sigma_{i}}(u_{j}^{\pm},s_{j}^{\pm}))_{i\ge1}$ are bounded and have the Ces\`aro limits $r(u_{j}^{\pm},s_{j}^{\pm})$ on $\Ofg$. By Lemma~\ref{l:block} and $b_{\varepsilon}=\pi/(2a_{\varepsilon})$,
\begin{align*}
\frac{\pi}{2}\sum_{j=0}^{j_{\max}}(q_{j+1}^{2}-q_{j}^{2})\,r(u_{j}^{-},s_{j}^{-})\ &\le\ \liminf_{\varepsilon\downarrow0}b_{\varepsilon}N^{>\kappa}_{\le Q}(\varepsilon)\ \le\ \limsup_{\varepsilon\downarrow0}b_{\varepsilon}N^{>\kappa}_{\le Q}(\varepsilon)\\
&\le\ \frac{\pi}{2}\sum_{j=0}^{j_{\max}}(q_{j+1}^{2}-q_{j}^{2})\,r(u_{j}^{+},s_{j}^{+}).
\end{align*}
For $t\in[q_{j},q_{j+1}]$ we have $u_{j}^{+}\le(1+\theta)^{2}t$ and $s_{j}^{+}\ge(1+\theta)^{-2}\kappa t$, hence $r(u_{j}^{+},s_{j}^{+})\le r((1+\theta)^{2}t,(1+\theta)^{-2}\kappa t)$, and $q_{j+1}^{2}-q_{j}^{2}=\int_{q_{j}}^{q_{j+1}}2t\,dt$. With the substitution $t'=(1+\theta)^{2}t$, the right side is at most
\[
\frac{\pi}{2}\int_{Q^{-1/2}}^{\infty}2t\,r\bigl((1+\theta)^{2}t,(1+\theta)^{-2}\kappa t\bigr)dt\ =\ (1+\theta)^{-4}\,C\bigl((1+\theta)^{-4}Q,(1+\theta)^{-4}\kappa\bigr).
\]
In the same way $u_{j}^{-}\ge(1+\theta)^{-2}t$ and $s_{j}^{-}\le(1+\theta)^{2}\kappa t$ on $[q_{j},q_{j+1}]$, and for $t\ge q_{j_{\max}+1}$ the function $r((1+\theta)^{-2}t,(1+\theta)^{2}\kappa t)$ vanishes, since $\kappa t\ge\pi^{-1/2}$; so the left side is at least
\[
\frac{\pi}{2}\int_{Q^{-1/2}}^{\infty}2t\,r\bigl((1+\theta)^{-2}t,(1+\theta)^{2}\kappa t\bigr)dt\ =\ (1+\theta)^{4}\,C\bigl((1+\theta)^{4}Q,(1+\theta)^{4}\kappa\bigr).
\]
Let $\theta\downarrow0$ and apply Lemma~\ref{l:cont}.\qed

\subsection{Proof of Theorem~\ref{t:gap} and of Corollary~\ref{c:two}}
\emph{The limit.} Fix an outcome in $\Ofg$ and $\kappa>1$. For every $Q>0$, $N^{>\kappa}(\varepsilon)=N^{>\kappa}_{\le Q}(\varepsilon)+J_{Q,\kappa}(\varepsilon)$. By Theorem~\ref{t:rank} and Corollary~\ref{c:robust},
\begin{equation}\label{e:sandwich}
C(Q,\kappa)\ \le\ \liminf_{\varepsilon\downarrow0}b_{\varepsilon}N^{>\kappa}(\varepsilon)\ \le\ \limsup_{\varepsilon\downarrow0}b_{\varepsilon}N^{>\kappa}(\varepsilon)\ \le\ C(Q,\kappa)+d_{Q}(\kappa).
\end{equation}
By the last assertion of Corollary~\ref{c:robust}, the upper limit is at most $4\log\kappa/(\kappa-1)^{2}$, so $C(Q,\kappa)\le4\log\kappa/(\kappa-1)^{2}$ for every $Q$. By monotone convergence $C(Q,\kappa)\uparrow c(\kappa)$ as $Q\to\infty$, so $c(\kappa)\le4\log\kappa/(\kappa-1)^{2}<\infty$. Since $d_{Q}(\kappa)\to0$, \eqref{e:sandwich} gives $b_{\varepsilon}N^{>\kappa}(\varepsilon)\to c(\kappa)$ and $0\le c(\kappa)-C(Q,\kappa)\le d_{Q}(\kappa)$. The convergence in $L^{2}$ follows from the almost sure convergence and the domination of Corollary~\ref{c:robust} by a family that converges in $L^{2}$.

\emph{Properties of $c$.} $c$ is nonincreasing by (R1), and continuous by Lemma~\ref{l:cont}, being finite on $(1,\infty)$. By (R1) and monotone convergence, $c(\kappa)\uparrow\ctot$ as $\kappa\downarrow1$. With $s=\kappa t$,
\begin{equation}\label{e:k2c}
\kappa^{2}c(\kappa)=\frac{\pi}{2}\int\cL(d\sigma)\int_{0}^{\infty}2s\,R_{\sigma}(s/\kappa,s)\,ds ;
\end{equation}
as $\kappa\to\infty$ the integrand decreases to $2s\,\mathbf 1\{s<G(\sigma)\}$ by Lemma~\ref{l:depth}(iii), $D_{\sigma}$ being connected, and it is integrable for $\kappa=2$. So $\kappa^{2}c(\kappa)\downarrow\frac{\pi}{2}\int G^{2}d\cL=\cin$; in particular $c(\kappa)\ge\cin/\kappa^{2}>0$ and $\ctot>0$.

\emph{Uniformity.} For fixed $\varepsilon$, $\kappa\mapsto b_{\varepsilon}N^{>\kappa}(\varepsilon)$ is nonincreasing, and $c$ is continuous. Let $[\kappa_{1},\kappa_{2}]\subset(1,\infty)$ and $\eta>0$, and choose $\kappa_{1}=x_{0}<\dots<x_{m}=\kappa_{2}$ with $c(x_{i})-c(x_{i+1})\le\eta$. For $\kappa\in[x_{i},x_{i+1}]$,
\[
b_{\varepsilon}N^{>x_{i+1}}(\varepsilon)-c(x_{i+1})-\eta\ \le\ b_{\varepsilon}N^{>\kappa}(\varepsilon)-c(\kappa)\ \le\ b_{\varepsilon}N^{>x_{i}}(\varepsilon)-c(x_{i})+\eta,
\]
so the supremum over $[\kappa_{1},\kappa_{2}]$ of the error is at most its maximum over the grid plus $\eta$.

\emph{The rank function.} On $\{\alpha>0\}$, $F(\alpha,\beta)=\beta^{-2}(\beta/\alpha)^{2}c(\beta/\alpha)$: the continuity, the homogeneity and the monotonicity in $\beta$ follow from those of $c$, and the monotonicity in $\alpha$ from that of $\kappa\mapsto\kappa^{2}c(\kappa)$, which is nonincreasing by \eqref{e:k2c} and (R1). At a point $(0,\beta_{0})$, $F(\alpha,\beta)\to\cin/\beta_{0}^{2}$ as $(\alpha,\beta)\to(0,\beta_{0})$, by (c); $F$ is nondecreasing in $\alpha$ at $\alpha=0$ as well, because $(\beta/\alpha)^{2}c(\beta/\alpha)\ge\cin$; and $F(\alpha,\beta)\le4\alpha^{-2}\log(\beta/\alpha)/(\beta/\alpha-1)^{2}\to0$ as $\beta\to\infty$. On $\Ofg$, for $\alpha>0$, $b_{\varepsilon}N(\varepsilon;\alpha,\beta)=(b_{\varepsilon}/b_{\alpha\varepsilon})\,b_{\alpha\varepsilon}N^{>\beta/\alpha}(\alpha\varepsilon)\to\alpha^{-2}c(\beta/\alpha)$, since $b_{\varepsilon}/b_{\alpha\varepsilon}\to\alpha^{-2}$; and for $\alpha=0$, $b_{\varepsilon}\Nin(\beta\varepsilon)\to\cin/\beta^{2}$ by Proposition~\ref{p:inr}.\qed

\subsection{Proof of Theorem~\ref{t:dgm}}
For a rectangle $R$ and a function $\Gamma$ on $\cD$ let $\Delta_{\Gamma}(R):=\Gamma(\alpha_{2},\beta_{1})-\Gamma(\alpha_{1},\beta_{1})-\Gamma(\alpha_{2},\beta_{2})+\Gamma(\alpha_{1},\beta_{2})$ if $R=(\alpha_{1},\alpha_{2}]\times(\beta_{1},\beta_{2}]$, and $\Delta_{\Gamma}(R):=\Gamma(\alpha_{2},\beta_{1})-\Gamma(\alpha_{2},\beta_{2})$ if $R=[0,\alpha_{2}]\times(\beta_{1},\beta_{2}]$. If $\nu$ is a measure on $\cD$ with $\nu([0,\alpha]\times(\beta,\infty))=\Gamma(\alpha,\beta)<\infty$ at the corners of $R$, then $\nu(R)=\Delta_{\Gamma}(R)$. The rectangles, with the empty set, form a $\pi$-system that generates the Borel sets of $\cD$, and $\cD$ is a countable union of rectangles; so a measure on $\cD$ that is finite on rectangles is determined by its values on them. This gives the uniqueness of $\mu$. In the relative topology of $\cD$ the interior of $[0,\alpha_{2}]\times(\beta_{1},\beta_{2}]$ is $[0,\alpha_{2})\times(\beta_{1},\beta_{2})$, so the boundary of a rectangle of either kind is contained in finitely many lines $\{\alpha=\alpha_{0}\}$, $\alpha_{0}>0$, and $\{\beta=\beta_{0}\}$.

Fix an outcome in $\Ofg$. For fixed $\varepsilon$, $N(\varepsilon;\alpha,\beta)$ is nondecreasing in $\alpha\in[0,\beta)$ and nonincreasing in $\beta$: this is (R1) in each host, a cavity that contains a point with $d>\beta\varepsilon$ containing at least one component of $\{d>\alpha\varepsilon\}$ that meets $\{d>\beta\varepsilon\}$. Every compact subset of $\cD$ is covered by finitely many sets $[0,\alpha]\times(\beta,\infty)$ with $\alpha<\beta$, and $b_{\varepsilon}\xi_{\varepsilon}([0,\alpha]\times(\beta,\infty))=b_{\varepsilon}N(\varepsilon;\alpha,\beta)$ converges by Corollary~\ref{c:two}. So the masses $b_{\varepsilon}\xi_{\varepsilon}(\mathcal K)$ are bounded as $\varepsilon\downarrow0$ for every compact $\mathcal K\subset\cD$, and the family $(b_{\varepsilon}\xi_{\varepsilon})$ is vaguely relatively compact on the locally compact, second countable space $\cD$. Let $\varepsilon_{n}\downarrow0$ with $b_{\varepsilon_{n}}\xi_{\varepsilon_{n}}\to\nu$ vaguely, and let $R$ be a rectangle. Choose rectangles $R''\subseteq R\subseteq R'$ of the same kind as $R$ with $\cl{R''}\subseteq\operatorname{int}R$ and $\cl R\subseteq\operatorname{int}R'$, interiors and closures being taken in $\cD$. By Lemma~\ref{l:dgm} and Corollary~\ref{c:two}, $b_{\varepsilon_{n}}\xi_{\varepsilon_{n}}(R')=b_{\varepsilon_{n}}\Delta_{N(\varepsilon_{n};\cdot)}(R')\to\Delta_{F}(R')$, and likewise for $R''$. By the portmanteau inequalities for vague convergence,
\[
\Delta_{F}(R'')\ \le\ \nu(\cl{R''})\ \le\ \nu(\operatorname{int}R)\ \le\ \nu(\cl R)\ \le\ \nu(\operatorname{int}R')\ \le\ \Delta_{F}(R').
\]
Let the coordinates of $R''$ and $R'$ tend to those of $R$. By the continuity of $F$, $\Delta_{F}(R'')$ and $\Delta_{F}(R')$ tend to $\Delta_{F}(R)$, so $\nu(\operatorname{int}R)=\nu(R)=\nu(\cl R)=\Delta_{F}(R)$. Hence all the vague limit points have the same values on rectangles; the limit point is unique, it does not depend on the outcome, and $b_{\varepsilon}\xi_{\varepsilon}\to\mu:=\nu$ vaguely. Summing rectangles and using $F(\alpha,\beta)\to0$ as $\beta\to\infty$ gives $\mu([0,\alpha]\times(\beta,\infty))=F(\alpha,\beta)$. The boundaries of the rectangles are $\mu$-null, which gives the statement on the lines; homogeneity follows from that of $F$ and uniqueness; $\mu(\{0\}\times(\beta,\infty))=\lim_{\alpha\downarrow0}F(\alpha,\beta)=\cin/\beta^{2}$; and $\mu(\{\alpha'\le\alpha<\beta'\})=\lim_{\beta\downarrow\alpha}F(\alpha,\beta)=\alpha^{-2}\ctot$ by Theorem~\ref{t:gap}(c).\qed

\subsection{Proof of Proposition~\ref{p:rho}}
(i) $\rho(\{0\})=\mu(\{0\}\times(1,\infty))=\cin$. Let $0<q<1$ and $1<\eta<1/q$. The part of the set $\{\alpha/\beta\le q,\ \beta>1\}$ with $\eta^{j}<\beta\le\eta^{j+1}$ lies in $[0,q\eta^{j+1}]\times(\eta^{j},\infty)$, of mass $F(q\eta^{j+1},\eta^{j})=\eta^{-2j}F(q\eta,1)$; sum over $j\ge0$. (ii) By homogeneity, $\mu(\{\alpha/\beta\in E,\ \beta>t\})=t^{-2}\rho(E)$ for $t>0$; these sets form a $\pi$-system generating the Borel sets, and $\rho$ is $\sigma$-finite by (i). (iii) The set $[0,1]\times(\kappa,\infty)$, of mass $F(1,\kappa)=c(\kappa)$, is $\{\beta>\kappa,\ q\beta\le1\}$ in the coordinates $(q,\beta)$, and for $q\in[0,1)$,
\[
\int_{\{\beta>\kappa,\ q\beta\le1\}}2\beta^{-3}\,d\beta\ =\ \bigl(\kappa^{-2}-q^{2}\bigr)_{+},
\]
the set of integration being $(\kappa,1/q]$ if $0<q<1/\kappa$, $(\kappa,\infty)$ if $q=0$, and empty if $q\ge1/\kappa$. Monotone convergence as $\kappa\downarrow1$ gives the formula for $\ctot$. The function $x\mapsto\int(x-q^{2})_{+}\rho(dq)$ is an integral of convex functions; and for $1<\kappa_{1}<\kappa_{2}$ the integrand of $c(\kappa_{1})-c(\kappa_{2})$ is nonnegative and equal to $\kappa_{1}^{-2}-\kappa_{2}^{-2}$ at $q=0$, where $\rho$ has the atom $\cin$.\qed

\section{Convergence up to the diagonal and the end-point criterion}\label{s:crit}

Section~\ref{s:fg} gives the limits across a gap $\kappa>1$ and the vague limit $\mu$ of the rescaled diagrams on $\cD$. The number $N(\varepsilon)$ of all the holes at the level $\varepsilon$ is the mass that $\xi_{\varepsilon}$ gives to $\{\alpha\le1<\beta\}$, a set that reaches the diagonal at the point $(1,1)$, where the vague convergence on $\cD$ gives no control. This section shows that the only obstruction is the bars that die soon after their birth. For $0<u<v$ and $0<\theta<1$ let
\[
D_{\theta}(u,v):=\#\bigl\{(b,\delta)\in\Dgm:\ u<\delta\le v,\ b>\theta\,\delta\bigr\},
\]
a random variable with values in $[0,\infty]$, because $\Dgm$ is a random counting measure on $\cD$ (Section~\ref{s:conv}); it is nonincreasing in $\theta$, and, with $k:=\lceil\log_{2}(v/u)\rceil$,
\begin{equation}\label{e:dec}
D_{\theta}(u,v)\ \le\ \sum_{0\le i<k}D_{\theta}\bigl(2^{i}u,2^{i+1}u\bigr).
\end{equation}
Let $\overline{\cD}:=\{(\alpha,\beta):\ 0\le\alpha\le\beta,\ \beta>0\}$, the \emph{closed wedge}: the union of $\cD$, which is open in it, and of the diagonal. A subset of $\overline{\cD}$ is relatively compact if and only if it lies in a set $\{\beta_{0}\le\beta\le\beta_{1}\}$ with $0<\beta_{0}<\beta_{1}$. We regard $\mu$ and $\xi_{\varepsilon}$ as measures on $\overline{\cD}$ that do not charge the diagonal. Let $\mathfrak F$ be the set of the bounded Borel functions on $\overline{\cD}$ that vanish outside a compact subset of $\overline{\cD}$ and whose points of discontinuity in $\cD$ form a $\mu$-null set; it contains the continuous functions with compact support in $\overline{\cD}$ and the indicators of the relatively compact Borel sets whose boundary meets $\cD$ in a $\mu$-null set.

\begin{lemma}[Truncation]\label{l:dec}
Let $0<\beta_{0}<\beta_{1}$ and $0<t<1$, let $f\ge0$ be a bounded Borel function on $\cD$ that vanishes outside $\{\beta_{0}<\beta\le\beta_{1}\}$, and $g:=f\,\mathbf 1\{\alpha\le t\beta\}$. Then, for every $\varepsilon>0$, pathwise,
\begin{equation}\label{e:TD}
\begin{aligned}
0\ &\le\ \int(f-g)\,d\xi_{\varepsilon}\ \le\ \sup f\cdot D_{t}(\beta_{0}\varepsilon,\beta_{1}\varepsilon),\\
0\ &\le\ \int(f-g)\,d\mu\ \le\ \sup f\cdot\beta_{0}^{-2}\,\rho((t,1)).
\end{aligned}
\end{equation}
Moreover, if $\beta_{0}=\beta^{(0)}<\dots<\beta^{(J)}=\beta_{1}$ and $t\beta^{(i+1)}<\beta^{(i)}$ for all $i$, then $\int g\,d\xi_{\varepsilon}\le\sup f\cdot\sum_{i<J}N(\varepsilon;t\beta^{(i+1)},\beta^{(i)})$, and each term of this sum, multiplied by $b_{\varepsilon}$, converges in $L^{2}$ as $\varepsilon\downarrow0$.
\end{lemma}

\begin{proof}
A point of $\xi_{\varepsilon}$ at which $f-g$ does not vanish is $(b/\varepsilon,\delta/\varepsilon)$ with $\beta_{0}\varepsilon<\delta\le\beta_{1}\varepsilon$ and $b>t\delta$; and $\mu(\{\beta>\beta_{0},\ \alpha>t\beta\})=\beta_{0}^{-2}\rho((t,1))$ by Proposition~\ref{p:rho}(ii). A point with $\beta^{(i)}\varepsilon<\delta\le\beta^{(i+1)}\varepsilon$ and $b\le t\delta$ has $b\le t\beta^{(i+1)}\varepsilon$ and $\delta>\beta^{(i)}\varepsilon$; by (D) there are $N(\varepsilon;t\beta^{(i+1)},\beta^{(i)})$ points with these two properties, and $N(\varepsilon;\alpha,\beta)=N^{>\beta/\alpha}(\alpha\varepsilon)$ with $b_{\varepsilon}/b_{\alpha\varepsilon}\to\alpha^{-2}$, so Theorem~\ref{t:gap}(a) applies.
\end{proof}

We consider two conditions, the first of which depends on the outcome:
\begin{align*}
\Psi(\theta)&:=\limsup_{\varepsilon\downarrow0}\,b_{\varepsilon}\,D_{\theta}(\varepsilon,2\varepsilon),&&\textup{(H)}\quad\lim_{\theta\uparrow1}\Psi(\theta)=0;\\
\Psi'(\theta)&:=\limsup_{\varepsilon\downarrow0}\,b_{\varepsilon}\,\E\bigl[D_{\theta}(\varepsilon,2\varepsilon)\bigr],&&\textup{(H$'$)}\quad\lim_{\theta\uparrow1}\Psi'(\theta)=0.
\end{align*}

\begin{theorem}[Convergence up to the diagonal; the criterion]\label{t:crit}
With the notation above:
\begin{itemize}
\item[(a)] Let \textup{(H)} hold at an outcome of $\Ofg$. Then the total mass $L$ of $\rho$ is finite and, at this outcome, $\int f\,d(b_{\varepsilon}\xi_{\varepsilon})\to\int f\,d\mu$ as $\varepsilon\downarrow0$ for every $f\in\mathfrak F$, the limit being finite. In particular $b_{\varepsilon}\xi_{\varepsilon}\to\mu$ vaguely on the closed wedge $\overline{\cD}$, and $b_{\varepsilon}\xi_{\varepsilon}(E)\to\mu(E)<\infty$ for every relatively compact Borel subset $E$ of $\overline{\cD}$ whose boundary meets $\cD$ in a $\mu$-null set.
\item[(b)] At every such outcome, $\ctot<\infty$ and $b_{\varepsilon}N(\varepsilon)\to\ctot$ as $\varepsilon\downarrow0$.
\item[(c)] If \textup{(H$'$)} holds, then $L<\infty$, $\ctot<\infty$, and the convergence of \textup{(a)}, for each fixed $f\in\mathfrak F$, and that of \textup{(b)} hold in $L^{1}$.
\end{itemize}
\end{theorem}

\begin{proof}
For $0<\theta<1$ the set $G_{\theta}:=\{(\alpha,\beta)\in\cD:\ 1<\beta<2,\ \alpha>\theta\beta\}$ is open in $\cD$, $\mu(G_{\theta})=\frac34\rho((\theta,1))$ by the product form, and $\xi_{\varepsilon}(G_{\theta})\le D_{\theta}(\varepsilon,2\varepsilon)$. On $\Ofg$, $b_{\varepsilon}\xi_{\varepsilon}\to\mu$ vaguely on $\cD$ (Theorem~\ref{t:dgm}), so
\begin{equation}\label{e:open5}
\tfrac34\,\rho((\theta,1))\ \le\ \liminf_{\varepsilon\downarrow0}\,b_{\varepsilon}\,\xi_{\varepsilon}(G_{\theta})\ \le\ \Psi(\theta).
\end{equation}

(a) Under (H), \eqref{e:open5} and Proposition~\ref{p:rho}(i) give $L<\infty$, hence $\rho((t,1))\to0$ as $t\uparrow1$. Let $f\in\mathfrak F$; we may assume $f\ge0$, and $f$ vanishes outside $\{\beta_{0}<\beta\le\beta_{1}\}$ for some $0<\beta_{0}<\beta_{1}$. Let $t\in(0,1)$ with $\rho(\{t\})=0$, which excludes countably many $t$, and $g:=f\,\mathbf 1\{\alpha\le t\beta\}$. Then $g$ vanishes outside a compact subset of $\cD$, and its points of discontinuity in $\cD$ are those of $f$ or lie on the ray $\{\alpha=t\beta\}$, which is $\mu$-null by the product form; so $\int g\,d(b_{\varepsilon}\xi_{\varepsilon})\to\int g\,d\mu<\infty$, by the vague convergence on $\cD$. By \eqref{e:TD}, by \eqref{e:dec} with $u=\beta_{0}\varepsilon$, and because $b_{\varepsilon}/b_{2^{i}\beta_{0}\varepsilon}\to4^{-i}\beta_{0}^{-2}$,
\begin{equation}\label{e:trunc5}
\limsup_{\varepsilon\downarrow0}\ \Bigl|\int f\,d(b_{\varepsilon}\xi_{\varepsilon})-\int f\,d\mu\Bigr|\ \le\ \sup f\cdot\beta_{0}^{-2}\Bigl[\tfrac43\,\Psi(t)+\rho((t,1))\Bigr].
\end{equation}
Let $t\uparrow1$.

(b) Let $E:=\{(\alpha,\beta)\in\cD:\ \alpha\le1<\beta\le2\}$. By (D) at the level $\varepsilon$, $N(\varepsilon)=\xi_{\varepsilon}(E)+N(\varepsilon;1,2)$. The set $E$ is relatively compact in $\overline{\cD}$, and its boundary meets $\cD$ in a subset of the lines $\{\alpha=1\}$, $\{\beta=1\}$ and $\{\beta=2\}$, which are $\mu$-null (Theorem~\ref{t:dgm}). So $b_{\varepsilon}\xi_{\varepsilon}(E)\to\mu(E)<\infty$ by (a), and $b_{\varepsilon}N(\varepsilon;1,2)\to c(2)$ by Corollary~\ref{c:two}. By Theorem~\ref{t:dgm}, $\mu(E)+c(2)=\mu(\{\alpha\le1<\beta\})=\ctot$.

(c) By \eqref{e:open5} and Fatou's lemma, $\frac34\rho((\theta,1))\le\liminf_{\varepsilon}b_{\varepsilon}\E[\xi_{\varepsilon}(G_{\theta})]\le\Psi'(\theta)$; so $L<\infty$. Let $f$, $t$ and $g$ be as in (a). The variables $\int g\,d(b_{\varepsilon}\xi_{\varepsilon})$ converge on $\Ofg$ and, by Lemma~\ref{l:dec}, are dominated by a finite sum of variables that converge in $L^{2}$; so they converge in $L^{1}$. Taking means in \eqref{e:TD} and \eqref{e:dec} gives \eqref{e:trunc5} for the mean of the absolute value, with $\Psi'$ in place of $\Psi$. For (b), $b_{\varepsilon}N(\varepsilon;1,2)\to c(2)$ in $L^{2}$ by Theorem~\ref{t:gap}(a).
\end{proof}

At an outcome of $\Ofg$ the condition (H) is also necessary for the vague convergence on $\overline{\cD}$ to a measure that does not charge the diagonal: the limit is then $\mu$, and $\Psi(\theta)\le\mu(\{1\le\beta\le2,\ \theta\beta\le\alpha\le\beta\})=\frac34\rho([\theta,1))$, which is finite and tends to $0$ as $\theta\uparrow1$. Section~\ref{s:first} proves (H$'$), and Section~\ref{s:loc} proves that (H) holds almost surely.

\section{The geometry of short-lived holes}\label{s:geo}

A hole that dies soon after its birth has a recognisable shape at its deepest point $x$: the points of the path nearest to $x$ leave free an arc of directions that is almost a half-circle, so two of them are almost opposite. This is the \emph{balance}, and the deviation from opposite directions is of the order of the square root of the relative lifetime (Theorem~\ref{t:recent}). A third point of the path near the circle through the nearest points comes from the maximality of the depth. If the path near $x$ lies in two narrow cones, the hole is long, and the three points are seen in the same configuration from every point of a tube around a segment (Lemma~\ref{l:tube}); the longer the tube, the more cells of a fixed lattice see the configuration, and the smaller the weight that each of them carries. This section turns these observations into a pathwise inequality: the number of the points of the diagram of holes with a short relative lifetime is at most a weighted number of cells, of roots on a deterministic grid of times, at which the path avoids a disc and has three points in prescribed positions near it (Propositions~\ref{p:major} and~\ref{p:grid}). Everything in this section is deterministic, for the compact set $K=B[0,1]$ and the function $d=\dist(\cdot,K)$; the path enters only through the times at which it visits a point.

\subsection{Balance}

\begin{definition}[Nearest points, gap, balance]\label{d:bal}
Let $x\notin K$ and $\delta:=d(x)$. Let $\sP(x):=\{p\in K:|p-x|=\delta\}$, a nonempty compact set, and $E(x)$ the set of the directions of the vectors $p-x$, $p\in\sP(x)$, a compact subset of the circle. Let $\gap(x)\in[0,2\pi]$ be the largest length of an open arc of the circle disjoint from $E(x)$, with $\gap(x):=0$ if $E(x)$ is the circle, and
\[
\bal(x):=\cos\bigl(\gap(x)/2\bigr)\in[-1,1],
\]
the \emph{balance} of $x$. Every direction is within the angle $\gap(x)/2$ of $E(x)$, so
\begin{equation}\label{e:bal}
\text{for every unit vector }w\text{ there is }p\in\sP(x)\text{ with }\langle p-x,w\rangle\ge\delta\,\bal(x).
\end{equation}
We write $\dir_{x}(p)$ for the direction of $p-x$ and $\ang{\cdot}$ for the distance on the circle.
\end{definition}

\begin{lemma}[Local maxima; isolation]\label{l:iso}
Let $x\notin K$ and $\delta=d(x)$.
\begin{itemize}
\item[(a)] If $x$ is a local maximum of $d$, then $x\in\conv\sP(x)$. Hence $\sP(x)$ lies in no open half-plane bounded by a line through $x$, $\ \gap(x)\le\pi$ and $\bal(x)\ge0$; and if $\gap(x)>0$, the end points of a largest gap are the directions of two points $p_{1},p_{2}\in\sP(x)$ with
\[
\ang{\dir_{x}(p_{2})-\dir_{x}(p_{1})-\pi}=\pi-\gap(x)=2\arcsin\bal(x).
\]
\item[(b)] If $\bal(x)>0$, then $d(y)^{2}\le\delta^{2}-2\varrho\,\delta\,\bal(x)+\varrho^{2}$ for every $y$ at a distance $\varrho$ from $x$. Hence $d<\delta$ on $B(x,2\delta\bal(x))\setminus\{x\}$, and for $0<c'<\bal(x)$, $\ d<\delta\sqrt{1-c'^{2}}$ on the circle of radius $c'\delta$ about $x$.
\end{itemize}
\end{lemma}

\begin{proof}
(a) If $x\notin\conv\sP(x)$, a compact convex set, there are a unit vector $w$ and $c>0$ with $\langle p-x,w\rangle\le-2c$ on $\sP(x)$. The compact sets $K\cap\cl B(x,\delta+\varrho)$ decrease to $\sP(x)$ as $\varrho\downarrow0$, so $\langle p-x,w\rangle\le-c$ on one of them. For $0<t<\varrho$ and $p$ in it, $|p-x-tw|^{2}\ge\delta^{2}+2tc$; for the other points of $K$, $|p-x-tw|>\delta+\varrho-t$. So $d(x+tw)>\delta$ for all small $t>0$, and $x$ is not a local maximum. If $\sP(x)$ lay in an open half-plane $\{\langle\cdot-x,w\rangle>0\}$, the same would hold for its convex hull, which contains $x$. If $\gap(x)>\pi$, then $E(x)$ lies in a closed arc shorter than $\pi$, and $\sP(x)$ in such a half-plane. The end points of a largest gap belong to the closed set $E(x)$, and they are at the distance $\gap(x)\le\pi$ on the circle. (b) Let $y=x+\varrho w$ with $|w|=1$ and $p$ as in \eqref{e:bal}; then $d(y)^{2}\le|p-y|^{2}=\delta^{2}-2\varrho\langle p-x,w\rangle+\varrho^{2}$. On the circle, $d^{2}\le\delta^{2}(1-2c'\bal(x)+c'^{2})<\delta^{2}(1-c'^{2})$.
\end{proof}

The \emph{diagram of holes} $\Dgm$ is that of $K$ (Lemma~\ref{l:dgm}): its points $(b,\delta)$, with $b\le u<\delta$, are in bijection with the holes at the level $u$, the depth of a hole being the coordinate $\delta$ of its point.

\begin{theorem}[Recent births are balanced]\label{t:recent}
Let $0<\zeta<1$ and $0<u<v_{1}<v_{2}$. The number of the points $(b,\delta)$ of $\Dgm$ with
\[
\zeta u<b\le u\qquad\text{and}\qquad v_{1}<\delta\le v_{2}
\]
is at most the number of the holes $U$ at the level $u$, of depth $M_{U}\in(v_{1},v_{2}]$, such that \emph{every} deepest point $x$ of $U$ satisfies $\ \bal(x)\le\sqrt{1-(\zeta u/M_{U})^{2}}$.
\end{theorem}

\begin{proof}
Let $\cU$ and $\cU'$ be the sets of the holes of depth in $(v_{1},v_{2}]$ at the levels $u$ and $\zeta u$. By (D) at these two levels they are finite, and the number of the statement is $\#\,\cU-\#\,\cU'$. For $V\in\cU'$ choose a deepest point $y_{V}$. As $d(y_{V})>v_{1}>u$, it lies in a component $U(V)$ of $\{d>u\}$, which is contained in $V$, hence bounded, and has the depth of $V$. So $U(V)\in\cU$, and $V\mapsto U(V)$ is injective, the holes $V$ being disjoint. It remains to show that a hole $U\in\cU$ that has a deepest point $x$ with $\bal(x)>\sqrt{1-(\zeta u/\delta)^{2}}$, $\delta:=M_{U}$, is in the image. Choose $c'$ strictly between these two numbers, so that $\delta\sqrt{1-c'^{2}}<\zeta u$, and let $V$ be the component of $\{d>\zeta u\}$ that contains $x$. By Lemma~\ref{l:iso}(b), $V$ does not meet the circle of radius $c'\delta$ about $x$; so $V\subset B(x,c'\delta)$, and $V$ is a hole at the level $\zeta u$. As $c'\delta<2\delta\bal(x)$, the same lemma gives $d<\delta$ on $V\setminus\{x\}$: the depth of $V$ is $\delta$, and $x$ is its only deepest point. So $V\in\cU'$, $y_{V}=x$, and $U(V)$ is the hole at the level $u$ that contains $x$, which is $U$. The uniqueness of the deepest point of $V$ is what makes the earlier, arbitrary, choice of $y_{V}$ harmless.
\end{proof}

\subsection{Pockets, tubes and third points}
Fix a level $\varepsilon>0$. A \emph{pocket} is a hole $U$ at the level $\varepsilon$ with $M_{U}\le2\varepsilon$; its \emph{margin} is $s_{U}:=M_{U}-\varepsilon\in(0,\varepsilon]$, and its deepest points are local maxima of $d$. It is of the \emph{stratum} $m\ge0$ if
\[
s<s_{U}\le2s,\qquad s:=q\,\varepsilon,\qquad q:=2^{-m-1}.
\]
Let $U$ be a pocket and $x$ one of its deepest points. For a real $A\ge1$, the pair $(U,x)$ satisfies $\CA A$ if there is a unit vector $e$, an \emph{axis}, such that
\[
|\langle z-x,e\rangle|\le\frac{|z-x|}{4A}\qquad\text{for every }z\in K\text{ with }|z-x|\le\varepsilon+(A+1)s_{U}.
\]
$\CA A$ implies $\CA{A'}$ for $1\le A'\le A$. Let $\alpha_{A}:=\arcsin\frac1{4A}$.

\begin{lemma}[The tube]\label{l:tube}
Let $(U,x)$ satisfy $\CA A$ with the axis $e$, let $n$ be a unit vector orthogonal to $e$, and $M:=M_{U}$.
\begin{itemize}
\item[(a)] $d\ge\varepsilon+\frac23s_{U}$ on the segment $\{x+te:|t|\le As_{U}\}$, and the open $\frac16s_{U}$-neighbourhood of this segment lies in $U$.
\item[(b)] $A^{2}s_{U}\le M/2$. In particular $A^{2}q<1$ if $U$ is of the stratum $m$.
\item[(c)] Every $p\in\sP(x)$ has $\dir_{x}(p)$ within $\alpha_{A}$ of the direction of $n$ or of $-n$, and both cases occur.
\item[(d)] Let $\Gamma_{U}$ be the union of the open discs of radius $s_{U}/100$ centred at the points $x+i\frac{s_{U}}{50}e$, for the integers $|i|\le A/8$. These discs are disjoint, at least $\max(1,A/8)$ in number, and each contains a point of every translate of the lattice $\frac{s}{100}\Z^{2}$ if $s<s_{U}$. Moreover $\Gamma_{U}\subset U$, and for every $y\in\Gamma_{U}$ and $p\in\sP(x)$:
\begin{gather*}
|y-x|<\Bigl(\frac A{400}+\frac1{100}\Bigr)s_{U}\le\frac{M}{160A},\\
d(y)>\varepsilon+0.65\,s_{U},\qquad|p-y|<M+\frac{s_{U}}{50}.
\end{gather*}
\end{itemize}
\end{lemma}

\begin{proof}
(a) Let $y=x+te$ with $|t|\le As_{U}$, and $z\in K$. If $|z-x|>\varepsilon+(A+1)s_{U}$, then $|z-y|>M$. Otherwise, with $\varrho:=|z-x|\ge M$,
\[
|z-y|^{2}=\varrho^{2}-2t\langle z-x,e\rangle+t^{2}\ \ge\ \varrho^{2}-\frac{|t|}{2A}\varrho\ \ge\ \varrho^{2}-\frac{s_{U}}2\varrho\ \ge\ \Bigl(\varrho-\frac{s_{U}}3\Bigr)^{2},
\]
the last step because $\varrho\ge\frac23s_{U}$. So $d\ge M-\frac13s_{U}$ on the segment; $d$ is $1$-Lipschitz, so $d>\varepsilon$ on the neighbourhood, which is connected and contains $x$. (b) Let $y:=x+As_{U}e\in U$. For $z\in K$ with $\varrho\le\varepsilon+(A+1)s_{U}$ the same computation gives $|z-y|^{2}\ge\varrho^{2}-\frac12s_{U}\varrho+A^{2}s_{U}^{2}\ge M^{2}-\frac12s_{U}M+A^{2}s_{U}^{2}$, and $|z-y|>M$ for the other $z$. If $A^{2}s_{U}>M/2$, then $d(y)>M$ by compactness, against the definition of $M$. In the stratum $m$, $A^{2}q\varepsilon<A^{2}s_{U}\le(\varepsilon+2q\varepsilon)/2$. (c) $|\langle p-x,e\rangle|\le M/(4A)$; and $\sP(x)$ lies in no open half-plane $\{\pm\langle\cdot-x,n\rangle>0\}$, by Lemma~\ref{l:iso}(a). (d) The centres are $s_{U}/50$ apart; $2\lfloor A/8\rfloor+1\ge\max(1,A/8)$; and the covering radius of the lattice is $s/(100\sqrt2)$. A point of $\Gamma_{U}$ is $y=x+te+w$ with $w$ orthogonal to $e$, $|w|<s_{U}/100$ and $|t|<(\frac A{400}+\frac1{100})s_{U}\le As_{U}$. It is within $s_{U}/100$ of the segment, so $y\in U$ and $d(y)>\varepsilon+\frac23s_{U}-\frac1{100}s_{U}$, by (a). By (b), $s_{U}\le M/(2A^{2})$, so $|y-x|\le(\frac1{800A}+\frac1{200A^{2}})M\le M/(160A)$. Finally
\begin{align*}
|p-y|^{2}&=M^{2}-2t\langle p-x,e\rangle-2\langle p-x,w\rangle+|y-x|^{2}\\
&<M^{2}+\Bigl(\frac1{160}+\frac1{50}+\frac1{12800}\Bigr)s_{U}M ,
\end{align*}
by (c) for the first term and $|y-x|^{2}\le(\frac{A}{80}s_{U})^{2}\le s_{U}M/12800$ for the last; so $|p-y|<M+0.014\,s_{U}$.
\end{proof}

\begin{lemma}[Third points]\label{l:third}
Let $U$ be a pocket, $x$ one of its deepest points, $M:=M_{U}$, and $p_{1},p_{2}\in\sP(x)$.
\begin{itemize}
\item[(a)] \emph{Thin.} If $(U,x)$ satisfies $\CA A$, there is $z\in K$ with $M\le|z-x|\le M+s_{U}/10$ and
\[
\ang{\dir_{x}(z)-\dir_{x}(p_{i})}\ \ge\ \frac{A\,s_{U}}{22\,M}\qquad(i=1,2).
\]
\item[(b)] \emph{Thick.} If $(U,x)$ satisfies $\CA A$ with an axis $e$ and does not satisfy $\CA{2A}$, and if $p_{1}$ and $p_{2}$ are on opposite sides of the line $x+\R e$, there is $p_{3}\in K$ with $M\le|p_{3}-x|\le\varepsilon+(2A+1)s_{U}$ and $\ang{\dir_{x}(p_{3})-\dir_{x}(p_{i})}\ge\frac1{32A}$, $i=1,2$.
\item[(c)] \emph{Without a class.} If $(U,x)$ does not satisfy $\CA1$, there is $z\in K$ with $M\le|z-x|\le\varepsilon+2s_{U}$ whose direction from $x$ is at a distance larger than $\arcsin\frac14$ from $\dir_{x}(p_{1})$ and from its opposite.
\end{itemize}
\end{lemma}

In (a) the third point comes from the maximality of the depth alone: a point of the hole displaced from $x$ along the axis is not deeper than $x$, so a point of the path is near it, and that point cannot be in the direction of $p_{1}$ or $p_{2}$. In (b) it comes from the failure of the condition at the next scale.

\begin{proof}
(a) Let $e$ be an axis and $e'$ the unit vector orthogonal to $p_{1}-x$ that is closest to $e$; by Lemma~\ref{l:tube}(c) the angle $\vartheta$ between $e$ and $e'$ has $|\sin\vartheta|\le\frac1{4A}$. Let $t:=As_{U}/10$, choose the sign $\sigma$ with $\sigma\langle p_{2}-x,e'\rangle\le0$, and let $y:=x+\sigma te'$. It is within $t/(4A)=s_{U}/40$ of the point $x+\sigma t\langle e',e\rangle e$ of the segment of Lemma~\ref{l:tube}(a); so $y\in U$ and $d(y)\le M$. Let $z\in K$ be nearest to $y$ and $\varrho:=|z-x|$. Then $M\le\varrho\le M+t$, so $z$ is in the range of $\CA A$. With $\xi:=\sigma\langle z-x,e'\rangle$,
\[
\varrho^{2}-2t\xi+t^{2}=|z-y|^{2}\le M^{2},\qquad\text{so}\qquad\xi\ge t/2 .
\]
By $\CA A$, $|\langle z-x,e'\rangle|\le|\langle z-x,e\rangle|+|\sin\vartheta|\,\varrho\le\varrho/(2A)$. Hence $\varrho^{2}-M^{2}\le2t\xi\le t\varrho/A$ and $\varrho-M\le t/A=s_{U}/10$. The unit vector of $z-x$ has the component $\xi/\varrho\ge t/(2\varrho)\ge As_{U}/(22M)$ along $\sigma e'$; those of $p_{1}-x$ and $p_{2}-x$ have the components $0$ and at most $0$; and the distance of two directions is at least the difference of the components of their unit vectors along a unit vector.

(b) Let $n$ be orthogonal to $e$ with $\langle p_{1}-x,n\rangle>0$, $\alpha:=\alpha_{A}$ and $\alpha':=\alpha_{2A}\ge\frac1{8A}$. By Lemma~\ref{l:tube}(c), $\sP(x)$ is the union of two nonempty compact sets $\sP_{+}\ni p_{1}$ and $\sP_{-}\ni p_{2}$, according to the sign of $\langle p-x,n\rangle$. For $p\in\sP_{\pm}$ let $\psi(p)\in[-\alpha,\alpha]$ be the signed angle from $\pm n$ to $\dir_{x}(p)$, and let $I_{\pm}$ be the smallest interval that contains $\psi(\sP_{\pm})$; its end points are attained. \emph{The intervals $I_{+}$ and $I_{-}$ intersect.} If $\max I_{-}<\min I_{+}$, let $\mu$ be the midpoint of these two numbers and $\nu$ the unit vector at the angle $\mu+\frac\pi2$ from $n$. Then $\langle p-x,\nu\rangle=M\sin(\psi(p)-\mu)>0$ for $p\in\sP_{+}$ and $\langle p-x,\nu\rangle=M\sin(\mu-\psi(p))>0$ for $p\in\sP_{-}$, the angles being in $(0,2\alpha]$; this contradicts Lemma~\ref{l:iso}(a). The other order is symmetric. \emph{First case: $I_{+}$ or $I_{-}$ is at least $\alpha'/2$ long}; say $I_{+}$. Two points of $\sP_{+}$ have directions that differ by at least $\alpha'/2$; one of them, $p_{3}$, is at a distance at least $\alpha'/4$ from $\dir_{x}(p_{1})$, and at least $\pi-2\alpha>\alpha'/4$ from $\dir_{x}(p_{2})$. \emph{Second case: both are shorter than $\alpha'/2$.} Then $\psi(\sP(x))$ lies in an interval $[\mu_{1},\mu_{2}]$ shorter than $\alpha'$. Let $n'$ be the unit vector at the angle $\frac12(\mu_{1}+\mu_{2})$ from $n$ and $e'$ orthogonal to $n'$: every nearest direction is within $\alpha'/2$ of that of $n'$ or of $-n'$. Since $\CA{2A}$ fails for the axis $e'$, there is $p_{3}\in K$ with $|p_{3}-x|\le\varepsilon+(2A+1)s_{U}$ and $|\langle p_{3}-x,e'\rangle|>|p_{3}-x|/(8A)$; its direction is at a distance larger than $\alpha'$ from those of $\pm n'$, hence larger than $\alpha'/2$ from every nearest direction. In both cases the distance is at least $\alpha'/4\ge\frac1{32A}$.

(c) $\CA1$ fails for the axis orthogonal to $p_{1}-x$: there is $z\in K$ with $|z-x|\le\varepsilon+2s_{U}$ and a component along that axis larger than $|z-x|/4$.
\end{proof}

\subsection{Roots, cells and designation}\label{ss:roots}
A deepest point is chosen by the hole, so it cannot serve as the origin of two independent pieces of the path. Each pocket is therefore attached to a deterministic time. Let
\[
n_{\varepsilon}:=\lceil\varepsilon^{-2}\rceil,\qquad t_{k}:=k\,\varepsilon^{2},
\]
and assume $\varepsilon\le\frac1{12}$. For $64\le k\le n_{\varepsilon}-66$ the \emph{kept root} of index $k$ is $r_{k}:=t_{k}$ if $t_{k}\le\frac12$ and $r_{k}:=t_{k+1}$ otherwise. The two \emph{arms} at a time $r\in[0,1]$ are the paths
\begin{align*}
t&\mapsto B(r+t)-B(r),\qquad0\le t\le1-r,\\
t&\mapsto B(r-t)-B(r),\qquad0\le t\le r,
\end{align*}
the forward and the backward arm, of durations $1-r$ and $r$; they are independent Brownian motions started at the origin. The \emph{designating arm} of the kept root $r_{k}$ is the forward arm if $t_{k}\le\frac12$ and the backward arm otherwise. The two \emph{ends} are the times $0$ and $1$, each with its only arm, of duration $1$, which is its designating arm. A \emph{root} is a kept root or an end. For a stratum $m$, the \emph{cells} of a root at the time $r$ are the points $y=B(r)+v$, with the \emph{offset} $v\in\frac{q\varepsilon}{100}\Z^{2}$. A cell is \emph{designated} if the designating arm hits $\cl B(v,3\varepsilon)$ within the time $\varepsilon^{2}$; at an end, within the time $66\,\varepsilon^{2}$.

Let $U$ be a pocket with a chosen deepest point $x_{U}$. Its \emph{first-approach time} is $T_{U}:=\min\{t\in[0,1]:|B_{t}-x_{U}|=M_{U}\}$, and $k(U)$ is the least $k\ge0$ with $t_{k}\le T_{U}\le t_{k+1}$. The \emph{root of $U$} is $r_{k(U)}$ if $64\le k(U)\le n_{\varepsilon}-66$, the end $0$ if $k(U)<64$, and the end $1$ if $k(U)>n_{\varepsilon}-66$.

\begin{lemma}[Roots and designation]\label{l:roots}
\begin{itemize}
\item[(a)] At a kept root both arms have durations at least $64\,\varepsilon^{2}$, and the designating arm a duration at least $\frac12$. The other arm has a duration in $[j\varepsilon^{2},(j+1)\varepsilon^{2})$ for an integer $j\ge64$, and each $j$ occurs for at most two kept roots.
\item[(b)] Let $U$ be a pocket and $y$ a cell of its root with $|y-x_{U}|<\varepsilon$. Then $y$ is designated.
\end{itemize}
\end{lemma}

\begin{proof}
(a) For $k\le n_{\varepsilon}-66$, $t_{k+1}\le(n_{\varepsilon}-65)\varepsilon^{2}<1-64\,\varepsilon^{2}$, because $n_{\varepsilon}\varepsilon^{2}<1+\varepsilon^{2}$; and $r_{k}\ge64\,\varepsilon^{2}$. So both durations, $r_{k}$ and $1-r_{k}$, are at least $64\,\varepsilon^{2}$. The designating arm has the duration $1-t_{k}\ge\frac12$ or $t_{k+1}>\frac12$. The other arm has the duration $k\varepsilon^{2}$ in the first case and $1-(k+1)\varepsilon^{2}$ in the second; in each case distinct $k$ give durations that differ by multiples of $\varepsilon^{2}$. (b) At a kept root, $T_{U}\in[t_{k},t_{k+1}]$ is the time $r_{k}\pm u$ of the designating arm for some $u\in[0,\varepsilon^{2}]$. At the end $0$, $T_{U}\le t_{64}=64\,\varepsilon^{2}$; at the end $1$, $1-T_{U}\le1-t_{n_{\varepsilon}-65}\le65\,\varepsilon^{2}$, because $n_{\varepsilon}\varepsilon^{2}\ge1$. At that time of the arm the path is at $B(T_{U})$, at the distance $M_{U}\le2\varepsilon$ from $x_{U}$ and less than $3\varepsilon$ from $y$.
\end{proof}

\subsection{Witnesses and the majorant}\label{ss:wit}
From now on $m\ge m_{2}:=40$, so that $q\le2^{-41}$, and
\begin{gather*}
\eta:=17\sqrt q,\qquad\varrho_{0}:=\varepsilon+\tfrac12s,\qquad\varrho_{1}:=\varepsilon+5s,\qquad\widetilde\varrho_{A}:=\varepsilon+7As,\\
h_{1}:=\log\frac{\varrho_{1}}{\varrho_{0}},\qquad\widetilde h_{A}:=\log\frac{\widetilde\varrho_{A}}{\varrho_{0}}
\end{gather*}
for $A\ge1$; so $h_{1}\le\frac92q$ and $\widetilde h_{A}\le7Aq$. The radius $\varrho_{1}$ and the height $h_{1}$ are those of the two contact points, and of the third point of a thin or of the last element below; $\widetilde\varrho_{A}$ and $\widetilde h_{A}$ are those of the third point of a thick element. The tilde keeps the two families apart: $\widetilde\varrho_{1}=\varepsilon+7s$ is larger than $\varrho_{1}$, and $\widetilde h_{A}\ge\widetilde h_{1}>h_{1}$. For a cell $y$ let $\sD_{0}:=\cl B(y,\varrho_{0})$, and $\hgt(p):=\log(|p-y|/\varrho_{0})$, $\dir(p)$ the height and the direction of a point $p$ about $y$, as in Section~\ref{s:prices}.

\begin{definition}[Point witnesses; the list; the majorant]\label{d:wit}
Let $y$ be a cell, $0<\varphi\le0.2$ and $h_{3}\ge h_{1}$. The \emph{point witness} $\cV(y;\varphi,h_{3})$ is the event that $K\cap\sD_{0}=\emptyset$ and that there are $p_{1},p_{2},p_{3}\in K$ with
\begin{gather*}
\hgt(p_{1}),\hgt(p_{2})\le h_{1},\qquad\ang{\dir(p_{2})-\dir(p_{1})-\pi}\le\eta,\\
\hgt(p_{3})\le h_{3},\qquad\ang{\dir(p_{3})-\dir(p_{i})}\ge\varphi\ \ (i=1,2).
\end{gather*}
The \emph{witness list} $\fW_{m}$ of the stratum $m$ consists of the following triples $(\varphi,h_{3},w)$, indexed by their kind and by $A=2^{j}$, $j\ge0$, with $w_{A}:=\min(1,8/A)$:
\begin{align*}
&\Bigl(\frac1{60A},\,\widetilde h_{A},\,w_{A}\Bigr)&&\text{for }A\le q^{-1/3}&&\text{(the \emph{thick} elements)},\\
&\Bigl(\frac{Aq}{30},\,h_{1},\,w_{A}\Bigr)&&\text{for }q^{-1/3}<A<q^{-1/2}&&\text{(the \emph{thin} elements)},\\
&(0.2,\,h_{1},\,1)&&&&\text{(the \emph{last} element)}.
\end{align*}
The \emph{majorant} of the stratum $m$ at the level $\varepsilon$ is
\[
\widehat\cM^{\mathrm{pt}}_{m}(\varepsilon):=\sum_{\text{roots}}\ \sum_{v}\ \sum_{(\varphi,h_{3},w)\in\fW_{m}}w\,\mathbf 1\{y\text{ designated}\}\,\mathbf 1\{\cV(y;\varphi,h_{3})\},
\]
the second sum being over the offsets $v$ of the cells $y$ of the root.
\end{definition}

Let $\wit(\varphi,h_{3}):=\eta\,h_{1}^{2}h_{3}/\varphi$; by Section~\ref{s:prices} this is, up to a constant and the survival factors of the arms, a bound for the probability of a witness at a cell.

\begin{lemma}[The list]\label{l:list}
Every element of $\fW_{m}$ satisfies the conditions \eqref{e:param} under which Section~\ref{s:prices} prices a witness: $0<\eta\le10^{-2}$, $h_{1}\le\eta$, $0<\varphi\le0.2$, $h_{1}\le h_{3}\le\varphi/4$, $\varrho_{0}e^{h_{3}}\le3\varepsilon$. Moreover
\[
\sum_{\fW_{m}}w\ \le\ 6,\qquad\sum_{\fW_{m}}w\,\wit(\varphi,h_{3})\ \le\ C\,q^{2+7/6}.
\]
\end{lemma}

\begin{proof}
$\eta\le17\cdot2^{-20.5}$. \emph{Thick}: $h_{1}\le\widetilde h_{A}\le7Aq\le\frac1{240A}$ because $A^{2}q\le q^{1/3}\le\frac1{1680}$; and $\widetilde\varrho_{A}\le3\varepsilon$. \emph{Thin}: $\frac{Aq}{30}\le\sqrt q$, and $h_{1}\le\frac92q\le\frac{Aq}{120}$ because $A>q^{-1/3}\ge540$. The sum of the $w_{A}$ over $A=2^{j}$ is $4+1$. Finally $w\,\wit$ is at most $C\eta q^{3}A$ for a thick element, $C\eta q^{2}A^{-2}$ for a thin one and $C\eta q^{3}$ for the last; the sums over $A\le q^{-1/3}$ and over $A>q^{-1/3}$ are at most $C\eta q^{8/3}$, and $\eta q^{2/3}=17q^{7/6}$.
\end{proof}

A pocket of the stratum $m$ is \emph{balanced} if it has a deepest point $x$ with $\bal(x)\le8\sqrt q$; one such point is chosen as $x_{U}$, and $N^{\bal}_{m}(\varepsilon)$ is the number of the balanced pockets of the stratum $m$ at the level $\varepsilon$. The choices need not be measurable: $N^{\bal}_{m}$ enters only pathwise inequalities. A balanced pocket has the \emph{class} $j\ge0$ if $(U,x_{U})$ satisfies $\CA{2^{j}}$ and not $\CA{2^{j+1}}$; by Lemma~\ref{l:tube}(b), $4^{j}q<1$. It has \emph{no class} if $\CA1$ fails.

\begin{proposition}[Witnesses of a balanced pocket]\label{p:wit}
Let $U$ be a balanced pocket of the stratum $m\ge m_{2}$, $x:=x_{U}$.
\begin{itemize}
\item[(a)] If $U$ has the class $j$, let $A:=2^{j}$ and $\Gamma_{U}$ the set of Lemma~\ref{l:tube}(d) for an axis of $\CA A$. For every cell $y\in\Gamma_{U}$ of the root of $U$: $y$ is designated; $\cV(y;\frac1{60A},\widetilde h_{A})$ holds; and $\cV(y;\frac{Aq}{30},h_{1})$ holds if $A\ge540$.
\item[(b)] If $U$ has no class, let $y$ be the cell of the root of $U$ nearest to $x$. Then $y\in U$, $y$ is designated, and $\cV(y;0.2,h_{1})$ holds.
\end{itemize}
\end{proposition}

\begin{proof}
Let $M:=M_{U}$; then $q/(1+2q)\le s_{U}/M\le2q$. Let $p_{1},p_{2}\in\sP(x)$ be the points of Lemma~\ref{l:iso}(a): they are opposite from $x$ within $2\arcsin(8\sqrt q)\le16.1\sqrt q$. We use repeatedly that, for $|p-x|\ge M$ and $|y-x|<M$, the directions of $p$ from $x$ and from $y$ differ by at most $\arcsin(|y-x|/M)$.

(a) Let $y\in\Gamma_{U}$ and $\varrho_{y}:=|y-x|<(\frac A{400}+\frac1{100})s_{U}$. By Lemma~\ref{l:tube}(d), $d(y)>\varepsilon+0.65\,s>\varrho_{0}$, so $K\cap\sD_{0}=\emptyset$ and every point of $K$ has a positive height; $|p_{i}-y|<M+\frac1{50}s_{U}\le\varepsilon+2.04\,s\le\varrho_{1}$; and $y$ is designated by Lemma~\ref{l:roots}(b), since $\varrho_{y}<\varepsilon$. As $Aq<\sqrt q$ by Lemma~\ref{l:tube}(b), $\varrho_{y}/M\le(\frac A{400}+\frac1{100})2q\le0.006\sqrt q$; so $p_{1},p_{2}$ are opposite from $y$ within $16.1\sqrt q+0.013\sqrt q\le\eta$. They are on opposite sides of the axis, because all the nearest directions are within $\alpha_{A}\le\arcsin\frac14$ of those of $\pm n$.

\emph{Thick.} Let $p_{3}$ be the point of Lemma~\ref{l:third}(b). Then $|p_{3}-y|\le\varepsilon+(2A+1)s_{U}+\varrho_{y}\le\varepsilon+(4.005A+2.02)s\le\widetilde\varrho_{A}$; for $A=1$ this radius is $\varepsilon+6.025\,s$, which is larger than $\varrho_{1}$. By Lemma~\ref{l:tube}(d), $\varrho_{y}/M\le\frac1{160A}$, so the separation of $p_{3}$ from $p_{1}$ and $p_{2}$, seen from $y$, is at least $\frac1{32A}-\frac{0.0126}A\ge\frac1{60A}$.

\emph{Thin}, for $A\ge540$. Let $z$ be the point of Lemma~\ref{l:third}(a), $\varrho:=|z-x|\le M+\frac1{10}s_{U}$, and $y=x+te+w$ as in the proof of Lemma~\ref{l:tube}(d). By $\CA A$, $|\langle z-x,e\rangle|\le\varrho/(4A)$, so
\[
|z-y|^{2}\le\varrho^{2}+\frac{|t|\varrho}{2A}+2\varrho|w|+\varrho_{y}^{2}\le\varrho^{2}+0.022\,\varrho\,s_{U},
\]
because $|t|/(2A)\le0.0013\,s_{U}$, $2|w|<0.02\,s_{U}$ and $\varrho_{y}^{2}\le(0.0026As_{U})^{2}\le10^{-5}s_{U}M$. So $|z-y|\le\varrho+0.011\,s_{U}\le\varepsilon+2.23\,s\le\varrho_{1}$. Here $\varrho_{y}\le0.00252\,As_{U}$, so the separation seen from $y$ is at least $(\frac1{22}-0.0051)\frac{As_{U}}M\ge\frac{Aq}{30}$.

(b) $|y-x|\le s/100<s_{U}$ and $B(x,s_{U})\subset U$; so $y\in U$, $d(y)>M-\frac s{100}>\varrho_{0}$, and $y$ is designated. The points $p_{1},p_{2}$ and the point $z$ of Lemma~\ref{l:third}(c) are within $\varepsilon+2s_{U}+\frac s{100}\le\varrho_{1}$ of $y$. Seen from $x$, $z$ is at a distance larger than $0.2526$ from $\dir_{x}(p_{1})$ and larger than $0.2526-16.1\sqrt q$ from $\dir_{x}(p_{2})$. Passing to $y$ changes each direction by at most $\arcsin(q/100)$.
\end{proof}

\begin{proposition}[The majorant]\label{p:major}
For every $\varepsilon\le\frac1{12}$ and every stratum $m\ge m_{2}$, pathwise,
\[
N^{\bal}_{m}(\varepsilon)\ \le\ \widehat\cM^{\mathrm{pt}}_{m}(\varepsilon).
\]
\end{proposition}

\begin{proof}
Let $U$ be a balanced pocket of the stratum $m$. If it has a class $j$, $A=2^{j}<q^{-1/2}$, the set $\Gamma_{U}$ contains at least $\max(1,A/8)\ge1/w_{A}$ cells of the root of $U$, by Lemma~\ref{l:tube}(d); by Proposition~\ref{p:wit}(a) each of them contributes $w_{A}$ to the term of the thick element of index $A$ if $A\le q^{-1/3}$, and to the term of the thin element of index $A$ otherwise, since then $A>q^{-1/3}\ge540$. If it has no class, the cell of Proposition~\ref{p:wit}(b) contributes $1$ to the term of the last element. So each balanced pocket contributes at least $1$. The contributions of distinct pockets are distinct terms: pockets with different roots, or with different elements of the list, contribute to different sums, and the cells used by two pockets with the same root lie in these pockets, which are disjoint.
\end{proof}

This inequality is where the weights come from: a long pocket is seen from many cells, and it is enough to count each of them with the weight $8/A$. Section~\ref{s:prices} replaces the three points of a witness by three sectors of a fixed finite family, which a Brownian arm can be asked to visit (Lemma~\ref{l:pts}); the majorant used afterwards is the one obtained in this way.

\subsection{The grid of levels}\label{ss:grid}
The points of the diagram with a short relative lifetime are now attached to balanced pockets at the levels of a grid. For $\varepsilon'>0$ and $0<a\le\frac13$ let
\[
u_{i}:=(1-a)\varepsilon'+i\,\frac{a\,\varepsilon'}{16},\qquad0\le i\le\Bigl\lfloor\frac{16(1+a)}a\Bigr\rfloor ;
\]
these levels lie in $[(1-a)\varepsilon',2\varepsilon']$, the last one is at least $2\varepsilon'-\frac1{16}a\varepsilon'$, and their number is at most $16/a+17$, hence at most $18/a$ if $a\le\frac19$.

\begin{proposition}[The grid]\label{p:grid}
\begin{itemize}
\item[(a)] Let $0<a\le\frac13$ and $\varepsilon'>0$. For every point $(b,\delta)$ of $\Dgm$ with $\varepsilon'<\delta\le2\varepsilon'$ and $\frac a2<1-\frac b\delta\le a$ there is a level $u=u_{i}$ with
\begin{equation}\label{e:rect}
(1-a)\,u<b\le u\qquad\text{and}\qquad\bigl(1+\tfrac a8\bigr)u<\delta\le(1+a)\,u .
\end{equation}
\item[(b)] Let $a=2^{-n}$ with $n\ge m_{2}$, and $u>0$. The number of the points of $\Dgm$ that satisfy \eqref{e:rect} is at most $N^{\bal}_{n}(u)+N^{\bal}_{n+1}(u)+N^{\bal}_{n+2}(u)$.
\item[(c)] Let $\theta\in[\theta_{0},1)$, $\theta_{0}:=1-2^{-m_{2}-1}$, and let $\mathcal A$ be a set of numbers $a=2^{-n}$. Then, pathwise, the number of the points $(b,\delta)$ of $\Dgm$ with $\varepsilon'<\delta\le2\varepsilon'$, $b>\theta\delta$, and $\frac a2<1-\frac b\delta\le a$ for some $a\in\mathcal A$, is at most
\[
\sum_{a\in\mathcal A,\ a<2(1-\theta)}\ \sum_{i}\ \sum_{m=n}^{n+2}N^{\bal}_{m}(u_{i}).
\]
\end{itemize}
\end{proposition}

With $\mathcal A$ the set of the dyadic $a\ge\ell_{\varepsilon}^{-\gamma}$ and $\varepsilon'\in\{\varepsilon,2\varepsilon\}$, (c) gives the first inequality of \eqref{e:grid9}, in Section~\ref{s:loc}, for the bars whose relative lifetime is at least $\ell_{\varepsilon}^{-\gamma}$; with $\mathcal A$ the set of all the dyadic $a$ and $\varepsilon'=\varepsilon$ it bounds $D_{\theta}(\varepsilon,2\varepsilon)$, which is what Section~\ref{s:first} uses for the first moment.

\begin{proof}
(a) Let $l:=\delta-b\in(\frac a2\delta,a\delta]$ and $u\in[b+\frac l4,b+\frac34l]$. Then $b\le u$. Next $u-b\le\frac34a\delta$ and $\delta\le b/(1-a)$ give $(1-a)u\le b(1-\frac a4)<b$. And $\delta-u\in[\frac l4,\frac34l]$ gives $\delta-u>\frac a8\delta>\frac a8u$ and $\delta(1-\frac34a)\le u$, hence $\delta\le(1+a)u$ because $(1+a)(1-\frac34a)\ge1$ for $a\le\frac13$. So every such $u$ satisfies \eqref{e:rect}. The left end $b+\frac l4=\delta-\frac34l$ of the interval of these $u$ is larger than $(1-a)\varepsilon'$ and smaller than $\delta(1-\frac38a)\le2\varepsilon'-\frac34a\varepsilon'$, which is less than the last level; and the length $\frac l2$ of the interval exceeds $\frac14a\varepsilon'$, four times the mesh. So the interval contains a level.

(b) By Theorem~\ref{t:recent} with $\zeta=1-a$, $v_{1}=(1+\frac a8)u$ and $v_{2}=(1+a)u$, the number is at most that of the holes $U$ at the level $u$ with $M_{U}\in(v_{1},v_{2}]$ whose deepest points all have $\bal(x)^{2}\le1-(\frac{1-a}{1+a})^{2}\le4a$. Such a hole is a pocket at the level $u$, of margin in $(\frac a8u,au]$; its stratum has $q<s_{U}/u\le2q$, so $q\in\{\frac a8,\frac a4,\frac a2\}$, that is, $m\in\{n+2,n+1,n\}$; and $\bal(x)\le2\sqrt a\le8\sqrt q$. It is a balanced pocket of one of these three strata, which are at least $m_{2}$.

(c) A point counted has $1-b/\delta<1-\theta$, so $a<2(1-\theta)\le2^{-m_{2}}$; hence $n\ge m_{2}+1$ and $a\le\frac13$. Apply (a) and (b).
\end{proof}

\section{The prices of arms}\label{s:prices}

This section contains the Brownian estimates of the paper. A hole about to disappear is seen from a nearby point $y$, the centre of a \emph{cell}, as follows: the path avoids a disc $\sD_{0}$ about $y$ and meets three thin sectors just outside it (Section~\ref{s:geo}). We bound the probability of such an event for one or two independent Brownian motions of finite duration, the \emph{arms}. The bound is a product: a factor for entering the first sector, a factor for each passage from a sector to the next, the height of the last sector, and, for each arm, a factor $\lambda_{T}$ for not hitting $\sD_{0}$ until the end of its duration $T$. Two points are new. The bound has no additive error and holds for every duration down to the microscopic one, $64\varepsilon^{2}$: when a sector is visited close to the end of an arm, the arm is cut at a time in an interval that contains none of the selected times of visit, and its last part is read backwards. And if a sector is visited only after a time $\varsigma$, the bound gains a factor, at most $C(1+\log(T/\varsigma))\lambda_{\varsigma}^{2}$, also when $\varsigma$ is close to $T$: this is the estimate behind the localisation of Section~\ref{s:loc}.

\subsection{Setting}\label{s:setting}
Fix $\varepsilon>0$, a point $y\in\R^{2}$ and a radius $\varrho_{0}$ with $\varepsilon\le\varrho_{0}\le\frac54\varepsilon$; let $\sD_{0}:=\cl B(y,\varrho_{0})$. For $x\ne y$ let $\hgt(x):=\log(|x-y|/\varrho_{0})$, the \emph{height} of $x$, and $\dir(x)$ the direction of $x-y$, a point of the circle $\R/2\pi\Z$; $\ang{\cdot}$ is the distance on the circle, and arcs are closed. An \emph{arm} is a planar Brownian motion $X$ started at a point $z\notin\sD_{0}$, with a deterministic \emph{duration} $T>0$; $T_{0}$ is its hitting time of $\sD_{0}$, $\Av:=\{T_{0}>T\}$, and $h_{z}:=\hgt(z)>0$. For $t\ge64\varepsilon^{2}$ and $2^{12}\varepsilon^{2}\le\varsigma\le T$ let
\[
\lambda_{t}:=\Bigl(1+\log\frac{t}{64\varepsilon^{2}}\Bigr)^{-1}\in(0,1],\qquad\Lambda(\varsigma,T):=\Bigl(1+\log\frac T\varsigma\Bigr)\lambda_{\varsigma}^{2}.
\]
$\lambda_{t}$ decreases in $t$, and $\Lambda(\varsigma,T)$ increases in $T$; $\Lambda(\varsigma,T)$ is defined for $\varsigma\le T$ only. $C$ denotes absolute constants, whose value may change from line to line.

\begin{lemma}[Logarithmic coordinates]\label{l:log}
Let $X$ be a planar Brownian motion started at $z\notin\sD_{0}$, and $p_{z}$ the density of $\dir(X_{T_{0}})$ on the circle.
\begin{itemize}
\item[(a)] $p_{z}(\phi)\le h_{z}\,\ang{\phi-\dir(z)}^{-2}$; $\ p_{z}\le\frac1{2\pi}(1+2/h_{z})$; and $p_{z}(\phi)\le1$ if $\ang{\phi-\dir(z)}\ge\frac12$.
\item[(b)] Let $\tau$ be a stopping time, $h>0$, and $I$ an arc with closed $h$-neighbourhood $I^{+h}$. Then
\[
\Prob\bigl[\tau<T_{0},\ \hgt(X_{\tau})\le h,\ \dir(X_{\tau})\in I\bigr]\ \le\ 2\,\Prob\bigl[\dir(X_{T_{0}})\in I^{+h}\bigr].
\]
\end{itemize}
\end{lemma}

The proof, by the conformal invariance of Brownian motion, is in the supplement. In (b), from a point of height at most $h$ the path hits $\sD_{0}$ within the angle $h$ of its direction with probability at least $\frac12$.

\begin{lemma}[Survival]\label{l:surv}
There is an absolute constant $C_{\mathrm s}$ such that for every $z\notin\sD_{0}$ and $t\ge\varrho_{0}^{2}$,
\[
\Prob_{z}[T_{0}>t]\ \le\ C_{\mathrm s}\min\Bigl\{1,\ \frac{h_{z}}{1+\log(t/\varrho_{0}^{2})}\Bigr\}.
\]
In particular, if $T\ge64\varepsilon^{2}$ and $t\ge T/32$, then $\Prob_{z}[T_{0}>t]\le C_{\mathrm s}\min(1,h_{z}\lambda_{T})$.
\end{lemma}

\begin{proof}
Let $y=0$, $s:=t/\varrho_{0}^{2}\ge1$ and $a:=\sqrt{2/s}$. The function $x\mapsto K_{0}(\sqrt{2/t}\,|x|)/K_{0}(a)$, with $K_{0}$ the modified Bessel function, solves $\frac12\Delta f=f/t$ outside $\sD_{0}$, equals $1$ on its boundary and tends to $0$ at infinity; so $\E_{z}[e^{-T_{0}/t}]=K_{0}(e^{h_{z}}a)/K_{0}(a)$. Since $K_{0}'=-K_{1}$ and $xK_{1}(x)\le1$,
\[
K_{0}(a)-K_{0}(e^{h_{z}}a)=\int_{a}^{e^{h_{z}}a}K_{1}(x)\,dx\ \le\ \int_{a}^{e^{h_{z}}a}\frac{dx}{x}=h_{z},
\]
and $K_{0}(\sqrt{2/s})\ge c\,(1+\log s)$ for $s\ge1$, by positivity, continuity and $K_{0}(x)\sim\log(1/x)$ at $0$. Finally $(1-e^{-1})\Prob_{z}[T_{0}>t]\le1-\E_{z}[e^{-T_{0}/t}]$. For the last assertion, $\varrho_{0}^{2}\le2\varepsilon^{2}$, so $t/\varrho_{0}^{2}\ge T/64\varepsilon^{2}$.
\end{proof}

\subsection{Sectors, entrances and transitions}
For an arc $I$ and $h>0$ the \emph{sector} is $G(I,h):=\{x:\ 0<\hgt(x)\le h,\ \dir(x)\in I\}$; we always assume $\varrho_{0}e^{h}\le3\varepsilon$, so that $G(I,h)\subset\cl B(y,3\varepsilon)$, and we write $I^{+}$ for $I^{+h}$ when the sector is understood. For sectors $G^{j}=G(I_{j},h_{j})$, $1\le j\le n$, and an arm $X$, let $\tau_{1}$ be the hitting time of the closure of $G^{1}$ and $\tau_{j+1}$ the first hitting time of the closure of $G^{j+1}$ after $\tau_{j}$; these are stopping times, the \emph{data} of the arm, and
\[
\Sigma(G^{1},\dots,G^{n}):=\Av\cap\{\tau_{n}\le T\}.
\]
If an arm avoids $\sD_{0}$ during its duration and meets each of $n$ sectors within it, then $\Sigma$ holds for these sectors listed in the order of their first hitting times, and the data are these hitting times. Let
\[
\ent_{z}(G):=\min\Bigl(1,\,2\int_{I^{+}}p_{z}\Bigr),\qquad\hent_{z}(G):=\ent_{z}(G)+(1+h_{z})\,|I^{+}|,
\]
and for two sectors $G=G(I,h)$, $G'=G(I',h')$ whose \emph{gap} $\Delta(G,G'):=\dist(I,I')-\max(h,h')$ is positive,
\[
\btr(G\to G'):=\frac{2\,h\,|I'^{+}|}{\Delta(G,G')^{2}} .
\]
The gap is symmetric. We write $\btr_{j}:=\btr(G^{j}\to G^{j+1})$ and $\Delta_{j}:=\Delta(G^{j},G^{j+1})$.

\begin{lemma}[Entrance, transition, pairs]\label{l:ent}
\begin{itemize}
\item[(a)] $\Prob[\tau_{1}<T_{0}]\le\ent_{z}(G^{1})$.
\item[(b)] If $\Delta(G,G')>0$, $\tau$ is a stopping time with $X_{\tau}$ in the closure of $G$ on $\{\tau<T_{0}\}$, and $\tau'$ is the first hitting time of the closure of $G'$ after $\tau$, then $\Prob[\tau'<T_{0}\mid\cF_{\tau}]\le\btr(G\to G')$ on $\{\tau<T_{0}\}$. Consequently $\Prob[\tau_{l}<T_{0}]\le\ent_{z}(G^{1})\prod_{j<l}\btr_{j}$.
\item[(c)] If $\ang{\phi'-\phi-\pi}\le1.2$, then $p_{z}(\phi)\,p_{z}(\phi')\le\frac12$. If $|z-y|\ge2.4\,\varrho_{0}$, then $p_{z}\le1$.
\end{itemize}
\end{lemma}

\begin{proof}
(a) Lemma~\ref{l:log}(b) at $\tau_{1}$. (b) At $\tau$ the height is at most $h$ and the direction is in $I$. By the strong Markov property and Lemma~\ref{l:log}(b) at $\tau'$, the conditional probability is at most twice that of an exit direction in $I'^{+}$; by Lemma~\ref{l:log}(a) the density of the exit direction on $I'^{+}$ is at most $h\,\Delta(G,G')^{-2}$, because $I'^{+}$ is at a distance at least $\dist(I,I')-h'$ from $I$. (c) Of two directions as stated, one is at a distance at least $0.97$ from $\dir(z)$, where $p_{z}\le\min(1,1.07h_{z})$; the other has $p_{z}\le\frac1{2\pi}(1+2/h_{z})$; and $(1+2/u)\min(1,1.07u)\le3.14$ for $u>0$. If $h_{z}\ge\log2.4$, then $\frac1{2\pi}(1+2/h_{z})\le1$.
\end{proof}

\begin{lemma}[Entrance from a uniform start]\label{l:unif}
Let $G=G(I,h)$, $t\ge64\,\varepsilon^{2}$, and for a Brownian motion started at $x$ let $\tau$ be the hitting time of the closure of $G$. Then
\[
\frac1t\int_{\R^{2}}\Prob_{x}\bigl[\tau\le t,\ \tau<T_{0}\bigr]\,dx\ \le\ C\,|I^{+}|\,\lambda_{t}.
\]
\end{lemma}

\begin{proof}
For $x\in\sD_{0}$ the probability is $0$. For $\varrho_{0}<|x-y|<3\varepsilon$ it is at most $2\int_{I^{+}}p_{x}$. In the coordinates $u=\hgt(x)$, $\phi=\dir(x)$ we have $dx=\varrho_{0}^{2}e^{2u}du\,d\phi$, and $\int p_{x}(\phi')\,d\phi=1$ for every $\phi'$, by rotation; so these starts contribute at most $9\varepsilon^{2}|I^{+}|$ to the integral, and $\varepsilon^{2}\le t\lambda_{t}$ because $s\ge1+\log s$ for $s\ge1$. For $|x-y|\ge R:=3\varepsilon$ the path first hits $\cl B(y,R)$, at a time $\tau'\le t$ and at a point $x'$ with $|x'-y|\ge2.4\varrho_{0}$; from $x'$ the probability of $\{\tau<T_{0}\}$ is at most $2|I^{+}|$, by Lemma~\ref{l:ent}(a),(c). So the probability is at most $2|I^{+}|\Prob_{x}[\tau'\le t]$. As in the proof of Lemma~\ref{l:surv}, with $\kappa_{t}:=\sqrt{2/t}$,
\[
\Prob_{x}[\tau'\le t]\ \le\ e\,\E_{x}\bigl[e^{-\tau'/t}\bigr]=e\,\frac{K_{0}(\kappa_{t}|x-y|)}{K_{0}(\kappa_{t}R)},
\]
and, since $(xK_{1}(x))'=-xK_{0}(x)$ and $xK_{1}(x)\le1$,
\[
\int_{|x-y|\ge R}K_{0}(\kappa_{t}|x-y|)\,dx=\frac{2\pi}{\kappa_{t}^{2}}\,(\kappa_{t}R)\,K_{1}(\kappa_{t}R)\ \le\ \pi t .
\]
Finally $K_{0}(\kappa_{t}R)=K_{0}(\sqrt{2/s'})\ge c(1+\log s')\ge c/\lambda_{t}$ with $s'=t/9\varepsilon^{2}$.
\end{proof}

The factor $\lambda_{t}$ is the logarithm in the expected area of the Wiener sausage; the time limit is indispensable, the integral being infinite without it.

\begin{lemma}[Cuts]\label{l:cut}
Let $X$ be an arm, $0<g<S$ with $S+g\le T$, and $E_{1}\in\cF_{S-g}$.
\begin{itemize}
\item[(a)] \emph{Forward.} If $E_{2}$ is the event that the path $t\mapsto X_{S+g+t}$, $t\ge0$, belongs to a measurable set $\widetilde E_{2}$ of paths, then
\[
\Prob[E_{1}\cap E_{2}]\ \le\ \Prob[E_{1}]\cdot\frac{1}{4\pi g}\int_{\R^{2}}\Prob_{x}\bigl[\widetilde E_{2}\bigr]\,dx .
\]
\item[(b)] \emph{Reversed.} If $E_{3}$ is the event that the reversed path $r\mapsto X_{T-r}$, $0\le r\le T-S-g$, belongs to a measurable set $\widetilde E_{3}$ of paths on $[0,T-S-g]$, the same inequality holds for $E_{1}\cap E_{3}$ with $\widetilde E_{3}$.
\end{itemize}
\end{lemma}

\begin{proof}
By the Markov property at $S-g$, the position $X_{S+g}$ has, given $\cF_{S-g}$, the Gaussian density $p_{2g}(X_{S-g},\cdot)\le(4\pi g)^{-1}$, and by the Markov property at $S+g$ the path after $S+g$ is, given its starting point $b$, a Brownian motion started at $b$. This gives (a): the conditional probability of $E_{2}$ given $\cF_{S-g}$ is $\int p_{2g}(X_{S-g},b)\Prob_{b}[\widetilde E_{2}]\,db$; multiply by $\mathbf 1_{E_{1}}$ and integrate. For (b), let $T_{3}:=T-S-g$; the conditional probability of $E_{3}$ is $\int p_{2g}(X_{S-g},b)\,\Prob_{b}[(\omega_{T_{3}-r})_{0\le r\le T_{3}}\in\widetilde E_{3}]\,db$. The path measure of Brownian motion on $[0,T_{3}]$ started from Lebesgue measure is invariant under the reversal of time: for $f\ge0$ and a measurable set $A$ of paths,
\[
\int f(b)\,\Prob_{b}\bigl[(\omega_{T_{3}-r})_{r\le T_{3}}\in A\bigr]\,db=\int\E_{x}\bigl[f(\omega_{T_{3}});\ \omega\in A\bigr]\,dx ;
\]
for cylinder sets this is the symmetry of the transition density, and a monotone class argument extends it. With $f=p_{2g}(X_{S-g},\cdot)\le(4\pi g)^{-1}$ the right side is at most $(4\pi g)^{-1}\int\Prob_{x}[A]\,dx$.
\end{proof}

In (b) the reversed last part of the arm is not a Brownian motion started at the end point of the arm, which would be false; the Gaussian step across the buffer $(S-g,S+g)$ is integrated first, and the measure started from Lebesgue measure is $\sigma$-finite and not a probability. No independence of $E_{1}$ and $E_{3}$ is used.

\subsection{The two prices}

\begin{theorem}[Prices of an arm]\label{t:price}
There is an absolute constant $C$ such that for every arm, started at $z$ with a duration $T\ge64\,\varepsilon^{2}$, and all sectors $G^{1},\dots,G^{n}$, $1\le n\le3$, with $\Delta_{j}>0$ for $j<n$:
\begin{itemize}
\item[(a)] \emph{Finite-horizon price.}\quad $\displaystyle\Prob\bigl[\Sigma(G^{1},\dots,G^{n})\bigr]\ \le\ C\,\lambda_{T}\,\hent_{z}(G^{1})\prod_{j<n}\btr_{j}\cdot h_{n}$.
\item[(b)] \emph{Late price.} For $2^{12}\varepsilon^{2}\le\varsigma\le T$,
\[
\Prob\bigl[\Sigma(G^{1},\dots,G^{n})\cap\{\tau_{n}>\varsigma\}\bigr]\ \le\ C\,\Lambda(\varsigma,T)\,\lambda_{T}\,\hent_{z}(G^{1})\prod_{j<n}\btr_{j}\cdot h_{n}.
\]
\item[(c)] An arm without sectors has $\Prob[\Av]\le C_{\mathrm s}\min(1,h_{z}\lambda_{T})$.
\end{itemize}
\end{theorem}

There is no additive error and no restriction on the position of the data in $[0,T]$. In (a) the term $(1+h_{z})|I_{1}^{+}|$ of $\hent_{z}$ could be replaced by $|I_{1}^{+}|$; the form stated is the one that (b) needs, and it is used for both.

\begin{proof}
(c) is Lemma~\ref{l:surv} with $t=T$. Let $P_{\ast}:=\prod_{j<n}\btr_{j}\cdot h_{n}$, $a_{j}:=|I_{j}^{+}|$, $\tau_{0}:=0$ and $\tau_{n+1}:=\infty$.

\emph{Step 1: the end buffers.} The intervals $(a_{c}',a_{c}'+T/8)$, $a_{c}':=(2+c)T/8$, $c=0,1,2,3$, are disjoint and the data are at most three, so on $\Sigma$ one of them contains no datum. For $0\le c\le3$ and $0\le l\le n$ let $\Sigma_{c,l}$ be the part of $\Sigma$ on which $\tau_{l}\le a'_{c}$ and $\tau_{l+1}\ge a'_{c}+T/8$. The pairs $(c,l)$ form a deterministic list, $\Sigma$ is the union of the events $\Sigma_{c,l}$, and nothing below is conditioned on the choice of the empty interval. Put $S:=a'_{c}+T/16$ and $g:=T/32$.

\emph{The case $l=n$.} The last datum is at most $a'_{c}\le\frac58T$, and the arm avoids $\sD_{0}$ during the time $T/32$ after it. By Lemma~\ref{l:ent}(b) and Lemma~\ref{l:surv} at $\tau_{n}$,
\begin{equation}\label{e:ln}
\Prob[\Sigma_{c,n}]\ \le\ C_{\mathrm s}\,\lambda_{T}\,\ent_{z}(G^{1})\,P_{\ast}.
\end{equation}
\emph{The case $l<n$.} On $\Sigma_{c,l}$ two events hold. $E_{1}$: the first $l$ data are at most $S-2g$ and the arm avoids $\sD_{0}$ on $[0,S-g]$. $E_{3}$: there are times $r_{n}\le r_{n-1}\le\dots\le r_{l+1}\le T_{3}-g$, $T_{3}:=T-S-g$, at which the reversed path $\widetilde X_{r}:=X_{T-r}$ is in the closures of $G^{n},\dots,G^{l+1}$ respectively, and $\widetilde X$ avoids $\sD_{0}$ on $[0,T_{3}]$; take $r_{j}:=T-\tau_{j}$. By Lemma~\ref{l:cut}(b),
\[
\Prob[\Sigma_{c,l}]\ \le\ \Prob[E_{1}]\cdot\frac{8}{\pi T}\int\Prob_{x}\bigl[\widetilde E_{3}\bigr]\,dx .
\]
For the first part: if $l\ge1$ the arm avoids $\sD_{0}$ during the time $g$ after $\tau_{l}$, so $\Prob[E_{1}]\le\ent_{z}(G^{1})\prod_{j<l}\btr_{j}\cdot C_{\mathrm s}h_{l}\lambda_{T}$; if $l=0$, $\Prob[E_{1}]\le C_{\mathrm s}\min(1,h_{z}\lambda_{T})$, the arm avoiding $\sD_{0}$ up to the time $S-g\ge T/4$. For the last part: for a path started at $x$ let $\tilde\tau_{n}$ be the hitting time of the closure of $G^{n}$ and, for $j=n-1,\dots,l+1$, $\tilde\tau_{j}$ the first hitting time of the closure of $G^{j}$ after $\tilde\tau_{j+1}$. On $\widetilde E_{3}$, by induction $\tilde\tau_{j}\le r_{j}$; so $\tilde\tau_{n}\le T$, these times precede the hitting time of $\sD_{0}$, and the path avoids $\sD_{0}$ during the time $g$ after $\tilde\tau_{l+1}$. The times $\tilde\tau_{j}$ need not be the reversals of the data; only the inequalities are used. By Lemma~\ref{l:ent}(b), with the symmetry of the gaps, Lemma~\ref{l:surv}, and Lemma~\ref{l:unif} with $t=T$,
\[
\frac1T\int\Prob_{x}\bigl[\widetilde E_{3}\bigr]\,dx\ \le\ C\,a_{n}\,\lambda_{T}\prod_{j=l+1}^{n-1}\frac{2\,h_{j+1}\,a_{j}}{\Delta_{j}^{2}}\cdot C_{\mathrm s}\,h_{l+1}\,\lambda_{T}.
\]
In the product of the two parts each sector contributes its height once, each sector other than $G^{1}$ contributes $a_{j}$ once, and each $j<n$ other than $l$ contributes $2/\Delta_{j}^{2}$. For $0<l<n$ the factor $2/\Delta_{l}^{2}\ge2/\pi^{2}$ is missing and is inserted at the cost of a constant; for $l=0$ no factor is missing, and $a_{1}$ takes the place of $\ent_{z}(G^{1})$. Hence
\begin{equation}\label{e:lless}
\begin{aligned}
\Prob[\Sigma_{c,l}]\ &\le\ C\,\lambda_{T}^{3}\,\ent_{z}(G^{1})\,P_{\ast}\qquad(0<l<n),\\
\Prob[\Sigma_{c,0}]\ &\le\ C\,\lambda_{T}^{2}\min(1,h_{z}\lambda_{T})\,a_{1}\,P_{\ast}.
\end{aligned}
\end{equation}
Since $\lambda_{T}\le1$, \eqref{e:ln} and \eqref{e:lless} give (a).

\emph{Step 2: a late datum, not close to the end.} Let $\Sigma^{>}:=\Sigma\cap\{\tau_{n}>\varsigma\}$, and consider its part where $\tau_{n}\le\frac58T$. Let $t_{i}:=2^{-i}T$ and let $i\ge0$ be the index with $t_{i+1}<\tau_{n}\le t_{i}$; then $t_{i}>\varsigma$, so there are at most $1+\log_{2}(T/\varsigma)$ values of $i$. The data other than $\tau_{n}$ are at most two, so one of the three intervals $(t_{i+c+1},t_{i+c}]$, $c=1,2,3$, contains no datum; let $c$ be the smallest such index and $v:=t_{i+c+1}$. Then $\varsigma/16<v\le T/4$, no datum lies in $(v,2v]$, and with $l:=\#\{j\ge1:\tau_{j}\le v\}\le n-1$ the data $\tau_{l+1},\dots,\tau_{n}$ lie in $(2v,16v]$. Let $\Sigma_{i,c,l}$ be the corresponding part of $\Sigma^{>}$; the triples $(i,c,l)$ form a deterministic list. Put $S:=\frac32v$ and $g:=\frac14v$. On $\Sigma_{i,c,l}$ two events hold. $E_{1}$: the first $l$ data are at most $v$ and the arm avoids $\sD_{0}$ on $[0,\frac54v]$. $E_{2}$: the path $X'_{t}:=X_{\frac74v+t}$ meets the closures of $G^{l+1},\dots,G^{n}$ at its successive first hitting times $\tau'_{l+1}\le\dots\le\tau'_{n}$, with $\tau'_{l+1}\le16v$ and $\tau'_{n}\le\frac58T-\frac74v$, and avoids $\sD_{0}$ up to the time $T-\frac74v$. Indeed no hit of the closure of $G^{l+1}$ occurs in $[\tau_{l},2v]\supseteq[\frac74v,2v]$, so the hitting times of $X'$ are the data $\tau_{l+1},\dots,\tau_{n}$ of $X$: here there is equality. By Lemma~\ref{l:cut}(a), $\Prob[\Sigma_{i,c,l}]\le\Prob[E_{1}]\,(\pi v)^{-1}\int\Prob_{x}[\widetilde E_{2}]\,dx$.

The arm survives the time $v/4$ after $\tau_{l}$, or after $0$ if $l=0$. Since $v/4\ge\varrho_{0}^{2}$ and $v/8\varepsilon^{2}>\varsigma/128\varepsilon^{2}$, Lemma~\ref{l:surv} gives a factor at most $C_{\mathrm s}h(1+\log(v/8\varepsilon^{2}))^{-1}\le2C_{\mathrm s}h\lambda_{\varsigma}$, with $h=h_{l}$ or $h=h_{z}$. So $\Prob[E_{1}]\le\ent_{z}(G^{1})\prod_{j<l}\btr_{j}\cdot2C_{\mathrm s}h_{l}\lambda_{\varsigma}$ if $l\ge1$, and $\Prob[E_{1}]\le2C_{\mathrm s}h_{z}\lambda_{\varsigma}$ if $l=0$. After its last datum $X'$ avoids $\sD_{0}$ for a time at least $\frac38T$, so
\[
\Prob_{x}\bigl[\widetilde E_{2}\bigr]\ \le\ \Prob_{x}\bigl[\tau'_{l+1}\le16v,\ \tau'_{l+1}<T_{0}\bigr]\prod_{l<j<n}\btr_{j}\cdot C_{\mathrm s}h_{n}\lambda_{T},
\]
and by Lemma~\ref{l:unif} with $t=16v>\varsigma$, $\ (\pi v)^{-1}\int\Prob_{x}[\tau'_{l+1}\le16v,\ \tau'_{l+1}<T_{0}]\,dx\le C\,a_{l+1}\lambda_{\varsigma}$. In the product, for $l\ge1$ the factor $2/\Delta_{l}^{2}$ is missing and is inserted; for $l=0$ the entrance is $h_{z}a_{1}$. So
\[
\Prob[\Sigma_{i,c,l}]\ \le\ C\,\lambda_{\varsigma}^{2}\,\lambda_{T}\,\bigl(\ent_{z}(G^{1})+h_{z}a_{1}\bigr)P_{\ast},
\]
and the sum over $(i,c,l)$ is at most $C\Lambda(\varsigma,T)\lambda_{T}\hent_{z}(G^{1})P_{\ast}$.

\emph{Step 3: a late datum close to the end.} On $\Sigma\cap\{\tau_{n}>\frac58T\}$, an interval $(a'_{c},a'_{c}+T/8)$ of Step~1 without data has $\tau_{n}\ge a'_{c}+T/8$: for $c\le2$ because $a'_{c}\le T/2<\tau_{n}$, for $c=3$ because $\tau_{n}>a'_{3}$. So only the cases $l<n$ of Step~1 occur, and by \eqref{e:lless} the probability is at most $C\lambda_{T}^{3}\hent_{z}(G^{1})P_{\ast}$, with $\lambda_{T}^{2}\le\lambda_{\varsigma}^{2}\le\Lambda(\varsigma,T)$.
\end{proof}

A late datum costs, besides the escape $\lambda_{T}$ that every arm pays, a second escape, before the return, and an entrance from a spread-out start, each of order $\lambda_{t}$ at the time scale $t$ of the return; there are $1+\log_{2}(T/\varsigma)$ scales.

\subsection{Sums over sectors}\label{s:sums}
For $0<w\le1$ let $\cP(w)$ be the partition of the circle into $\lceil2\pi/w\rceil$ equal arcs; their length is between $0.86\,w$ and $w$.

\begin{lemma}[Sums over a partition]\label{l:sums}
Let $0<h\le w\le1$, and let the targets be the sectors $G(I,h)$, $I\in\cP(w)$.
\begin{itemize}
\item[(i)] Each direction lies in at most five of the arcs $I^{+}$; $|I^{+}|\le3w$; $\sum_{I}|I^{+}|\le32$; and $\sum_{I}\ent_{z}(G(I,h))\le10$ for every $z$.
\item[(ii)] Let $G^{0}=G(I_{0},h_{0})$ and $\Delta_{0}\ge2w$ with $h_{0}\le\Delta_{0}/2$. The sum of $\btr(G^{0}\to G(I,h))$ over the $I\in\cP(w)$ with $\dist(I_{0},I)\ge\Delta_{0}$ is at most $100\,h_{0}/\Delta_{0}$. For these $I$ the gap is at least $\frac12\dist(I_{0},I)$.
\item[(iii)] If moreover these $I$ are restricted to those contained in a fixed arc of length $\omega$, the sum is at most $60\,h_{0}(\omega+w)/\Delta_{0}^{2}$.
\end{itemize}
\end{lemma}

The proof is in the supplement. We now fix the sectors of a cell. Let
\begin{equation}\label{e:param}
\begin{gathered}
0<\eta\le10^{-2},\qquad0<h_{1}\le\eta,\qquad0<\varphi\le0.2,\\
h_{1}\le h_{3}\le\varphi/4,\qquad\varrho_{0}e^{h_{3}}\le3\varepsilon,
\end{gathered}
\end{equation}
and $\wit(\varphi,h_{3}):=\eta\,h_{1}^{2}\,h_{3}/\varphi$. Let $w_{\mathrm c}:=\min(\eta,\varphi/4)$ and $w_{3}:=\varphi/4$; let $I_{i}$ be the arcs of $\cP(w_{\mathrm c})$ and $I'_{k}$ those of $\cP(w_{3})$, and
\[
G_{i}:=G(I_{i},h_{1})\quad\text{(contact sectors)},\qquad G'_{k}:=G(I'_{k},h_{3})\quad\text{(third sectors)}.
\]
Let $J(i)$ be the set of the $j$ such that $I_{j}$ meets the closed $\eta$-neighbourhood of $I_{i}+\pi$; the relation $j\in J(i)$ is symmetric, and the arcs $I_{j}$, $j\in J(i)$, lie in an arc $I_{i}^{\op}$ of length at most $5\eta$ centred opposite to $I_{i}$. A triple $(i,j,k)$ is \emph{admissible} if $j\in J(i)$ and $I'_{k}$ is at a distance at least $\varphi/2$ from $I_{i}$ and from $I_{j}$. In an admissible triple the gap between the two contact sectors is at least $2$, and the gap between a contact sector and the third sector is at least half the distance of their arcs, hence at least $\varphi/4$. For $i$ and $k$ let $\Delta_{k}(i):=\dist(I'_{k},I_{i}^{\op})$ and
\[
\Xi_{k}(i)\ :=\sum_{\substack{j\in J(i)\\ (i,j,k)\ \text{admissible}}}\btr(G'_{k}\to G_{j}),
\]
which is $0$ if $I'_{k}$ is at a distance less than $\varphi/2$ from $I_{i}$.

\begin{lemma}[The sums of a cell]\label{l:facts}
Assume \eqref{e:param}. The following hold with absolute constants; $X$ and $Y$ are two arms.
\begin{itemize}
\item[(F1)] $\sum_{i}\hent_{z}(G_{i})\le C(1+h_{z})$ and $\sum_{k}\hent_{z}(G'_{k})\le C(1+h_{z})$.
\item[(F2)] For every $i$:\quad $\sum_{j\in J(i)}\btr(G_{i}\to G_{j})\le C\,h_{1}\eta$.
\item[(F3)] For every $i$: $\sum_{k}\btr(G_{i}\to G'_{k})\le C\,h_{1}/\varphi$, over the $k$ with $\dist(I'_{k},I_{i})\ge\varphi/2$. For every $k$: $\sum_{i}\btr(G'_{k}\to G_{i})\le C\,h_{3}/\varphi$, over the $i$ with $\dist(I_{i},I'_{k})\ge\varphi/2$.
\item[(F4)] $\Xi_{k}(i)\le C\,h_{3}\min(\varphi^{-1},\eta\varphi^{-2})$; $\ \Xi_{k}(i)\le C\,h_{3}\,\eta\,\Delta_{k}(i)^{-2}$ if $\Delta_{k}(i)\ge\varphi/2$; and
\[
\sum_{k}|I'^{\,+}_{k}|\,\Xi_{k}(i)\le C\,h_{3}\,\frac\eta\varphi\ \ (\text{every }i),\qquad\sum_{i}|I^{+}_{i}|\,\Xi_{k}(i)\le C\,h_{3}\,\frac\eta\varphi\ \ (\text{every }k).
\]
\item[(F5)] Suppose that $X$ and $Y$ start at the same point $z$, or that both start at a distance at least $2.4\varrho_{0}$ from $y$; let $h_{X}$, $h_{Y}$ be their starting heights and $H:=(1+h_{X})(1+h_{Y})$. Then
\begin{gather*}
\sum_{i}\sum_{j\in J(i)}\hent^{X}(G_{i})\,\hent^{Y}(G_{j})\ \le\ C\,H\,\eta,\\
\sum_{i}\ \sum_{k:\,\Delta_{k}(i)<1/2}\hent^{X}(G_{i})\,\hent^{Y}(G'_{k})\,\Xi_{k}(i)\ \le\ C\,H\,h_{3}\,\frac\eta\varphi .
\end{gather*}
\end{itemize}
\end{lemma}

In (F4) and in the second sum of (F5) the bound is an average over the direction of the third sector: no small bound holds at each such direction, because a third sector close to the opposite arc is followed by a contact sector at a cost of order $h_{3}\min(\varphi^{-1},\eta\varphi^{-2})$, which is not small compared with $h_{3}\eta/\varphi$ when $\varphi$ is small. The admissibility is part of the definition of $\Xi_{k}(i)$: without it a contact sector could overlap the third one.

\begin{proof}
(F1) is Lemma~\ref{l:sums}(i). (F2) is Lemma~\ref{l:sums}(iii) with $\omega\le5\eta$, $w=w_{\mathrm c}\le\eta$ and $\Delta_{0}=2.5$. (F3) is Lemma~\ref{l:sums}(ii) with $\Delta_{0}=\varphi/2$, which is at least $2w_{3}$ and $2w_{\mathrm c}$, and at least twice $h_{1}$ and $h_{3}$.

(F4) Every $I_{j}$ in $\Xi_{k}(i)$ is at a distance at least $\varphi/2$ from $I'_{k}$ and lies in $I_{i}^{\op}$. The first bound is (F3) and Lemma~\ref{l:sums}(iii) with $\omega\le5\eta$, $\Delta_{0}=\varphi/2$; the second is Lemma~\ref{l:sums}(iii) with $\Delta_{0}=\Delta_{k}(i)$. For the sum over $k$: the arcs $I'_{k}$ with $\Delta_{k}(i)<\varphi/2$ lie in an arc of length at most $5\eta+2\varphi$, so $\sum|I'^{\,+}_{k}|\le5(5\eta+3\varphi)$ over them, and with the first bound they contribute at most $Ch_{3}(\eta+\varphi)\min(\varphi^{-1},\eta\varphi^{-2})\le Ch_{3}\eta/\varphi$: use $\eta\varphi^{-2}$ if $\eta\le\varphi$ and $\varphi^{-1}$ otherwise. The other arcs are, on each side of $I_{i}^{\op}$, at distances at least $\varphi/2+0.86\,nw_{3}$, $n\ge0$, and $\sum_{n}3w_{3}(\varphi/2+0.86nw_{3})^{-2}\le C/\varphi$; with the second bound they contribute at most $Ch_{3}\eta/\varphi$. There is no logarithm at the passage between the two regimes. For the sum over $i$: exchange the sums. Each $j$ occurs for the $i\in J(j)$ only, by symmetry, and $\sum_{i\in J(j)}|I_{i}^{+}|\le C\eta$; so the sum is at most $C\eta$ times the sum of $\btr(G'_{k}\to G_{j})$ over the $j$ with $\dist(I_{j},I'_{k})\ge\varphi/2$, which is at most $Ch_{3}/\varphi$ by (F3).

(F5) Write $\hent=\ent+(1+h)a$ with $a$ the length of the enlarged arc, and expand the products into four terms. For $j\in J(i)$, and for $k$ with $\Delta_{k}(i)<\frac12$, every direction of the second enlarged arc is within $1.2$ of the opposite of every direction of the first. So in both cases of the hypothesis, by Lemma~\ref{l:ent}(c), $\ent^{X}(G)\,\ent^{Y}(G')\le4\,a\,a'$ for the two sectors concerned. Then: the terms $\ent\,\ent$ and $a\,a'$ are bounded by $\sum_{i}a_{i}\sum_{j\in J(i)}a_{j}\le C\eta$, respectively by $\sum_{i}a_{i}\sum_{k}a'_{k}\Xi_{k}(i)\le Ch_{3}\eta/\varphi$, using (F4); the terms $\ent^{X}(G_{i})\,a'$ by (F1) for $i$ and the sums over $j\in J(i)$, respectively over $k$ at a fixed $i$; and the terms $a_{i}\,\ent^{Y}$ by (F1) for the second index and the sums over $i\in J(j)$, respectively over $i$ at a fixed $k$, which is the second sum of (F4). No pointwise bound on the increased entrances is used; near $\sD_{0}$ there is none.
\end{proof}

\subsection{The estimates for a cell}\label{s:cell}
Assume \eqref{e:param}. Let $\mathcal X$ be a family of one or two independent arms. The \emph{witness} $\cW(\mathcal X)=\cW(\mathcal X;\varphi,h_{3})$ is the event that every arm of $\mathcal X$ avoids $\sD_{0}$ during its duration and that there is an admissible triple $(i,j,k)$ each of whose sectors $G_{i}$, $G_{j}$, $G'_{k}$ is met by an arm of $\mathcal X$ within its duration. For $\varsigma>0$ the \emph{late witness} $\cW^{\late}_{\varsigma}(\mathcal X)$ is the event that every arm avoids $\sD_{0}$ during its duration and that there is an admissible triple each of whose sectors is met by an arm within its duration, and one of whose sectors is met by no arm within the time $\varsigma$. Let $g_{i}:=4\exp(-(2^{i}-3)^{2}/4)$ and $g'_{i}:=4\exp(-(2^{i}-3)^{2}/264)$.

\begin{proposition}[Per cell]\label{p:cell}
Assume \eqref{e:param}, let all durations be at least $64\,\varepsilon^{2}$ and $\varsigma\ge2^{13}\varepsilon^{2}$. If $\varsigma$ is at least the largest of the durations of the arms, the late witness is empty. Otherwise the following bounds hold, with an absolute constant $C$; the bounds for $\cW$ do not involve $\varsigma$ and hold in both cases.
\begin{itemize}
\item[(a)] \emph{Two arms, near start.} For two independent arms $X$, $Y$ started at the same point $z$ with $\varrho_{0}<|z-y|\le16\varepsilon$, of durations $T_{X}$, $T_{Y}$:
\begin{align*}
\Prob\bigl[\cW(X,Y)\bigr]&\le C\,\wit\,\lambda_{T_{X}}\lambda_{T_{Y}},\\
\Prob\bigl[\cW^{\late}_{\varsigma}(X,Y)\bigr]&\le C\,\wit\,\Lambda\bigl(\varsigma,T_{X}\vee T_{Y}\bigr)\,\lambda_{T_{X}}\lambda_{T_{Y}}\qquad(\varsigma<T_{X}\vee T_{Y}).
\end{align*}
\item[(b)] \emph{Two arms, far start.} If instead $2^{i}\varepsilon<|z-y|\le2^{i+1}\varepsilon$ with $i\ge4$, and $\sigma$ is the hitting time of $\cl B(y,3\varepsilon)$ by one of the two arms, of duration at least $2^{13}\varepsilon^{2}$, then the two bounds of (a) hold for the intersections with $\{\sigma\le\varepsilon^{2}\}$, with the right sides multiplied by $(i+2)\,g_{i}$.
\item[(c)] \emph{One arm.} For a single arm of duration $T$ started at $z$ with $\varrho_{0}<|z-y|\le2^{7}\varepsilon$: $\ \Prob[\cW(X)]\le C\wit\lambda_{T}$ and, for $\varsigma<T$, $\Prob[\cW^{\late}_{\varsigma}(X)]\le C\wit\Lambda(\varsigma,T)\lambda_{T}$. If $2^{i}\varepsilon<|z-y|\le2^{i+1}\varepsilon$ with $i\ge7$, $T\ge2^{13}\varepsilon^{2}$ and $\sigma$ is the hitting time of $\cl B(y,3\varepsilon)$, the same bounds hold for the intersections with $\{\sigma\le66\varepsilon^{2}\}$, multiplied by $g'_{i}$.
\end{itemize}
\end{proposition}

The first bound of (a) applies to all durations that are at least $64\varepsilon^{2}$: there is no macroscopic lower bound, but the microscopic one remains. Applied to the durations $T_{X}\wedge\varsigma$ and $T_{Y}\wedge\varsigma$ it is the estimate for arms \emph{cut} at the time $\varsigma$, which Section~\ref{s:loc} uses.

\begin{proof}
\emph{Step 1: from the witness to chains.} On $\cW(\mathcal X)$ fix an admissible triple as in the definition, allocate each of its three sectors to an arm that meets it, and list the sectors of each arm in the order of their first hitting times. Then, for each arm, the event $\Sigma$ of its sectors in this order holds, with these hitting times as data. So $\cW(\mathcal X)$ is contained in the union, over the admissible triples, the allocations and the orders, of the intersections of the events $\Sigma$ of the arms; the arms are independent; and two consecutive sectors of an order have a positive gap. On $\cW^{\late}_{\varsigma}(\mathcal X)$ the sector that no arm meets within the time $\varsigma$ is allocated to an arm whose first hitting time of it exceeds $\varsigma$; so the last datum of that arm exceeds $\varsigma$, and its duration $T$ exceeds $\varsigma$. In particular the late witness is empty if no duration exceeds $\varsigma$; and Theorem~\ref{t:price}(b) applies to that arm, with $\Lambda(\varsigma,T)$ at most its value at the largest duration. By Theorem~\ref{t:price}, the probability of $\cW(\mathcal X)$ is at most the sum, over the allocations and the orders, of
\[
C\prod_{\text{arms}}\lambda_{T}\cdot\sum_{(i,j,k)\ \text{adm.}}\ \prod_{\text{arms}}\Bigl[\hent(\text{first})\prod\btr\cdot h_{\text{last}}\Bigr],
\]
an arm without sectors contributing $1+h_{z}$ in place of the bracket; and for $\cW^{\late}_{\varsigma}$ the same with one more factor $\Lambda(\varsigma,T)$, for the arm that is late. It remains to bound the sum over the admissible triples by $C\wit$ for each allocation and order.

\emph{Step 2: the allocations, for (a).} Here $h_{z}\le\log16$ for both arms, and (F5) applies with the same start. Up to the labelling of the arms and the exchange of the first two indices, which is a symmetry of the admissible triples, there are six cases. We give in full the two in which an arm meets the third sector before a contact sector that lies opposite to the first contact; they are the ones that need the averaged bounds.

\emph{$X$ has $1$; $Y$ has $3$, then $2$.} The sum is $h_{1}\cdot h_{1}\sum_{i}\sum_{k}\hent^{X}(G_{i})\,\hent^{Y}(G'_{k})\,\Xi_{k}(i)$: the heights are those of $G_{i}$ and of the last sector $G_{j}$ of $Y$, and the sum over the admissible $j$ of the transitions from $G'_{k}$ is $\Xi_{k}(i)$. For the $k$ with $\Delta_{k}(i)\ge\frac12$, $\Xi_{k}(i)\le Ch_{3}\eta$ by (F4), and (F1) for each arm gives at most $Ch_{1}^{2}h_{3}\eta\le C\wit$. For the $k$ with $\Delta_{k}(i)<\frac12$ the third sector is close to the opposite of the first contact, the two entrances are those of nearly opposite directions, and the second sum of (F5) gives $Ch_{1}^{2}h_{3}\eta/\varphi=C\wit$.

\emph{$X$ has $1$, then $3$, then $2$.} The sum is $h_{1}\sum_{i}\hent(G_{i})\sum_{k}\btr(G_{i}\to G'_{k})\,\Xi_{k}(i)$, over the $k$ with $\dist(I'_{k},I_{i})\ge\varphi/2$. For $\Delta_{k}(i)\ge\frac12$: $\Xi_{k}(i)\le Ch_{3}\eta$, and (F3) gives $h_{1}/\varphi$. For $\Delta_{k}(i)<\frac12$: the gap between $G_{i}$ and $G'_{k}$ is at least $2$, so $\btr(G_{i}\to G'_{k})\le h_{1}|I'^{\,+}_{k}|$, and the first sum of (F4) gives $h_{1}h_{3}\eta/\varphi$. With (F1), the sum is at most $C\wit$ in both ranges.

The four other cases are immediate. \emph{$X$ has $1$; $Y$ has $2$, then $3$}: (F3) from $G_{j}$ over the admissible $k$, then the first sum of (F5); heights $h_{1}$, $h_{3}$. \emph{$X$ has $1$, then $2$; $Y$ has $3$}: (F2), (F1) for each arm; heights $h_{1}$, $h_{3}$; the result $C\eta h_{1}^{2}h_{3}$ is at most $C\wit$. \emph{$X$ has $1$, $2$, $3$ in this order}: (F3) from $G_{j}$, (F2), (F1); height $h_{3}$. \emph{$X$ has $3$, $1$, $2$ in this order}: (F2) over $J(i)$, (F3) from $G'_{k}$ over the admissible $i$, (F1); height $h_{1}$. In the last two cases the arm $Y$ has no sector.

\emph{Step 3: far starts, for (b).} Let $Z$ be the arm of the statement and $Z'$ the other. The sectors lie in $\cl B(y,3\varepsilon)$, so $Z$ has no datum before $\sigma$. On $\{\sigma\le\varepsilon^{2}\}$, by the strong Markov property the path of $Z$ after $\sigma$ is an arm started at a point at the distance $3\varepsilon$ from $y$, of height at most $\log3$, with the duration $T_{Z}-\sigma\ge T_{Z}-\varepsilon^{2}$, which is known at the time $\sigma$; the events of $Z$ are events of this arm, and a datum of $Z$ larger than $\varsigma$ is a datum of this arm larger than $\varsigma-\varepsilon^{2}\ge\varsigma/2$; if there is one, $T_{Z}>\varsigma$, so $\varsigma/2\le T_{Z}-\sigma$ and the late price applies to this arm with the threshold $\varsigma/2$. Theorem~\ref{t:price} is uniform in the start and the duration, and $\lambda_{T_{Z}-\varepsilon^{2}}\le2\lambda_{T_{Z}}$, $\Lambda(\varsigma/2,T)\le8\Lambda(\varsigma,T)$ for $\varsigma\le T$. So Steps~1 and~2 apply conditionally on the path of $Z$ up to $\sigma$, with these changes: both starts are at a distance at least $2.4\varrho_{0}$ from $y$, which is the second case of (F5); and the arm $Z'$, which starts at $z$, carries the factor $1+h_{z}\le C(i+2)$, in (F1), in the factor $H$ of (F5), or as an arm without sectors; the restarted arm carries $1+\log3$. The restart is what removes the starting height of $Z$: this is why far cells obey the estimate of the near ones. Finally $\Prob[\sigma\le\varepsilon^{2}]\le g_{i}$, by the Gaussian maximal inequality, the arm having to travel the distance $(2^{i}-3)\varepsilon$.

\emph{Step 4: one arm, for (c).} For a near start the three orders of a single arm in Step~2, and their images under the exchange of the first two indices, give the bounds, with $h_{z}\le\log2^{7}$. For a far start the arm is restarted at $\sigma$ as in Step~3, on $\{\sigma\le66\varepsilon^{2}\}$. The restarted arm starts at the distance $3\varepsilon$ from $y$ and has the duration $T-\sigma\ge T-66\varepsilon^{2}\ge64\varepsilon^{2}$, with $\lambda_{T-66\varepsilon^{2}}\le2\lambda_{T}$ because $T\ge2^{13}\varepsilon^{2}$. For the late witness: a datum of the arm larger than $\varsigma$ is a datum of the restarted arm larger than $\varsigma-66\varepsilon^{2}\ge\varsigma/2$, because $\varsigma\ge2^{13}\varepsilon^{2}$; if there is one, then $T>\varsigma$, so the restarted arm has a duration $T-\sigma>\varsigma/2$; and $\varsigma/2\ge2^{12}\varepsilon^{2}$. So Theorem~\ref{t:price}(b) applies to the restarted arm with the threshold $\varsigma/2$, and $\Lambda(\varsigma/2,T-\sigma)\le\Lambda(\varsigma/2,T)\le8\Lambda(\varsigma,T)$. Finally $\Prob[\sigma\le66\varepsilon^{2}]\le g'_{i}$.
\end{proof}

The witnesses of Section~\ref{s:geo} are stated with three points of the path. The next lemma replaces the points by sectors; the conditions \eqref{e:param} hold for every element of the witness list, by Lemma~\ref{l:list}.

\begin{lemma}[From points to sectors]\label{l:pts}
Let $m\ge m_{2}$, let $(\varphi,h_{3},w)$ be an element of the witness list $\fW_{m}$ and $y=B(r)+v$ a cell of a root at the time $r$. Let $\cW(y;\varphi,h_{3})$ be the witness $\cW(\mathcal X;\varphi,h_{3})$ of this section for the family $\mathcal X$ of the arms of the root, started at the origin, and the disc $\cl B(v,\varrho_{0})=\sD_{0}-B(r)$. Then
\[
\cV(y;\varphi,h_{3})\ \subseteq\ \cW(y;\varphi,h_{3}),\qquad\text{so that}\qquad\widehat\cM^{\mathrm{pt}}_{m}(\varepsilon)\ \le\ \widehat\cM_{m}(\varepsilon),
\]
where the \emph{majorant} $\widehat\cM_{m}(\varepsilon)$ is defined as $\widehat\cM^{\mathrm{pt}}_{m}(\varepsilon)$ in Definition~\ref{d:wit}, with the indicator of $\cW(y;\varphi,h_{3})$ in place of that of $\cV(y;\varphi,h_{3})$.
\end{lemma}

\begin{proof}
The set $K-B(r)$ is the union of the traces of the arms of the root, so on $\cV$ the arms avoid $\sD_{0}-B(r)$ during their durations, and each of the points $p_{i}-B(r)$, $i=1,2,3$, is a point of an arm. A translation changes neither the distance of a point to the centre of the disc nor its direction from it: the height and the direction of $p_{i}-B(r)$ about $v$ are those of $p_{i}$ about $y$, and the height is positive. We keep the notation $p_{i}$ for the translated points. With the arcs of Section~\ref{s:sums}, of lengths at most $w_{\mathrm c}=\min(\eta,\varphi/4)$ and $w_{3}=\varphi/4$: let $I_{i}\ni\dir(p_{1})$, $I_{j}\ni\dir(p_{2})$ and $I'_{k}\ni\dir(p_{3})$. Then $p_{1}\in G_{i}$, $p_{2}\in G_{j}$, $p_{3}\in G'_{k}$; $I_{j}$ meets the $\eta$-neighbourhood of $I_{i}+\pi$, so $j\in J(i)$; and $I'_{k}$ is at a distance at least $\varphi-\frac\varphi4-\frac\varphi4$ from $I_{i}$ and from $I_{j}$. The triple is admissible and each of its sectors is met by an arm.
\end{proof}

At each cell the indicator is that of a union over the admissible triples, not a sum over them. Only $\widehat\cM_{m}$ is used afterwards; it is a random variable, a sum of indicators of events on the hitting times of closed sets by the arms, and pathwise a finite sum, finitely many cells being designated.

\section{First moments: short-lived holes and the mass of the ratio measure}\label{s:first}

By Sections~\ref{s:geo} and~\ref{s:prices}, the points of the diagram with a short relative lifetime are dominated by a weighted number of cells with a witness, and the probability of a witness at a cell is known. This section adds up: over the cells, the list and the roots at one level (Theorem~\ref{t:level}), and over the grid of levels (Theorem~\ref{t:mean}). The bound holds in every stratum $m\ge m_{2}$, with no exceptional root and no additive remainder, so it covers all relative lifetimes below a fixed threshold, however short. In the limit it gives the behaviour of the ratio measure $\rho$ of Section~\ref{s:fg} near $1$, hence the finiteness of its mass, of $\ctot$, and the expansion of $c(\kappa)$ at $\kappa=1$ (Theorem~\ref{t:rho}).

\subsection{One level}
The roots, the durations of their arms and the survival factors $\lambda_{t}=(1+\log(t/64\varepsilon^{2}))^{-1}$ are those of Sections~\ref{ss:roots} and~\ref{s:setting}.

\begin{lemma}[Sums over the roots]\label{l:roots8}
There is $\varepsilon_{8}>0$ such that for $\varepsilon\le\varepsilon_{8}$ and $\varepsilon\le\varsigma\le\frac12$: $\ \lambda_{\varsigma}\le2/\ell$ and, the sums being over the kept roots, with the durations $T_{X}$, $T_{Y}$ of their two arms,
\[
\sum_{k}\lambda_{T_{X}}\lambda_{T_{Y}}\ \le\ C\,\varepsilon^{-2}\ell^{-2},\qquad\sum_{k}\lambda_{T_{X}\wedge\varsigma}\,\lambda_{T_{Y}\wedge\varsigma}\ \le\ C\,\varepsilon^{-2}\ell^{-2}.
\]
\end{lemma}

\begin{proof}
$1+\log(\varsigma/64\varepsilon^{2})\ge\ell-\log64\ge\ell/2$. By Lemma~\ref{l:roots}(a), one arm has a duration at least $\frac12$; its factor is at most $1/\ell$ in the first sum and $\lambda_{\varsigma}$ in the second. The other has a duration in $[j\varepsilon^{2},(j+1)\varepsilon^{2})$ with $j\ge64$, each $j$ at most twice, and its factor is at most $(1+\log(j/64))^{-1}$ in the first sum and at most $\max\{\lambda_{\varsigma},(1+\log(j/64))^{-1}\}$ in the second. Now $\sum_{j=64}^{N}(1+\log(j/64))^{-1}\le CN(1+\log(N/64))^{-1}$ for $N\ge64$; with $N=n_{\varepsilon}$ this gives the first bound, and with $N=\varsigma\varepsilon^{-2}$, together with the at most $n_{\varepsilon}$ roots whose two arms are longer than $\varsigma$, the second: $C\varepsilon^{-2}\lambda_{\varsigma}^{2}$.
\end{proof}

\begin{theorem}[The majorant at one level]\label{t:level}
There are absolute constants $C$ and $\varepsilon_{9}\in(0,\min(\varepsilon_{8},2^{-13})]$ such that for $\varepsilon\le\varepsilon_{9}$ and every stratum $m\ge m_{2}$, with $q=2^{-m-1}$,
\[
b_{\varepsilon}\,\E\bigl[\widehat\cM_{m}(\varepsilon)\bigr]\ \le\ C\,q^{7/6}.
\]
Consequently $b_{\varepsilon}\E^{\ast}[N^{\bal}_{m}(\varepsilon)]\le Cq^{7/6}$, where $\E^{\ast}$ is the upper expectation.
\end{theorem}

For comparison, let $P_{m}(\varepsilon):=N^{>1+q}(\varepsilon)-N^{>1+2q}(\varepsilon)$ be the number of all the pockets of the stratum $m$. At fixed $q$, $b_{\varepsilon}P_{m}(\varepsilon)$ converges almost surely and in $L^{2}$ to $c(1+q)-c(1+2q)$ (Theorem~\ref{t:gap}(a)), and by Theorem~\ref{t:rho}(c) this limit is $2Lq+O(q^{7/6})$, with $L\ge\cin>0$. So, for small $q$,
\[
\limsup_{\varepsilon\downarrow0}\ \frac{\E^{\ast}\bigl[N^{\bal}_{m}(\varepsilon)\bigr]}{\E\bigl[P_{m}(\varepsilon)\bigr]}\ \le\ C\,q^{1/6}:
\]
in mean, and in the limit $\varepsilon\downarrow0$ at fixed $q$, the balanced pockets are at most a fraction of order $q^{1/6}$ of the pockets of their stratum.

\begin{proof}
Fix a kept root and an element $(\varphi,h_{3},w)$ of $\fW_{m}$; it satisfies \eqref{e:param}, by Lemma~\ref{l:list}. A cell with $|v|\le\varrho_{0}$ has no witness, the root being in $\sD_{0}$. There are at most $Cq^{-2}$ cells with $\varrho_{0}<|v|\le16\varepsilon$, and for each of them $\Prob[\cW]\le C\wit\lambda_{T_{X}}\lambda_{T_{Y}}$ by Proposition~\ref{p:cell}(a). For $i\ge4$ there are at most $C4^{i}q^{-2}$ cells with $2^{i}\varepsilon<|v|\le2^{i+1}\varepsilon$, and for each of them the probability that it is designated and has a witness is at most $C(i+2)g_{i}\wit\lambda_{T_{X}}\lambda_{T_{Y}}$ by Proposition~\ref{p:cell}(b), the designating arm having a duration at least $\frac12\ge2^{13}\varepsilon^{2}$; and $\sum_{i}4^{i}(i+2)g_{i}<\infty$. So the expected number of the designated cells of the root with a witness for this element is at most $Cq^{-2}\wit\lambda_{T_{X}}\lambda_{T_{Y}}$. At an end, Proposition~\ref{p:cell}(c) gives in the same way $Cq^{-2}\wit\lambda_{1}$, with $\sum_{i\ge7}4^{i}g'_{i}<\infty$. Sum over the list, with $\sum w\,\wit\le Cq^{2+7/6}$ (Lemma~\ref{l:list}), and over the roots, with Lemma~\ref{l:roots8}:
\[
\E\bigl[\widehat\cM_{m}(\varepsilon)\bigr]\ \le\ C\,q^{7/6}\bigl(\varepsilon^{-2}\ell^{-2}+\ell^{-1}\bigr).
\]
The last statement follows from Proposition~\ref{p:major} and Lemma~\ref{l:pts}.
\end{proof}

\subsection{Short-lived holes in mean}
For $a>0$ let $J_{a}(\varepsilon)$ be the number of the points $(b,\delta)$ of $\Dgm$ with $\varepsilon<\delta\le2\varepsilon$ and $\frac a2<1-\frac b\delta\le a$. Recall $\theta_{0}=1-2^{-m_{2}-1}$.

\begin{theorem}[Short-lived holes in mean]\label{t:mean}
There is an absolute constant $C$ such that for $\varepsilon\le\varepsilon_{9}/2$:
\begin{itemize}
\item[(a)] $b_{\varepsilon}\,\E[J_{a}(\varepsilon)]\le C\,a^{1/6}$ for every $a=2^{-n}$ with $n>m_{2}$;
\item[(b)] $b_{\varepsilon}\,\E[D_{\theta}(\varepsilon,2\varepsilon)]\le C\,(1-\theta)^{1/6}$ for every $\theta\in[\theta_{0},1)$.
\end{itemize}
\end{theorem}

\begin{proof}
(a) By Proposition~\ref{p:grid}(a),(b), Proposition~\ref{p:major} and Lemma~\ref{l:pts}, pathwise,
\[
J_{a}(\varepsilon)\ \le\ \sum_{i}\ \sum_{m=n}^{n+2}\widehat\cM_{m}(u_{i}),
\]
over the at most $18/a$ levels $u_{i}\in[\varepsilon/2,2\varepsilon]$ of the grid. Theorem~\ref{t:level} applies at each level, the strata have $q\le a/2$, and $b_{\varepsilon}\le5\,b_{u}$ for $\varepsilon/2\le u\le2\varepsilon$ and small $\varepsilon$; this gives $C(18/a)\cdot3\cdot5\cdot a^{7/6}$. (b) A point counted by $D_{\theta}(\varepsilon,2\varepsilon)$ is counted by $J_{a}(\varepsilon)$ for the dyadic $a$ with $\frac a2<1-\frac b\delta\le a$, and $a<2(1-\theta)\le2^{-m_{2}}$; so $D_{\theta}(\varepsilon,2\varepsilon)\le\sum_{a<2(1-\theta)}J_{a}(\varepsilon)$, and $\sum_{a<2(1-\theta)}a^{1/6}\le C(1-\theta)^{1/6}$, the sums being over the dyadic $a$.
\end{proof}

The sum over $a$ has no lower limit: this is where the absence of a remainder in the prices of Section~\ref{s:prices} is used. With Theorem~\ref{t:D}, Theorem~\ref{t:mean}(b) is Theorem~\ref{t:introD} of the introduction.

\subsection{The ratio measure near 1 and the end-point expansion}
In this subsection the letter $q$ is the ratio variable of the measure $\rho$, as in Section~\ref{s:fg}, and not the parameter of a stratum. Recall from Section~\ref{s:fg} the limit $\mu$ of the rescaled diagrams and the ratio measure $\rho$ on $[0,1)$, with $\mu=\rho(dq)\,2\beta^{-3}d\beta$ in the coordinates $q=\alpha/\beta$ and $\beta$, and
\[
c(\kappa)=\int_{[0,1)}\bigl(\kappa^{-2}-q^{2}\bigr)_{+}\rho(dq)\quad(\kappa>1),\qquad\ctot=\int_{[0,1)}(1-q^{2})\,\rho(dq).
\]

\begin{theorem}[The ratio measure near $1$; the end point]\label{t:rho}
Let $L:=\rho([0,1))$, the total mass of the ratio measure.
\begin{itemize}
\item[(a)] $\rho((\theta,1))\le C\,(1-\theta)^{1/6}$ for $\theta_{0}\le\theta<1$.
\item[(b)] $L<\infty$, and $\ctot\le L$. With $c(1):=\ctot$, the function $c$ is continuous on $[1,\infty)$.
\item[(c)] For $\kappa>1$ and $h:=1-\kappa^{-2}$,
\[
\ctot-c(\kappa)=\int_{[0,1)}\min\bigl(h,\,1-q^{2}\bigr)\,\rho(dq),\qquad\ctot\,h\ \le\ \ctot-c(\kappa)\ \le\ L\,h,
\]
and $\ 0\le L\,h-\bigl(\ctot-c(\kappa)\bigr)\le C\,h^{7/6}$. In particular $\ctot-c(\kappa)\le2L(\kappa-1)$ and
\[
\lim_{\kappa\downarrow1}\frac{\ctot-c(\kappa)}{\kappa-1}=2L .
\]
\end{itemize}
\end{theorem}

So the decrement $\ctot-c(\kappa)$ has the slope $2L$ at the end point: the profile $c$ has the right derivative $-2L$ at $\kappa=1$. The power $\frac76$ bounds the remainder.

\begin{proof}
(a) By \eqref{e:open5}, which holds on $\Ofg$, by Fatou's lemma, as in the proof of Theorem~\ref{t:crit}(c), and by Theorem~\ref{t:mean}(b),
\[
\tfrac34\,\rho((\theta,1))\ \le\ \liminf_{\varepsilon\downarrow0}\,b_{\varepsilon}\,\E\bigl[D_{\theta}(\varepsilon,2\varepsilon)\bigr]\ \le\ C\,(1-\theta)^{1/6}.
\]
(b) $\rho([0,\theta_{0}])<\infty$ by Proposition~\ref{p:rho}(i), and $\rho((\theta_{0},1))<\infty$ by (a); and $1-q^{2}\le1$. The continuity on $(1,\infty)$ is Theorem~\ref{t:gap}(b), and at $1$ it is Theorem~\ref{t:gap}(c), now that $\ctot<\infty$. (c) The integrand $(1-q^{2})-(\kappa^{-2}-q^{2})_{+}$ is $h$ if $q^{2}\le\kappa^{-2}$ and $1-q^{2}<h$ otherwise. It lies between $h(1-q^{2})$ and $h$, which gives the two bounds. Next,
\[
L\,h-\bigl(\ctot-c(\kappa)\bigr)=\int\bigl(h-(1-q^{2})\bigr)_{+}\rho(dq)\ \le\ h\,\rho\bigl((\sqrt{1-h},1)\bigr).
\]
If $\sqrt{1-h}\ge\theta_{0}$, this is at most $Ch(1-\sqrt{1-h})^{1/6}\le Ch^{7/6}$, by (a). Otherwise $h>1-\theta_{0}^{2}$ and it is at most $Lh\le L(1-\theta_{0}^{2})^{-1/6}h^{7/6}$. Finally $h=(\kappa-1)(\kappa+1)\kappa^{-2}\le2(\kappa-1)$, and $h/(\kappa-1)\to2$.
\end{proof}

The measure $\rho$ and its mass can be read on the shapes themselves.

\begin{proposition}[The ratio measure in terms of the shapes]\label{p:shape}
For a shape $\sigma$ let $(B_{i},H_{i})_{i}$ be the bars of the erosion of $D_{\sigma}$, that is, the points of the diagram of Section~\ref{s:conv} for the function $\operatorname{dist}(\cdot,\partial D_{\sigma})$ on $D_{\sigma}$. Then, for $\kappa\ge1$,
\[
c(\kappa)=\frac\pi2\int\cL(d\sigma)\sum_{i}\Bigl(\frac{H_{i}^{2}}{\kappa^{2}}-B_{i}^{2}\Bigr)_{+},\qquad L=\frac\pi2\int\cL(d\sigma)\sum_{i}H_{i}^{2} .
\]
More generally, for every Borel set $E\subseteq[0,1)$,
\[
\rho(E)=\frac\pi2\int\cL(d\sigma)\sum_{i}H_{i}^{2}\,\mathbf 1\Bigl\{\frac{B_{i}}{H_{i}}\in E\Bigr\},
\]
the integrand being defined and measurable outside an $\cL$-null set of shapes.
\end{proposition}

\begin{proof}
By (D) for the erosion of $D_{\sigma}$, $R_{\sigma}(t,\kappa t)$ is the number of the bars with $B_{i}\le t<H_{i}/\kappa$, for $\kappa>1$, and $m(\sigma,t)$ the number of those with $B_{i}\le t<H_{i}$; and $\int_{0}^{\infty}2t\,\mathbf 1\{B_{i}\le t<H_{i}/\kappa\}\,dt=(H_{i}^{2}/\kappa^{2}-B_{i}^{2})_{+}$. This gives the first formula, the sums being measurable in $\sigma$ as integrals of the ranks. With $h=1-\kappa^{-2}$, a bar contributes $H_{i}^{2}-B_{i}^{2}-(H_{i}^{2}/\kappa^{2}-B_{i}^{2})_{+}=\min\{hH_{i}^{2},\,H_{i}^{2}-B_{i}^{2}\}$ to $\ctot-c(\kappa)$, so
\[
\frac{\ctot-c(\kappa)}{h}=\frac\pi2\int\cL(d\sigma)\sum_{i}\min\Bigl\{H_{i}^{2},\ \frac{H_{i}^{2}-B_{i}^{2}}{h}\Bigr\}.
\]
As $h\downarrow0$ each summand increases to $H_{i}^{2}$, and the left side tends to $L$ by Theorem~\ref{t:rho}(c); conclude by monotone convergence.

\emph{The measure.} For $0<x<1$ and a shape $\sigma$ let
\[
g_{\sigma}(x):=\sum_{i}\bigl(xH_{i}^{2}-B_{i}^{2}\bigr)_{+}=\int_{0}^{\infty}2t\,R_{\sigma}\bigl(t,x^{-1/2}t\bigr)\,dt,
\]
the equality being the computation above with $\kappa=x^{-1/2}$; it is measurable in $\sigma$ and nondecreasing in $x$. Let $\mathcal S$ be the set of the shapes with $g_{\sigma}(x)<\infty$ for every rational $x\in(0,1)$, hence for every $x\in(0,1)$; it is measurable, and $\cL(\mathcal S)=1$ because $c(\kappa)<\infty$ for $\kappa>1$. For $\sigma\in\mathcal S$ the measure $\nu_{\sigma}:=\sum_{i}H_{i}^{2}\,\delta_{B_{i}/H_{i}}$ on $[0,1)$ has $\int(x-q^{2})_{+}\,\nu_{\sigma}(dq)=g_{\sigma}(x)$. We use the following fact, for $\nu_{\sigma}$ and then for two other measures. \emph{Let $\nu$ be a measure on $[0,1)$ such that $g(x):=\int(x-q^{2})_{+}\,\nu(dq)$ is finite for $0<x<1$. Then, for every $x\in(0,1)$, $\nu([0,\sqrt x\,])$ is finite and is the right derivative of $g$ at $x$.} Indeed $(x'-x)\,\nu([0,\sqrt x\,])\le g(x')$ for $x<x'<1$; the quotients $[(x'-q^{2})_{+}-(x-q^{2})_{+}]/(x'-x)$ decrease to $\mathbf 1\{q^{2}\le x\}$ as $x'\downarrow x$, and they are at most $\mathbf 1\{q^{2}<x'\}$; apply dominated convergence. So $\sigma\mapsto\nu_{\sigma}([0,q])$ is finite and measurable on $\mathcal S$ for every $q\in(0,1)$, as a limit of difference quotients of $g_{\sigma}$. By a monotone class argument on each interval $[0,q]$, and then by monotone convergence as $q\uparrow1$, $\sigma\mapsto\nu_{\sigma}(E)$ is measurable on $\mathcal S$ for every Borel set $E\subseteq[0,1)$. Hence $\widetilde\rho(E):=\frac\pi2\int_{\mathcal S}\nu_{\sigma}(E)\,\cL(d\sigma)$ is a measure on $[0,1)$, the right side of the statement. By Tonelli's theorem, the first formula of the statement and Proposition~\ref{p:rho}(iii), for $0<x<1$,
\[
\int(x-q^{2})_{+}\,\widetilde\rho(dq)=\frac\pi2\int g_{\sigma}(x)\,\cL(d\sigma)=c\bigl(x^{-1/2}\bigr)=\int(x-q^{2})_{+}\,\rho(dq)<\infty .
\]
By the fact above, applied to $\widetilde\rho$ and to $\rho$, the two measures have the same finite value on $[0,\sqrt x\,]$ for every $x\in(0,1)$. The intervals $[0,q]$, $0<q<1$, form a $\pi$-system that generates the Borel sets of $[0,1)$ and whose union is $[0,1)$; so $\widetilde\rho=\rho$.
\end{proof}

So the sum of the squared death radii of the bars of a shape of Werner's law has the finite mean $2L/\pi$, and $\rho$ is the mean, under Werner's law, of the measure that puts the mass $\frac\pi2H_{i}^{2}$ at the ratio $B_{i}/H_{i}$ of each bar of the shape. The proof also shows that $\rho([0,\sqrt x\,])$ is the right derivative at $x$ of the convex function $x\mapsto c(x^{-1/2})$ on $(0,1)$: the profile $c$ determines $\rho$, hence the limit $\mu$ of the diagram.

\section{Localisation in time and the strong law}\label{s:loc}

The estimates of Sections~\ref{s:prices} and~\ref{s:first} bound the \emph{expected} number of the holes that die soon after their birth. To obtain an almost sure bound we do not estimate the joint probability of two witnesses. A witness is an event of the whole path, but its dependence on the path far in time from its root has two sources only: the avoidance of the disc of the cell at those times, and a visit to one of the three sectors at those times. If the avoidance is required only within a time $\varsigma$ of the root, the bound on the expectation changes by a constant. And a visit after the time $\varsigma$ is priced by the late price: its normalised expectation is of order $\log(1/\varsigma)/\ell^{2}$, summable along the radii $2^{-n}$ if $\varsigma$ is a power of $1/n$. The remaining, local, majorant is a sum over blocks of time of variables that are independent at distance three, and for such a sum a crude bound on the second moment of one block suffices. The local and late events of a cell are not disjoint, and they do not partition the holes: only the domination of Proposition~\ref{p:dom} is used.

\subsection{Setting}\label{ss:set9}
The strata $m\ge m_{2}$, the parameters $q$, $\eta$, $\varrho_{0}$, $h_{1}$, the roots, the cells, the witness list $\fW_{m}$ and the majorant $\widehat\cM_{m}(\varepsilon)$ are those of Sections~\ref{ss:roots} and~\ref{ss:wit} and of Lemma~\ref{l:pts}; the parameters satisfy the requirements of Section~\ref{s:setting}. Recall $\theta_{0}=1-2^{-m_{2}-1}$, the counts $D_{\theta}(u,v)$ of Section~\ref{s:crit}, and the constant $\varepsilon_{9}$ of Theorem~\ref{t:level}. For $\gamma>0$ and $\theta\in[\theta_{0},1)$ let
\[
D^{\gamma}_{\theta}(\varepsilon,4\varepsilon):=\#\bigl\{(b,\delta)\in\Dgm:\ \varepsilon<\delta\le4\varepsilon,\ \theta\delta<b\le(1-\ell_{\varepsilon}^{-\gamma})\delta\bigr\},
\]
the number of the deaths in $(\varepsilon,4\varepsilon]$ of the bars whose relative lifetime $1-b/\delta$ is at least $\ell_{\varepsilon}^{-\gamma}$ and smaller than $1-\theta$. Let $\cG(\varepsilon)$ be the set of the quadruples $(\varepsilon',a,u,m)$ with: $\varepsilon'\in\{\varepsilon,2\varepsilon\}$; $a=2^{-n}$ with $\ell_{\varepsilon}^{-\gamma}\le a<2(1-\theta)$; $u$ one of the levels $u_{i}$ of Section~\ref{ss:grid} for $\varepsilon'$ and $a$; and $m\in\{n,n+1,n+2\}$. By Proposition~\ref{p:grid}(c), applied to $\varepsilon'=\varepsilon$ and to $\varepsilon'=2\varepsilon$ with the set of the dyadic $a\ge\ell_{\varepsilon}^{-\gamma}$, and by Proposition~\ref{p:major} and Lemma~\ref{l:pts}, pathwise,
\begin{equation}\label{e:grid9}
D^{\gamma}_{\theta}(\varepsilon,4\varepsilon)\ \le\sum_{(\varepsilon',a,u,m)\in\cG(\varepsilon)}N^{\bal}_{m}(u)\ \le\sum_{(\varepsilon',a,u,m)\in\cG(\varepsilon)}\widehat\cM_{m}(u).
\end{equation}
The levels $u$ lie in $[\varepsilon/2,4\varepsilon]$, and for each $\varepsilon'$ and $a$ there are at most $18/a$ of them, because $a<2^{-m_{2}}$.

\subsection{Local and late majorants}
Fix $\varsigma>0$. For a cell $y$ of a root and an element of the list, let $\cW^{\loc}_{\varsigma}(y;\varphi,h_{3})$ be the witness for the arms of the root \emph{cut at $\varsigma$}, that is, with the durations $T\wedge\varsigma$; and $\cW^{\late}_{\varsigma}(y;\varphi,h_{3})$ the late witness of Section~\ref{s:cell} for the arms of the root. Let $\widehat\cM^{\loc}_{m}(\varepsilon;\varsigma)$ and $\widehat\cM^{\late}_{m}(\varepsilon;\varsigma)$ be defined as $\widehat\cM_{m}(\varepsilon)$, with the indicator of $\cW$ replaced by that of $\cW^{\loc}_{\varsigma}$, respectively of $\cW^{\late}_{\varsigma}$.

\begin{lemma}[Local and late witnesses]\label{l:loclate}
For every cell $y$ of a root, every element of the list and every $\varsigma>0$,
\begin{equation}\label{e:loclate}
\cW(y;\varphi,h_{3})\ \subseteq\ \cW^{\loc}_{\varsigma}(y;\varphi,h_{3})\cup\cW^{\late}_{\varsigma}(y;\varphi,h_{3}).
\end{equation}
Consequently $\ \widehat\cM_{m}(\varepsilon)\le\widehat\cM^{\loc}_{m}(\varepsilon;\varsigma)+\widehat\cM^{\late}_{m}(\varepsilon;\varsigma)$.
\end{lemma}

\begin{proof}
On $\cW$ take an admissible triple whose sectors are met by the arms. If the three are met within the time $\varsigma$, the cut arms meet them, and they avoid $\sD_{0}$ because the arms do: this is $\cW^{\loc}_{\varsigma}$. Otherwise one of them is met by no arm within the time $\varsigma$: this is $\cW^{\late}_{\varsigma}$.
\end{proof}

The local witness does not say that the trace of the path near the root encloses a hole; it says that this trace avoids the disc and meets the three sectors.

\begin{proposition}[One level]\label{p:level}
There is an absolute constant $C$ such that for $\varepsilon\le\varepsilon_{9}$, every stratum $m\ge m_{2}$ and $\varepsilon\le\varsigma\le\frac12$,
\[
b_{\varepsilon}\,\E\bigl[\widehat\cM^{\loc}_{m}(\varepsilon;\varsigma)\bigr]\le C\,q^{7/6},\qquad b_{\varepsilon}\,\E\bigl[\widehat\cM^{\late}_{m}(\varepsilon;\varsigma)\bigr]\le C\,q^{7/6}\,\frac{1+\log(1/\varsigma)}{\ell^{2}} .
\]
\end{proposition}

\begin{proof}
This is the proof of Theorem~\ref{t:level} with other arms and other prices. Since $\varepsilon_{9}\le2^{-13}$, $\varsigma\ge\varepsilon\ge2^{13}\varepsilon^{2}$. Fix a kept root and an element of $\fW_{m}$, and count the cells as there. The designation of a cell is an event of the designating arm up to the time $\varepsilon^{2}$, or $66\varepsilon^{2}$ at an end, and $\varsigma\ge2^{13}\varepsilon^{2}$: so it is the same event for the cut arms, and the sums over the near and the far cells are those of the proof of Theorem~\ref{t:level}. By Proposition~\ref{p:cell}(a),(b), applied to the cut arms for the local witness, whose designating arm has the duration $\varsigma\ge2^{13}\varepsilon^{2}$, and to the arms for the late one, the expected number of the designated cells with a local witness is at most $Cq^{-2}\wit\,\lambda_{T_{X}\wedge\varsigma}\lambda_{T_{Y}\wedge\varsigma}$, and with a late witness at most $Cq^{-2}\wit\,\Lambda(\varsigma,1)\lambda_{T_{X}}\lambda_{T_{Y}}$: the larger duration is at least $\frac12\ge\varsigma$ and at most $1$, the late witness being empty if it equals $\varsigma$. At an end, Proposition~\ref{p:cell}(c) gives $Cq^{-2}\wit\lambda_{\varsigma}$ and $Cq^{-2}\wit\Lambda(\varsigma,1)\lambda_{1}$. Sum over $\fW_{m}$ with Lemma~\ref{l:list}, and over the roots with Lemma~\ref{l:roots8}: the kept roots give $Cq^{7/6}\varepsilon^{-2}\ell^{-2}$ and the ends $Cq^{7/6}\ell^{-1}$, which is smaller since $\varepsilon^{2}\ell\le1$; and the late majorant has the additional factor $\Lambda(\varsigma,1)\le4(1+\log(1/\varsigma))\ell^{-2}$.
\end{proof}

\subsection{Blocks}
Fix $\gamma>0$, $\theta\in[\theta_{0},1)$, $\varepsilon\le\varepsilon_{9}/4$ and $\varsigma$. With the grid $\cG(\varepsilon)$ of Section~\ref{ss:set9} let
\[
\cM^{\loc}(\varepsilon):=\sum_{\cG(\varepsilon)}\widehat\cM^{\loc}_{m}(u;\varsigma),\qquad\cM^{\late}(\varepsilon):=\sum_{\cG(\varepsilon)}\widehat\cM^{\late}_{m}(u;\varsigma),
\]
the sums being over the quadruples $(\varepsilon',a,u,m)\in\cG(\varepsilon)$, and
the level $u$ plays the part of $\varepsilon$ in Sections~\ref{s:prices} and~\ref{s:first}.

\begin{proposition}[Domination and blocks]\label{p:dom}
\begin{itemize}
\item[(a)] Pathwise, $D^{\gamma}_{\theta}(\varepsilon,4\varepsilon)\le\cM^{\loc}(\varepsilon)+\cM^{\late}(\varepsilon)$.
\item[(b)] If $\varsigma\ge2^{11}\varepsilon^{2}$, then $\cM^{\loc}(\varepsilon)=\sum_{\nu=0}^{\lfloor1/\varsigma\rfloor}\chi_{\nu}$, where $\chi_{\nu}\ge0$ is the sum of the terms whose root lies in $[\nu\varsigma,(\nu+1)\varsigma)$, and $\chi_{\nu}$ is measurable with respect to the increments of $B$ on $[(\nu-1)\varsigma,(\nu+2)\varsigma]\cap[0,1]$. So $\chi_{\nu}$ and $\chi_{\nu'}$ are independent if $|\nu-\nu'|\ge3$.
\end{itemize}
\end{proposition}

\begin{proof}
(a) is \eqref{e:grid9} and Lemma~\ref{l:loclate}. (b) A term of $\cM^{\loc}(\varepsilon)$ is, for a level $u$, a root at a time $r$, an offset $v$ and an element of the list, a weight times the indicator of the event that the cell $B(r)+v$ is designated and has a local witness. The offsets and the lists are deterministic, the roots are deterministic times, and this event is an event of the path $t\mapsto B(r+t)-B(r)$, $|t|\le\varsigma$: the designation is decided within the time $66u^{2}\le\varsigma$, and the cut arms have durations at most $\varsigma$. The sum over the offsets is finite almost surely, since finitely many cells are designated.
\end{proof}

\begin{theorem}[The local majorant]\label{t:local}
There are absolute constants $C_{7}$, $C$ and $\varepsilon_{10}>0$ such that for $\gamma>0$, $\theta\in[\theta_{0},1)$, $\varepsilon\le\varepsilon_{10}$ with $\ell_{\varepsilon}^{-\gamma}<2(1-\theta)$, and $4\varepsilon\le\varsigma\le\frac12$:
\begin{itemize}
\item[(a)] $b_{\varepsilon}\,\E[\cM^{\loc}(\varepsilon)]\le C_{7}(1-\theta)^{1/6}$;
\item[(b)] $\Var\bigl(b_{\varepsilon}\cM^{\loc}(\varepsilon)\bigr)\le C\,\varsigma\,\ell_{\varepsilon}^{6\gamma+4}$.
\end{itemize}
\end{theorem}

\begin{theorem}[The late majorant]\label{t:late}
Under the same hypotheses,
\[
b_{\varepsilon}\,\E[\cM^{\late}(\varepsilon)]\ \le\ C\,(1-\theta)^{1/6}\,\frac{1+\log(1/\varsigma)}{\ell_{\varepsilon}^{2}} .
\]
\end{theorem}

\begin{proof}[Proof of Theorem~\ref{t:local}(a) and of Theorem~\ref{t:late}]
Let $\varepsilon_{10}:=\min(\varepsilon_{9}/4,2^{-15})$. A level $u$ of the grid has $u\le4\varepsilon\le\varepsilon_{9}$ and $u\le\varsigma\le\frac12$, so Proposition~\ref{p:level} applies at the level $u$. For each $\varepsilon'$ and $a$ there are at most $18/a$ levels and three strata, with $q\le a/2$; $b_{\varepsilon}\le5b_{u}$ and $\ell_{u}\ge\frac12\ell_{\varepsilon}$; and $\sum_{a<2(1-\theta)}a^{-1}\,a^{7/6}\le C(1-\theta)^{1/6}$, the sum being over the dyadic $a$.
\end{proof}

\begin{proof}[Proof of Theorem~\ref{t:local}(b)]
By Proposition~\ref{p:dom}(b), $\Cov(\chi_{\nu},\chi_{\nu'})=0$ if $|\nu-\nu'|\ge3$, and $|\Cov(\chi_{\nu},\chi_{\nu'})|\le\frac12(\Var\chi_{\nu}+\Var\chi_{\nu'})$ otherwise; so $\Var(\cM^{\loc}(\varepsilon))\le5\sum_{\nu}\E[\chi_{\nu}^{2}]$. Bound every indicator of a local witness by $1$ and use $\sum_{\fW_{m}}w\le6$ (Lemma~\ref{l:list}):
\[
\chi_{\nu}\ \le\ 6\sum_{(\varepsilon',a,u,m)\in\cG(\varepsilon)}\ \sum_{\text{roots in the block}}\cN,
\]
where $\cN$ is the number of the designated cells of the root, at the level $u$ and the stratum $m$. A designated cell has an offset $v$, in a lattice of mesh $qu/100$, with $|v|\le3u+S$, where $S$ is the largest displacement of the arm during the time $u^{2}$, or $66u^{2}$ at an end; so $\cN\le Cq^{-2}(4+S/u)^{2}$ and, by scaling, $\|\cN\|_{L^{2}}\le Cq^{-2}\le Ca^{-2}$. A block contains at most $\varsigma u^{-2}+3\le5\varsigma\varepsilon^{-2}$ roots of the level $u\ge\varepsilon/2$, the ends included. For each $\varepsilon'$ and $a$ there are at most $54/a$ pairs $(u,m)$, and $\sum_{a\ge\ell_{\varepsilon}^{-\gamma}}a^{-3}\le2\ell_{\varepsilon}^{3\gamma}$. By Minkowski's inequality $\|\chi_{\nu}\|_{L^{2}}\le C\varsigma\varepsilon^{-2}\ell_{\varepsilon}^{3\gamma}$, so $\E[(b_{\varepsilon}\chi_{\nu})^{2}]\le C\varsigma^{2}\ell_{\varepsilon}^{6\gamma+4}$; and there are at most $2/\varsigma$ blocks.
\end{proof}

The second moment of a block is elementary: it uses no geometry of two witnesses. The truncation of the lifetimes at $\ell^{-\gamma}$ is what makes the number of terms polynomial in $\ell$.

\subsection{Concentration and short-lived holes}
Let $\varepsilon_{n}:=2^{-n}$.

\begin{theorem}[Concentration]\label{t:conc}
For every $\gamma>0$, $\theta\in[\theta_{0},1)$ and $z>0$,
\[
\sum_{n}\Prob\bigl\{b_{\varepsilon_{n}}D^{\gamma}_{\theta}(\varepsilon_{n},4\varepsilon_{n})>C_{7}(1-\theta)^{1/6}+z\bigr\}<\infty .
\]
\end{theorem}

\begin{proof}
Let $\varsigma_{n}:=n^{-(6\gamma+6)}$. For large $n$ the hypotheses of Theorems~\ref{t:local} and~\ref{t:late} hold with $\varepsilon=\varepsilon_{n}$, $\varsigma=\varsigma_{n}$. By Proposition~\ref{p:dom}(a) and Theorem~\ref{t:local}(a), the event of the statement is contained in
\[
\bigl\{b_{\varepsilon_{n}}\bigl(\cM^{\loc}(\varepsilon_{n})-\E\cM^{\loc}(\varepsilon_{n})\bigr)>\tfrac z2\bigr\}\ \cup\ \bigl\{b_{\varepsilon_{n}}\cM^{\late}(\varepsilon_{n})>\tfrac z2\bigr\}.
\]
By Chebyshev's inequality and Theorem~\ref{t:local}(b) the first event has a probability at most $4z^{-2}C\varsigma_{n}(n\log2)^{6\gamma+4}\le C'z^{-2}n^{-2}$; by Markov's inequality and Theorem~\ref{t:late} the second has a probability at most $2z^{-1}C(1+(6\gamma+6)\log n)(n\log2)^{-2}$.
\end{proof}

\begin{theorem}[Short-lived holes, almost surely]\label{t:D}
There is an event of probability one on which, for every $\theta\in[\theta_{0},1)$,
\[
\limsup_{\varepsilon\downarrow0}\ b_{\varepsilon}\,D_{\theta}(\varepsilon,2\varepsilon)\ \le\ 5\,C_{7}\,(1-\theta)^{1/6}.
\]
Moreover, for every $\gamma>6$, almost surely $b_{\varepsilon}\#\{(b,\delta)\in\Dgm:\ b\le\varepsilon<\delta,\ 1-b/\delta<\ell_{\varepsilon}^{-\gamma}\}\to0$.
\end{theorem}

\begin{proof}
\emph{Very short lives.} Let $\gamma>6$, $a_{n}:=(n/2)^{-\gamma}$ and
\[
\widehat\Upsilon_{n}:=D_{1-a_{n}}(\varepsilon_{n},2\varepsilon_{n})+D_{1-a_{n}}(2\varepsilon_{n},4\varepsilon_{n}),
\]
the number of the points with $\varepsilon_{n}<\delta\le4\varepsilon_{n}$ and $1-b/\delta<a_{n}$. By Theorem~\ref{t:mean}(b) at the radii $\varepsilon_{n}$ and $2\varepsilon_{n}$, which applies once $\varepsilon_{n}\le\varepsilon_{9}/4$ and $1-a_{n}\ge\theta_{0}$, $\ \E[b_{\varepsilon_{n}}\widehat\Upsilon_{n}]\le Cn^{-\gamma/6}$ for large $n$, which is summable; so almost surely $b_{\varepsilon_{n}}\widehat\Upsilon_{n}\to0$. Let $n\ge4$ and $\varepsilon\in[\varepsilon_{n},2\varepsilon_{n}]$; then $\ell_{\varepsilon}\ge n/2$, so $\ell_{\varepsilon}^{-\gamma}\le a_{n}\le\frac12$. A point with $b\le\varepsilon<\delta$ and $1-b/\delta<\ell_{\varepsilon}^{-\gamma}$ has $\delta<b/(1-a_{n})\le2\varepsilon\le4\varepsilon_{n}$, so it is counted by $\widehat\Upsilon_{n}$; with $b_{\varepsilon}\le5b_{\varepsilon_{n}}$ this gives the last assertion. A point with $\varepsilon_{n}<\delta\le4\varepsilon_{n}$ and $1-b/\delta<\ell_{\varepsilon_{n}}^{-\gamma}$ is counted by $\widehat\Upsilon_{n}$ as well, so
\begin{equation}\label{e:pad}
D_{\theta}(\varepsilon_{n},4\varepsilon_{n})\ \le\ D^{\gamma}_{\theta}(\varepsilon_{n},4\varepsilon_{n})+\widehat\Upsilon_{n}.
\end{equation}
\emph{The upper limit.} Fix $\gamma=7$ and a countable dense subset $\Theta$ of $[\theta_{0},1)$ that contains $\theta_{0}$. By Theorem~\ref{t:conc} for $\theta\in\Theta$ and rational $z>0$, the Borel--Cantelli lemma, and \eqref{e:pad}, almost surely $\limsup_{n}b_{\varepsilon_{n}}D_{\theta}(\varepsilon_{n},4\varepsilon_{n})\le C_{7}(1-\theta)^{1/6}$ for all $\theta\in\Theta$. For $\varepsilon\in[\varepsilon_{n},2\varepsilon_{n}]$, $D_{\theta}(\varepsilon,2\varepsilon)\le D_{\theta}(\varepsilon_{n},4\varepsilon_{n})$ and $b_{\varepsilon}\le5b_{\varepsilon_{n}}$. This gives the statement for $\theta\in\Theta$; and $D_{\theta}\le D_{\theta'}$ for $\theta'\le\theta$, so it holds for every $\theta$, with the same event.
\end{proof}

Theorem~\ref{t:D}, with Theorem~\ref{t:mean}(b), is Theorem~\ref{t:introD} of the introduction. The threshold is a multiple of the bound on the mean of a majorant; it is not the mean of the count, and no statement is made on the number of local witnesses that the path destroys later.

\subsection{Completion of Theorem A}

\begin{theorem}[Uniform strong law]\label{t:A}
Almost surely, and in $L^{1}$,
\[
\sup_{\kappa\ge1}\bigl|b_{\varepsilon}N^{>\kappa}(\varepsilon)-c(\kappa)\bigr|\ \xrightarrow[\varepsilon\downarrow0]{}\ 0 .
\]
\end{theorem}

\begin{proof}
\emph{The end point.} By Theorem~\ref{t:D}, the condition (H) of Section~\ref{s:crit} holds on the intersection of $\Ofg$ with the event of that theorem, and by Theorem~\ref{t:mean}(b) the condition (H$'$) holds. So $b_{\varepsilon}N(\varepsilon)\to\ctot=c(1)$ almost surely and in $L^{1}$, by Theorem~\ref{t:crit}(b),(c).

\emph{Uniformity.} Let $Y_{\varepsilon}(\kappa):=b_{\varepsilon}N^{>\kappa}(\varepsilon)$ for $\kappa\ge1$, with $N^{>1}=N$; it is nonincreasing in $\kappa$, and $c$ is nonincreasing and continuous on $[1,\infty)$, by Theorem~\ref{t:rho}(b), with $c(\kappa)\to0$ at infinity, by Theorem~\ref{t:gap}(b). Given $\eta'>0$ choose $1=x_{0}<x_{1}<\dots<x_{J}$ with $c(x_{i})-c(x_{i+1})\le\eta'$ and $c(x_{J})\le\eta'$. For $\kappa\in[x_{i},x_{i+1}]$, $\ Y_{\varepsilon}(x_{i+1})-c(x_{i+1})-\eta'\le Y_{\varepsilon}(\kappa)-c(\kappa)\le Y_{\varepsilon}(x_{i})-c(x_{i})+\eta'$, and for $\kappa\ge x_{J}$, $|Y_{\varepsilon}(\kappa)-c(\kappa)|\le|Y_{\varepsilon}(x_{J})-c(x_{J})|+2\eta'$. So
\[
\sup_{\kappa\ge1}\bigl|Y_{\varepsilon}(\kappa)-c(\kappa)\bigr|\ \le\ \max_{0\le i\le J}\bigl|Y_{\varepsilon}(x_{i})-c(x_{i})\bigr|+2\eta'.
\]
The maximum tends to $0$ almost surely and in $L^{1}$, by Theorem~\ref{t:gap}(a) and the first step. The supremum is a random variable, $\kappa\mapsto N^{>\kappa}(\varepsilon)$ being right-continuous by Lemma~\ref{l:dgm}.
\end{proof}

\section{Deaths, births and consequences}\label{s:db}

Theorem~\ref{t:dgm} gives the limit of the rescaled diagram of holes on the compact subsets of $\cD$, which stay away from the diagonal. By Theorems~\ref{t:mean} and~\ref{t:D} the conditions (H$'$) and (H) of Section~\ref{s:crit} hold, the second on an event of probability one. So, by Theorem~\ref{t:crit}, the rescaled diagrams converge almost surely on the closed wedge $\overline{\cD}$, up to the diagonal. This gives the number of all the deaths in a band, and then, by a count of the bars alive at the two ends of the band, the number of the births. For $0<u<v$ let
\begin{align*}
\Nd(u,v)&:=\#\bigl\{(b,\delta)\in\Dgm:\ u<\delta\le v\bigr\},\\
\Nb(u,v)&:=\#\bigl\{(b,\delta)\in\Dgm:\ u<b\le v\bigr\},
\end{align*}
random variables with values in $[0,\infty]$; $D_{\theta}(u,v)$ is the number of the deaths in $(u,v]$ of the bars with $b>\theta\delta$ (Section~\ref{s:crit}), $\xi_{\varepsilon}$ is the diagram rescaled by $1/\varepsilon$, and $L=\rho([0,1))<\infty$ (Theorem~\ref{t:rho}).

\subsection{Deaths and births in a band}

\begin{lemma}[Bands of deaths]\label{l:shells}
Let $a>1$ and $0<\theta<1$, and
\begin{align*}
\Gamma_{a}&:=\{(\alpha,\beta)\in\cD:\ 1<\beta\le a\},\\
\Gamma_{a,\theta}&:=\{(\alpha,\beta)\in\cD:\ 1<\beta\le a,\ \alpha>\theta\beta\}.
\end{align*}
Then $\xi_{\varepsilon}(\Gamma_{a})=\Nd(\varepsilon,a\varepsilon)$ and $\xi_{\varepsilon}(\Gamma_{a,\theta})=D_{\theta}(\varepsilon,a\varepsilon)$ for every $\varepsilon>0$; $\ \mu(\Gamma_{a})=(1-a^{-2})\,L$ and $\mu(\Gamma_{a,\theta})=(1-a^{-2})\,\rho((\theta,1))$; and the indicator of $\Gamma_{a}$, and that of $\Gamma_{a,\theta}$ if $\rho(\{\theta\})=0$, belong to the set $\mathfrak F$ of Section~\ref{s:crit}.
\end{lemma}

\begin{proof}
The first two identities are the definitions. By the product form of $\mu$ and $\int_{1}^{a}2\beta^{-3}d\beta=1-a^{-2}$, the masses are as stated. Both sets are relatively compact in $\overline{\cD}$. The boundary of $\Gamma_{a}$ meets $\cD$ in a subset of the lines $\{\beta=1\}$ and $\{\beta=a\}$, which are $\mu$-null by Theorem~\ref{t:dgm}; that of $\Gamma_{a,\theta}$ in a subset of these lines and of the ray $\{\alpha=\theta\beta\}$, which is $\mu$-null by the product form if $\rho(\{\theta\})=0$.
\end{proof}

\begin{theorem}[Deaths and births]\label{t:db}
There is an event of probability one on which, as $\varepsilon\downarrow0$, for every $a>1$:
\begin{itemize}
\item[(a)] $b_{\varepsilon}\,\Nd(\varepsilon,a\varepsilon)\to(1-a^{-2})\,L$;
\item[(b)] $b_{\varepsilon}\,D_{\theta}(\varepsilon,a\varepsilon)\to(1-a^{-2})\,\rho((\theta,1))$ for every $\theta\in(0,1)$ with $\rho(\{\theta\})=0$;
\item[(c)] $b_{\varepsilon}\,\Nb(\varepsilon,a\varepsilon)\to(1-a^{-2})\,(L-\ctot)$.
\end{itemize}
For fixed $a$ and $\theta$ the three convergences also hold in $L^{1}$.
\end{theorem}

So $L$ is the intensity of the deaths, in the units in which $\ctot$ is that of the holes, and $L-\ctot=\int q^{2}\rho(dq)$ is the intensity of the births at positive radii. The bars born at the radius $0$ are the cavities; the others are born when a hole splits or is cut off from the unbounded component. The value $\theta=0$ is excluded from (b) because $\rho$ has the atom $\cin$ at $0$; but $D_{0}(\varepsilon,a\varepsilon)=\Nd(\varepsilon,a\varepsilon)-[\Nin(\varepsilon)-\Nin(a\varepsilon)]$, the bars born at $0$ being the cavities, so by (a) and the limit of the inradius count (Proposition~\ref{p:inr}), the deaths of the bars born at positive radii satisfy $b_{\varepsilon}D_{0}(\varepsilon,a\varepsilon)\to(1-a^{-2})(L-\cin)$, almost surely and in $L^{1}$.

\begin{proof}
Work on the intersection of $\Ofg$ with the event of Theorem~\ref{t:D}. On this event the condition (H) of Section~\ref{s:crit} holds, and so does the convergence of Theorem~\ref{t:A}, by its proof; and (H$'$) holds by Theorem~\ref{t:mean}(b).

(a) and (b). By Lemma~\ref{l:shells}, these are the convergences of Theorem~\ref{t:crit}(a) for the indicators of $\Gamma_{a}$ and of $\Gamma_{a,\theta}$, and Theorem~\ref{t:crit}(c) gives them in $L^{1}$. On a fixed outcome Theorem~\ref{t:crit}(a) applies to all $a$ and $\theta$ at once.

(c) Let $\varepsilon$ be so small that $\Nd(\varepsilon,a\varepsilon)$, $N(\varepsilon)$ and $N(a\varepsilon)$ are finite. Sort the points born in $(\varepsilon,a\varepsilon]$ by $\delta\le a\varepsilon$ or not, and those that die in $(\varepsilon,a\varepsilon]$ by $b>\varepsilon$ or not: the points with $\varepsilon<b<\delta\le a\varepsilon$ are counted once in each, so
\begin{align*}
\Nb(\varepsilon,a\varepsilon)-\Nd(\varepsilon,a\varepsilon)&=\#\{\varepsilon<b\le a\varepsilon<\delta\}-\#\{b\le\varepsilon<\delta\le a\varepsilon\}\\
&=N(a\varepsilon)-N(\varepsilon),
\end{align*}
the last equality because the bars with $b\le\varepsilon$ and $\delta>a\varepsilon$, finitely many by (D), are alive at both levels. By Theorem~\ref{t:A} and $b_{\varepsilon}/b_{a\varepsilon}\to a^{-2}$, $\ b_{\varepsilon}(N(a\varepsilon)-N(\varepsilon))\to(a^{-2}-1)\ctot$; add (a). \emph{In $L^{1}$}: by (a) and Theorem~\ref{t:A}, both in $L^{1}$, the three numbers have finite means for small $\varepsilon$; so the identity holds almost surely at each small $\varepsilon$, and each of its terms converges in $L^{1}$.
\end{proof}

\begin{corollary}[The diagram at small radii]\label{c:finite}
There is $s_{1}>0$ such that:
\begin{itemize}
\item[(a)] Almost surely, for every compact interval $[u,v]\subset(0,s_{1}]$, only finitely many points $(b,\delta)$ of $\Dgm$ have $b\in[u,v]$ or $\delta\in[u,v]$. So $N$ is finite on $(0,s_{1}]$, and it has finitely many jumps in every compact subinterval.
\item[(b)] $\displaystyle\E\Bigl[\sum_{(b,\delta)\in\Dgm:\ \delta\le s_{1}}\delta^{2}\Bigr]<\infty$.
\end{itemize}
\end{corollary}

For a general compact set the number of the holes at a level may be infinite, and deaths may accumulate at a positive radius.

\begin{proof}
By Theorem~\ref{t:db}(a) with $a=2$, in $L^{1}$, there are $s_{1}>0$ and $C_{5}$, which can be any number larger than $\frac34L$, with $b_{\varepsilon}\E[\Nd(\varepsilon,2\varepsilon)]\le C_{5}$ for $0<\varepsilon\le4s_{1}$. (a) Almost surely $\Nd(u,2u)<\infty$ for all the dyadic $u\le4s_{1}$. Let $u$ be dyadic with $u\le s_{1}$. A point with $\delta\in[u,2u]$ is counted by $\Nd(u/2,2u)$. A point with $b\in[u,2u]$ has $\delta>u$: either $\delta\le4u$, and it is counted by $\Nd(u,4u)$, or $b\le2u$ and $\delta>4u$, and there are $N(u;2,4)<\infty$ such points. The same alternative holds for the bars alive at a level $v\in[u,2u]$. A compact interval of $(0,s_{1}]$ is covered by finitely many intervals $[u,2u]$. (b) The points with $2^{-j-1}s_{1}<\delta\le2^{-j}s_{1}$ contribute at most $(2\varepsilon)^{2}\E[\Nd(\varepsilon,2\varepsilon)]\le4C_{5}\,\ell_{\varepsilon}^{-2}$ with $\varepsilon=2^{-j-1}s_{1}$, and $\sum_{j}\ell_{2^{-j-1}s_{1}}^{-2}<\infty$.
\end{proof}

\subsection{Hosts}
Let $O(\varepsilon)$ be the number of the holes at the level $\varepsilon$ hosted by the unbounded component $A_{\infty}$, $\ \Nin(\varepsilon)$ the number of the cavities of inradius larger than $\varepsilon$, $\ m_{i}(\varepsilon)$ the number of the holes hosted by the cavity $A_{i}$, and
\[
\Nsp(\varepsilon):=\sum_{i}\bigl(m_{i}(\varepsilon)-1\bigr)_{+},\qquad N_{\le Q}(\varepsilon):=\sum_{i:\ L_{i}\le Q\varepsilon^{2}}m_{i}(\varepsilon)\quad(Q>0).
\]
A hole is hosted by the component of $\R^{2}\setminus K$ that contains it, so a cavity hosts a hole at the level $\varepsilon$ if and only if it contains a point with $d>\varepsilon$, that is, if and only if its inradius exceeds $\varepsilon$: $m_{i}(\varepsilon)\ge1$ for exactly $\Nin(\varepsilon)$ cavities, and $N=\Nin+\Nsp+O$. These are random variables. Indeed $m_{i}(\varepsilon)$ is the increasing limit, as $\kappa\downarrow1$, of the rank $R_{A_{i}}(\varepsilon,\kappa\varepsilon)$, a random variable by (R3); $\Nsp$ and $N_{\le Q}$ are sums of measurable functions of the $m_{i}$ and of the areas $L_{i}$; and $O(\varepsilon)$ is the increasing limit of the numbers $O^{>\kappa}(\varepsilon)$ of (R3). Let
\[
C(Q):=\frac\pi2\int\cL(d\sigma)\int_{Q^{-1/2}}^{\infty}2t\,m(\sigma,t)\,dt\ \le\ \ctot ,
\]
which increases to $\ctot$ as $Q\to\infty$.

\begin{corollary}[Outer term, splitting term, small hosts]\label{c:hosts}
Almost surely and in $L^{1}$, as $\varepsilon\downarrow0$:
\begin{itemize}
\item[(a)] $b_{\varepsilon}\,O(\varepsilon)\to0$;
\item[(b)] $b_{\varepsilon}\,\Nsp(\varepsilon)\to\ctot-\cin$;
\item[(c)] $b_{\varepsilon}\,N_{\le Q}(\varepsilon)\to C(Q)$ for every $Q>0$. Hence the holes hosted by the cavities of area larger than $Q\varepsilon^{2}$ or by $A_{\infty}$ have the normalised limit $\ctot-C(Q)$, which tends to $0$ as $Q\to\infty$.
\end{itemize}
\end{corollary}

\begin{proof}
Let $\kappa>1$. The holes of depth at most $\kappa\varepsilon$ are $N(\varepsilon)-N^{>\kappa}(\varepsilon)$ in number, and by Theorem~\ref{t:A} this number, multiplied by $b_{\varepsilon}$, converges to $\ctot-c(\kappa)$ almost surely and in $L^{1}$; and $\ctot-c(\kappa)\to0$ as $\kappa\downarrow1$. (a) $0\le O\le O^{>\kappa}+(N-N^{>\kappa})$, and $b_{\varepsilon}O^{>\kappa}(\varepsilon)\to0$ almost surely and in $L^{2}$ by Corollary~\ref{c:later}(b). (b) $b_{\varepsilon}\Nin(\varepsilon)\to\cin$ almost surely and in $L^{2}$, by Proposition~\ref{p:inr}. Subtract in the three-term identity. (c) Let $Y_{\varepsilon}:=b_{\varepsilon}N_{\le Q}(\varepsilon)$ and $Y_{\varepsilon,\kappa}:=b_{\varepsilon}N^{>\kappa}_{\le Q}(\varepsilon)$. Then $0\le Y_{\varepsilon}-Y_{\varepsilon,\kappa}\le b_{\varepsilon}(N-N^{>\kappa})(\varepsilon)$, and $Y_{\varepsilon,\kappa}\to C(Q,\kappa)$ almost surely by Theorem~\ref{t:rank} and in $L^{1}$, being dominated by $b_{\varepsilon}N^{>\kappa}(\varepsilon)$, which converges in $L^{2}$. So the lower and the upper limits of $Y_{\varepsilon}$ lie between $C(Q,\kappa)$ and $C(Q,\kappa)+\ctot-c(\kappa)$, and
\[
\limsup_{\varepsilon\downarrow0}\,\E\bigl|Y_{\varepsilon}-C(Q)\bigr|\ \le\ \bigl[\ctot-c(\kappa)\bigr]+\bigl[C(Q)-C(Q,\kappa)\bigr],
\]
by the triangle inequality through $Y_{\varepsilon,\kappa}$ and $C(Q,\kappa)$. As $\kappa\downarrow1$, $C(Q,\kappa)\uparrow C(Q)$, by (R1) and monotone convergence, and both brackets tend to $0$. The last statement of (c) follows by subtraction from Theorem~\ref{t:A}.
\end{proof}

Part (a) holds along all the radii tending to zero. The polynomial bound in mean of \cite[Theorem~1.3]{GuII} for the outer term, which is not reproved here, gives the almost sure negligibility along the radii $2^{-n}$ \cite[Corollary~1.4(a)]{GuII}. Part (b) identifies the limit of the splitting term. That this limit is positive is a separate fact, which no proof of the present paper uses: by \cite[Theorem~1.1(a)]{GuII} there is an absolute constant $c_{\ast}>0$ with $b_{\varepsilon}\E[\Nsp(\varepsilon)]\ge c_{\ast}$ for $\varepsilon\le\frac1{64}$, and with the convergence in $L^{1}$ of (b) this gives $\ctot-\cin\ge c_{\ast}>0$. By Proposition~\ref{p:rho} and Theorem~\ref{t:rho},
\[
\ctot-\cin=\int_{(0,1)}(1-q^{2})\,\rho(dq),\qquad L-\ctot=\int_{(0,1)}q^{2}\,\rho(dq),
\]
so $\rho((0,1))>0$ and $\cin<\ctot<L$. The splitting of the cavities under erosion thus contributes at the leading order, almost surely, and bars are born at positive radii with a positive intensity.

\subsection{Scaled radii and the growing time horizon}
The strong law of Theorem~\ref{t:A} is uniform in a rescaling of the radius by a bounded factor, and in this form it gives, in mean, the number of holes at a fixed radius as the duration of the path grows.

\begin{corollary}[Scaled radii]\label{c:scaled}
For all $0<t_{0}<t_{1}<\infty$, almost surely and in $L^{1}$,
\[
\sup_{t_{0}\le t\le t_{1}}\ \sup_{\kappa\ge1}\ \Bigl|\,b_{\varepsilon}\,N^{>\kappa}(t\varepsilon)-\frac{c(\kappa)}{t^{2}}\Bigr|\ \xrightarrow[\varepsilon\downarrow0]{}\ 0 ,
\]
on one event of probability one for all $t_{0},t_{1}$. In particular $b_{\varepsilon}N(t\varepsilon)\to\ctot/t^{2}$ uniformly on the compact subsets of $(0,\infty)$, and for every bounded Borel function $\psi$ with compact support in $(0,\infty)$, $\ b_{\varepsilon}\int N(t\varepsilon)\psi(t)\,dt\to\ctot\int\psi(t)\,t^{-2}dt$ almost surely and in $L^{1}$.
\end{corollary}

\begin{proof}
\emph{Almost surely.} $b_{\varepsilon}/b_{t\varepsilon}\to t^{-2}$ uniformly on $[t_{0},t_{1}]$, and Theorem~\ref{t:A} applies at the radii $t\varepsilon\le t_{1}\varepsilon$. \emph{A dominating variable.} A bar alive at a level of $[t_{0}\varepsilon,t_{1}\varepsilon]$ is alive at $t_{1}\varepsilon$ or dies in $(t_{0}\varepsilon,t_{1}\varepsilon]$; so
\begin{equation}\label{e:dom}
\sup_{t_{0}\le t\le t_{1},\ \kappa\ge1}N^{>\kappa}(t\varepsilon)\ \le\ N(t_{1}\varepsilon)+\Nd(t_{0}\varepsilon,t_{1}\varepsilon)=:S_{\varepsilon}.
\end{equation}
By Theorem~\ref{t:A} and Theorem~\ref{t:db}(a), $b_{\varepsilon}S_{\varepsilon}$ converges in $L^{1}$, so it is uniformly integrable, and the supremum of the statement is at most $b_{\varepsilon}S_{\varepsilon}+\ctot/t_{0}^{2}$. \emph{Measurability of the supremum.} For small $\varepsilon$, $S_{\varepsilon}<\infty$ almost surely. On this event finitely many bars are involved, and $N^{>\kappa}(u)=\#\{b\le u,\ \delta>\kappa u\}$ is unchanged when $u$ and $\kappa u$ are decreased to their values from slightly above, the first inequality being weak and the second strict. So the supremum over $t$ and $\kappa$ is the supremum over the rational $\kappa$ and the $t$ that are rational or equal to $t_{1}$, of functions that are measurable by Lemma~\ref{l:joint}. \emph{In $L^{1}$}: Vitali's theorem. The integrals are measurable by Lemma~\ref{l:joint}, and they converge almost surely and in $L^{1}$ because the supremum does.
\end{proof}

For $T>0$ and $r>0$ let $\beta_{1}^{T}(r)$ be the number of the holes of the Wiener sausage of radius $r$ about $B[0,T]$, that is, of the bounded components of the set of the points at a distance larger than $r$ from $B[0,T]$; and let $\beta_{1}^{T,>\kappa}(r)$ be the number of those of depth larger than $\kappa r$, which are the holes still present at the radius $\kappa r$.

\begin{corollary}[Fixed radius, growing time]\label{c:time}
For all $0<r_{0}<r_{1}<\infty$, as $T\to\infty$,
\[
\E\Bigl[\ \sup_{r_{0}\le r\le r_{1}}\ \sup_{\kappa\ge1}\ \Bigl|\frac{(\log T)^{2}}{T}\,\beta_{1}^{T,>\kappa}(r)-\frac{4\,c(\kappa)}{r^{2}}\Bigr|\ \Bigr]\ \longrightarrow\ 0 .
\]
In particular $(\log T)^{2}T^{-1}\beta_{1}^{T}(r)\to4\ctot/r^{2}$ in $L^{1}$, with the convergence of the expectations, uniformly for $r$ in compact subsets of $(0,\infty)$; and for every bounded Borel $\psi$ supported in $[r_{0},r_{1}]$,
\[
\frac{(\log T)^{2}}{T}\int\beta_{1}^{T}(r)\,\psi(r)\,dr\ \longrightarrow\ 4\,\ctot\int\frac{\psi(r)}{r^{2}}\,dr\qquad\text{in }L^{1}.
\]
\end{corollary}

\begin{proof}
The path $s\mapsto T^{-1/2}B_{Ts}$, $0\le s\le1$, is a Brownian motion, and the sausage of radius $r$ about $B[0,T]$ is the image, under the dilation of ratio $\sqrt T$, of the sausage of radius $r/\sqrt T$ about its trace; a dilation preserves the comparisons of the births, the deaths and the levels. So, with $\varepsilon:=T^{-1/2}$, the family $(\beta_{1}^{T,>\kappa}(r))_{r>0,\kappa\ge1}$ has the law of $(N^{>\kappa}(r\varepsilon))_{r>0,\kappa\ge1}$. Moreover $b_{\varepsilon}=T^{-1}(\frac12\log T)^{2}$, that is, $(\log T)^{2}/T=4\,b_{\varepsilon}$. The expectation of the statement is therefore four times that of the supremum of Corollary~\ref{c:scaled}, with $t=r$, $t_{0}=r_{0}$ and $t_{1}=r_{1}$. The last statement follows as there.
\end{proof}

The supremum over the radius is inside the expectation: the largest error over the radii of a compact interval, on the same path, tends to $0$ in mean. No almost sure statement is made as $T\to\infty$: the traces $B[0,T]$ for different $T$ are not dilations of one another, and the strong law at unit time does not transfer.

\setcounter{section}{18}
\renewcommand{\thesection}{S}
\section{Supplement: measurability, the cavities, and deferred proofs}\label{s:supp}

This supplement contains the proofs of the measurability statements of Section~\ref{s:conv}, a lemma on the level sets of a distance function, the proof of Lemma~\ref{l:profile}, the facts on the cavities of the path listed under (IV) in Section~\ref{ss:inputs} (Lemma~\ref{l:cav}), and the proofs of Proposition~\ref{p:inr} and of Lemmas~\ref{l:log} and~\ref{l:sums}.

\begin{proof}[Proof of the measurability statements of Lemma~\ref{l:rankfacts}]
For $C\in\sC$ and $t>0$ we write $C(t):=\{z\in C:\dist(z,\R^{2}\setminus C)>t\}$, which is the erosion of Section~\ref{s:conv}. In this proof and in the proof of Lemma~\ref{l:profile} below, a supremum over an empty set of positive radii is $0$; this is the case of a point or a path that is not contained in the open set.

\emph{Step 1: $(C,t,s)\mapsto R_{C}(t,s)$ is measurable for $\cT\otimes\mathcal B$ on $\sC\times\{0<t<s\}$.} For a polygonal path $\Gamma$ with rational vertices, $\dist(\Gamma,\R^{2}\setminus C)>t$ if and only if there is a rational $\varrho>t$ such that the open $\varrho$-neighbourhood $N_{\varrho}(\Gamma)$ is contained in $C$, and this holds if and only if every closed rational rectangle inside $N_{\varrho}(\Gamma)$ is contained in $C$. So $g_{\Gamma}(C):=\sup\{\varrho\in\Q_{>0}:N_{\varrho}(\Gamma)\subseteq C\}$ is $\cT$-measurable and $\{(C,t):\dist(\Gamma,\R^{2}\setminus C)>t\}=\{g_{\Gamma}>t\}$ is measurable; likewise for $\{(C,s):\dist(p,\R^{2}\setminus C)>s\}$, $p$ rational. Now $R_{C}(t,s)\ge k$ if and only if there are rational points $p_{1},\dots,p_{k}$ with $\dist(p_{j},\R^{2}\setminus C)>s$ such that, for $j\ne j'$, no polygonal path $\Gamma$ with rational vertices from $p_{j}$ to $p_{j'}$ has $\dist(\Gamma,\R^{2}\setminus C)>t$. Indeed, if distinct components $V_{1},\dots,V_{k}$ of $C(t)$ meet $C(s)$, the open sets $V_{j}\cap C(s)$ contain rational points $p_{j}$, and no path in $C(t)$ joins two of them. Conversely, two points of one component of $C(t)$ are joined in it by a polygonal path, at a distance larger than $t$ from $\R^{2}\setminus C$ by compactness, and its interior vertices can be moved to rational points, as in the proof of Lemma~\ref{l:cav}(b); so points $p_{j}$ as in the condition lie in distinct components of $C(t)$, each of which meets $C(s)$. The condition is a countable union of countable intersections of measurable sets.

\emph{Step 2: fixed levels.} For $x$ rational, $\dist(x,\R^{2}\setminus C)=\sup\{\varrho\in\Q_{>0}:B(x,\varrho)\subseteq C\}$ is $\cT$-measurable (Lemma~\ref{l:cav}(f)), and hence so is the area $|C|$ (see the proof of Lemma~\ref{l:profile}(ii) below). For $0<u<s$, the lift of $R_{\cdot}(u,s)$ to $\sC$ is $C\mapsto R_{C}(u\sqrt{|C|},s\sqrt{|C|})$, a composition of the map of Step~1 with a measurable map, invariant under translations and dilations by (R1). So $R_{\cdot}(u,s)$ is measurable on $\sC'$.

\emph{Step 3: joint measurability on $\sC'$.} A product of quotient $\sigma$-fields need not be the quotient of the product, so Step~1 does not give this directly. We show that for every bounded open $D$ and $0<t<s$,
\begin{equation}\label{e:supinf}
R_{D}(t,s)=\sup_{v\in\Q,\ v>s}\ \inf_{u\in\Q,\ t<u<v}R_{D}(u,v).
\end{equation}
\emph{Lower level.} Let $v>t$. By (R1), $R_{D}(u,v)$ is nonincreasing as $u\downarrow t$ and at least $R_{D}(t,v)$. Every component of $D(u)$ that meets $D(v)$ lies in one of the finitely many components of $D(t)$ that meet $D(v)$. If $R_{D}(u_{n},v)>R_{D}(t,v)$ along $u_{n}\downarrow t$, then, along a subsequence, there are a component $V$ of $D(t)$ and distinct components $W_{n}\ne W'_{n}$ of $D(u_{n})$ contained in $V$, with points $z_{n}\in W_{n}\cap D(v)$, $z'_{n}\in W'_{n}\cap D(v)$, $z_{n}\to z$, $z'_{n}\to z'$. Then $\dist(z,\partial D),\dist(z',\partial D)\ge v>t$, and $z,z'\in V$, a component being relatively closed in $D(t)$. Let $\gamma\subseteq V$ be a path from $z$ to $z'$ and $t+2\varsigma:=\min_{\gamma}\dist(\cdot,\partial D)$, $\varsigma>0$. The connected set $\gamma\cup B(z,\varsigma)\cup B(z',\varsigma)$ lies in $D(t+\varsigma)$; for large $n$ it contains $z_{n}$ and $z'_{n}$ and lies in $D(u_{n})$, a contradiction. So the infimum in \eqref{e:supinf} is $R_{D}(t,v)$. \emph{Upper level.} $R_{D}(t,v)$ is nondecreasing as $v\downarrow s$ and at most $R_{D}(t,s)$; each of the finitely many components of $D(t)$ that meet $D(s)$ contains a point at a distance larger than $s$ from $\partial D$, hence meets $D(v)$ for $v>s$ close to $s$. This proves \eqref{e:supinf}. Apply it to $D=D_{\sigma}$: for rational $u<v$ the function equal to $R_{\sigma}(u,v)$ on $\{t<u\}$ and to $+\infty$ elsewhere is measurable on $\sC'\times\{0<t<s\}$ by Step~2; the infimum over $u$ and then the supremum over the rational $v$, restricted to $\{v>s\}$, are measurable. The maps $(\sigma,t)\mapsto R_{\sigma}(t,\kappa t)$ are obtained by composition, and $m(\sigma,t)=\sup_{\kappa\in\Q,\,\kappa>1}R_{\sigma}(t,\kappa t)$ by (R1).

\emph{Step 4: random variables.} Let $A$ be the cavity of a rational point $\xi$, on the event that $\xi$ lies in a cavity. As in Step~1, and because $d=\dist(\cdot,\partial A)$ on $A$, $R_{A}(u,v)\ge k$ if and only if there are rational points $p_{1},\dots,p_{k}$ such that: each $p_{j}$ is joined to $\xi$ by a polygonal path with rational vertices at positive rational distance from $K$, that is, $p_{j}\in A$; $d(p_{j})>v$; and for $j\ne j'$ no polygonal path with rational vertices from $p_{j}$ to $p_{j'}$ is at a distance larger than $u$ from $K$. The first condition is needed because the distance to $K$ alone also sees the other components of $\R^{2}\setminus K$. These are countable combinations of events $\{g>c\}$, with $g$ a random variable and $c\in\{0,u,v\}$, so $(u,v,\omega)\mapsto R_{A}(u,v)$ is jointly measurable; composing with the measurable reindexing of Lemma~\ref{l:cav}(d) and with the levels shows that $R_{A_{i}}(u,v)$ is a random variable, also when $u$ and $v$ are replaced by $\varepsilon$ and $\kappa\varepsilon$. Hence $N^{>\kappa}_{\le Q}(\varepsilon)=\sum_{i}\mathbf 1\{L_{i}\le Q\varepsilon^{2}\}R_{A_{i}}(\varepsilon,\kappa\varepsilon)$ is a random variable, and so is the number of the holes counted by $N^{>\kappa}(\varepsilon)$ whose host is a cavity. For the host $A_{\infty}$ the same criterion applies with two changes: $p_{j}\in A_{\infty}$ means that $p_{j}$ is joined, by a polygonal path with rational vertices at positive rational distance from $K$, to a rational point $z$ with $|z|>\max|B|+1$; and the component of $\{d>\varepsilon\}$ that contains $p_{j}$ must be bounded, that is, no polygonal path with rational vertices at a distance larger than $\varepsilon$ from $K$ joins $p_{j}$ to a rational point $z$ with $|z|>\max|B|+\varepsilon+1$. The sum of the two numbers is $N^{>\kappa}(\varepsilon)$.
\end{proof}

\begin{lemma}[Level sets of a distance function]\label{l:level}
Let $F\subset\R^{2}$ be nonempty and closed, and $u>0$. Then $|\{x:\dist(x,F)=u\}|=0$.
\end{lemma}

\begin{proof}
Let $E:=\{\dist(\cdot,F)=u\}$, $x\in E$, $p\in F$ with $|x-p|=u$ and $e:=(p-x)/u$. For $0<r<u$ the disc $B(x+\frac r2e,\frac r2)$ is contained in $B(x,r)$, and each of its points $y$ satisfies $|y-p|<u$, hence $y\notin E$. So $|E\cap B(x,r)|\le\frac34|B(x,r)|$ for all small $r$: no point of $E$ is a point of density one of $E$, and $|E|=0$ by the Lebesgue density theorem.
\end{proof}

\begin{proof}[Proof of Lemma~\ref{l:profile}]
(i) Monotonicity and the scaling relation are clear, and $\kappa_{D}(0)=0$ since $D$ is open. For $z\in D$ the disc $B(z,\dist(z,\partial D))$ is contained in $D$, so $\pi\dist(z,\partial D)^{2}\le|D|$; hence $\kappa_{D}(u)=1$ for $u\ge(|D|/\pi)^{1/2}$. The sets $\{z\in D:\dist(z,\partial D)\le u'\}$ decrease to $\{z\in D:\dist(z,\partial D)\le u\}$ as $u'\downarrow u$, so $\kappa_{D}$ is right-continuous; they increase to $\{z\in D:\dist(z,\partial D)<u\}$ as $u'\uparrow u$, so the jump of $\kappa_{D}$ at $u>0$ is $|\{z\in D:\dist(z,\partial D)=u\}|/|D|$, which is $0$ by Lemma~\ref{l:level}.

(ii) For $C\in\sC$ and $x\in\R^{2}$ let $f(C,x):=\dist(x,\R^{2}\setminus C)$. For rational $x$, $f(\cdot,x)=\sup\{r\in\Q_{>0}:B(x,r)\subseteq C\}$ is $\cT$-measurable (Lemma~\ref{l:cav}(f)); and $f(C,\cdot)$ is $1$-Lipschitz, so $f(C,x)=\sup_{q\in\Q^{2}}(f(C,q)-|x-q|)$ is measurable for $\cT\otimes\mathcal B(\R^{2})$. By Tonelli's theorem, $\Lambda(C,v):=|\{x\in C:\dist(x,\partial C)\le v\}|=\int\mathbf 1\{0<f(C,x)\le v\}\,dx$ is measurable for $\cT\otimes\mathcal B([0,\infty))$, and so is $|C|=\sup_{n}\Lambda(C,n)$. The lift of $\kappa(\cdot,u)$ to $\sC$ is $C\mapsto\Lambda(C,u\sqrt{|C|})/|C|$, a composition of measurable maps, invariant under translations and dilations by (i). So $\kappa(\cdot,u)$ is measurable on $\sC'$. By (i) and dominated convergence, $k$ is nondecreasing and continuous with $k(0)=0$, and $k(u)=1$ for $u\ge\pi^{-1/2}$.

(iii) Fix $z_{0}\in A_{i}$. The set $D:=L_{i}^{-1/2}(A_{i}-z_{0})$ is a unit-area representative of $\sigma_{i}$, and $d=\dist(\cdot,\partial A_{i})$ on $A_{i}$ by (IV). Hence $|\{y\in A_{i}:d(y)\le v\}|=L_{i}\,\kappa_{A_{i}}(v)=L_{i}\,\kappa_{D}(v/\sqrt{L_{i}})$ by (i), and \eqref{e:Wi} follows; if $L_{i}\le\pi s_{1}^{2}\varepsilon^{2}$ then $s_{1}t_{i}\ge\pi^{-1/2}$ and both values of $\kappa$ are $1$. Measurability: by (IV), for the cavity of a rational point the set $\{(x,\omega):x\text{ lies in that cavity}\}$ is measurable, and so is $\{(x,\omega):x\in A_{\infty}\}$; $d(x)$ is jointly continuous in $x$ and the path. By Tonelli's theorem the area of $\{x\text{ in the cavity}:d(x)\le v\}$ is jointly measurable in $(v,\omega)$, and the ranked cavities are obtained from the cavities of the rational points by a measurable reindexing (Lemma~\ref{l:cav}(d)); substituting the levels gives the assertion for $W_{i}(\varepsilon)$, and the same argument applies to $\Wout(\varepsilon)$. The sums $\Wle(\varepsilon)$ and $\Wgt(\varepsilon)$ are countable sums of random variables multiplied by indicators of events.

(iv) Since $k$ is nondecreasing, $0\le h_{Q}(s_{1},s_{2})\le\pi\,k(s_{2}Q^{-1/2})\int_{s_{1}Q^{-1/2}}^{s_{2}Q^{-1/2}}\frac{du}{u}$, which tends to $0$ as $Q\to\infty$ by (ii). The substitution $u=Q^{-1/2}w$ gives $h_{Q}(s_{1},s_{2})=\pi\int_{s_{1}}^{s_{2}}k(Q^{-1/2}w)\frac{dw}{w}$, which is continuous, and nonincreasing in $Q$.
\end{proof}

\begin{lemma}[The cavities of the path]\label{l:cav}
Let $(\xi_{n})_{n\ge1}$ be an enumeration of $\Q^{2}$ and $R_{\ast}:=\max_{[0,1]}|B|$. For $r\ge0$ and $p,q\in\R^{2}$ let $\Sigma_{r}(p,q)$ be the event that $d(p)>r$, $d(q)>r$ and $p$, $q$ lie in the same component of $\{d>r\}$; for $r=0$ this set is $\R^{2}\setminus K$.
\begin{itemize}
\item[(a)] \emph{Topology.} Every cavity lies in $\cl B(0,R_{\ast})$. For every component $A$ of $\R^{2}\setminus K$, $\partial A\subseteq K$ and $d=\dist(\cdot,\partial A)$ on $A$. The cavities are simply connected.
\item[(b)] \emph{Paths.} $\Sigma_{r}(p,q)$ holds if and only if there are a polygonal path $\Gamma$ from $p$ to $q$ with rational interior vertices and a rational $\delta>0$ with $\dist(\Gamma,K)\ge r+\delta$. So $\{(r,\omega):\Sigma_{r}(p,q)\}$ is measurable, and so are the sets $\{(x,\omega):\Sigma_{0}(x,\xi_{n})\}$ and $\{(x,\omega):x\in A_{\infty}\}$.
\item[(c)] \emph{Enumeration.} Let $E_{n}$ be the event that $\xi_{n}$ lies in a cavity that contains no $\xi_{m}$ with $m<n$, and on $E_{n}$ let $A^{(n)}$ be this cavity and $\Lambda_{n}$ its area. Then $E_{n}$ is an event, every cavity is $A^{(n)}$ for exactly one $n$, $\Lambda_{n}$ is a random variable on $E_{n}$, and $M(u)=\sum_{n}\mathbf 1_{E_{n}}\mathbf 1\{\Lambda_{n}>u\}$ is a finite random variable for every $u>0$.
\item[(d)] \emph{Ranking.} Let $\nu:=\sum_{n}\mathbf 1_{E_{n}}\in\{0,1,\dots,\infty\}$ be the number of the cavities, a random variable; $\nu=\infty$ on the event of Input~(I). Rank the cavities by nonincreasing area, and those of equal area by increasing $n$: $A_{i}=A^{(n_{i})}$ for $i\le\nu$. \emph{Convention for the absent ranks}: for $i>\nu$ there is no cavity $A_{i}$, and we put $L_{i}:=0$ and $\sigma_{i}:=\sigma_{\circ}$, the shape of a disc; every assertion on the cavity $A_{i}$ is restricted to $\{i\le\nu\}$. Then $\{L_{i}>u\}=\{M(u)\ge i\}$ for $u>0$, the sets $\{i\le\nu,\ n_{i}=n\}$ are events, and if $X_{n}$ is a random variable on $E_{n}$ for each $n$, then $X_{n_{i}}$ is a random variable on $\{i\le\nu\}$; the same holds with a measurable dependence on a parameter. For every closed rational rectangle $R$, $\{i\le\nu,\ R\subseteq A_{i}-\xi_{n_{i}}\}$ is an event; so $\sigma_{i}$, the shape of $A_{i}$ for $i\le\nu$, is a random element of $\sC'$ defined for every outcome, and $H(\sigma_{i})$ is a random variable for every measurable $H$ on $\sC'$.
\item[(e)] \emph{Ties.} On the event of Input~(I), if $(A'_{i})$ is another numbering of the cavities by nonincreasing area, with shapes $\sigma'_{i}$, then $\frac1n\sum_{i\le n}[H(\sigma'_{i})-H(\sigma_{i})]\to0$ for every bounded $H$ on $\sC'$. So Input~(II), stated in \cite{We94} for the cavities numbered by decreasing area, holds for the numbering of (d); Input~(I) involves $M$ only.
\item[(f)] \emph{Functionals.} For $C\in\sC$ and $x$ rational, $\dist(x,\R^{2}\setminus C)=\sup\{\varrho\in\Q_{>0}:B(x,\varrho)\subseteq C\}$ is $\cT$-measurable, and so are the inradius and the area of $C$. Their quotient $G$, the inradius divided by the square root of the area, is a measurable function on $\sC'$ with $0<G\le\pi^{-1/2}$, and the inradius $\sup_{A_{i}}d$ of the cavity $A_{i}$ is $G(\sigma_{i})\sqrt{L_{i}}$.
\end{itemize}
\end{lemma}

\begin{proof}
(a) The complement of $\cl B(0,R_{\ast})$ is connected, unbounded and disjoint from $K$, so it lies in $A_{\infty}$. Let $A$ be a component of the open set $\R^{2}\setminus K$. A point of $\partial A\setminus K$ would lie in a component $A'$ of $\R^{2}\setminus K$, which is open and so meets $A$; then $A'=A$, although the open set $A$ contains none of its boundary points. So $\partial A\subseteq K$, and $\dist(y,\partial A)\ge d(y)$ for $y\in A$. Conversely let $p\in K$ with $|p-y|=d(y)$. The segment from $y$ to $p$, without $p$, lies in $B(y,d(y))$, a connected subset of $\R^{2}\setminus K$ that contains $y$, hence in $A$; so $p\in\cl A\setminus A=\partial A$ and $\dist(y,\partial A)\le d(y)$. Let now $A$ be a cavity. For every other component $A'$ of $\R^{2}\setminus K$, the set $\cl{A'}$ is connected and meets $K$, because $\partial A'$ is nonempty and contained in $K$; and $K$ is connected. So $\R^{2}\setminus A$, the union of $K$ and of these closures, is connected, and it is unbounded. Hence the complement of $A$ in the Riemann sphere is connected, and $A$ is simply connected \cite[Theorem~13.11]{Ru87}.

(b) The condition is sufficient, $\Gamma$ being a connected subset of $\{d>r\}$. Conversely, a component of the open set $\{d>r\}$ is polygonally connected. Let $\Gamma_{0}$ be a polygonal path in it from $p$ to $q$, and $\delta_{0}:=\dist(\Gamma_{0},K)-r>0$, by compactness. Move each interior vertex by less than $\delta_{0}/2$ to a rational point; every point of the new path $\Gamma$ is within $\delta_{0}/2$ of $\Gamma_{0}$, because $|((1-t)a'+tb')-((1-t)a+tb)|\le\max(|a-a'|,|b-b'|)$. So $\dist(\Gamma,K)\ge r+\delta_{0}/2$. For a fixed $\Gamma$, the map $\omega\mapsto\dist(\Gamma,K)$ is continuous for the uniform norm on the paths, so $\{(r,\omega):\dist(\Gamma,K)\ge r+\delta\}$ is closed, and $\{(r,\omega):\Sigma_{r}(p,q)\}$ is a countable union of such sets. Next, $\Sigma_{0}(x,\xi_{n})$ holds if and only if there are a rational point $q$ and a rational $\varrho$ with $|x-q|<\varrho<d(q)$ and $\Sigma_{0}(q,\xi_{n})$, the disc $B(q,d(q))$ being a connected subset of $\R^{2}\setminus K$; this is measurable in $(x,\omega)$. Likewise $x\in A_{\infty}$ if and only if there are such $q$, $\varrho$ and an integer $k>R_{\ast}+1$ with $\Sigma_{0}(q,(k,0))$, by (a).

(c) $E_{n}$ is the intersection of $\{d(\xi_{n})>0\}$, of the complement of $\{\xi_{n}\in A_{\infty}\}$ and of the complements of the events $\Sigma_{0}(\xi_{m},\xi_{n})$, $m<n$; these are events by (b). A cavity is open and not empty, so it contains rational points, and it is $A^{(n)}$ exactly for the least index $n$ of these. By (b) and Tonelli's theorem, $\Lambda_{n}=\int\mathbf 1\{\Sigma_{0}(x,\xi_{n})\}\,dx$ is a random variable. By (a) the cavities are disjoint subsets of $\cl B(0,R_{\ast})$, so fewer than $\pi R_{\ast}^{2}/u$ of them have an area larger than $u$.

(d) $\nu$ is a countable sum of indicators of events, and $M(u)\to\infty$ as $u\downarrow0$ on the event of Input~(I). For $u>0$, $L_{i}>u$ if and only if at least $i$ cavities have an area larger than $u$, also at an absent rank, where both sides fail. On $\{i\le\nu\}$ define $n_{i}$ recursively as the least $n\notin\{n_{1},\dots,n_{i-1}\}$ with $E_{n}$ and $\Lambda_{n}=L_{i}$; by induction $\{i\le\nu,\ n_{i}=n\}$ is an event, and $X_{n_{i}}=\sum_{n}X_{n}\mathbf 1\{n_{i}=n\}$ there. Let $R$ be a closed rational rectangle and $c$ one of its corners. On $E_{n}$, the set $R+\xi_{n}$ is contained in $A^{(n)}$ if and only if $\dist(R+\xi_{n},K)>0$ and $\Sigma_{0}(c+\xi_{n},\xi_{n})$, a connected set disjoint from $K$ lying in one component; so $\{R\subseteq A^{(n)}-\xi_{n}\}$ is an event. By (a), $A^{(n)}-\xi_{n}$ belongs to $\sC$; it is therefore a random element of $(\sC,\cT)$ on $E_{n}$, its class in $\sC'$ is a random element of $\sC'$ there, and so is $\sigma_{i}$ on $\{i\le\nu\}$, by the reindexing; on the complementary event $\sigma_{i}$ is constant. No measurable choice of a representative of unit area is needed.

(e) Let $u:=L_{n}$ and let $n'\le n\le n''$ be the first and the last rank of the cavities of area $u$, in either numbering. Then $M(u)=n'-1$ and $M(u')\ge n''$ for every $u'<u$. As $n\to\infty$, $u\to0$ and $n'\to\infty$. By Input~(I), $M((1-\eta)u)/M(u)\to(1-\eta)^{-1}$ as $u\downarrow0$, for every $\eta\in(0,1)$; so
\[
1\ \le\ \frac{n''}{n'}\ \le\ \frac{M((1-\eta)u)}{M(u)+1},\qquad\limsup_{n\to\infty}\frac{n''}{n'}\ \le\ \frac1{1-\eta},
\]
hence $n''/n'\to1$, and the group of the rank $n$ has $n''-n'+1=o(n)$ elements. The two numberings have the same set of the first $n'-1$ cavities and the same set of the first $n''$, so
\[
\Bigl|\frac1n\sum_{i\le n}\bigl[H(\sigma'_{i})-H(\sigma_{i})\bigr]\Bigr|\ \le\ \frac{2\sup|H|}{n}\,(n''-n'+1)\ \longrightarrow\ 0 .
\]
This holds pathwise and does not require that ties have probability zero. For a measurable $H$, the event of Input~(II) for the numbering of (d) contains the intersection of the event of Input~(I) with Werner's event for $H$.

(f) The open disc $B(x,\varrho)$ is the union of the closed rational rectangles that it contains, so $\{B(x,\varrho)\subseteq C\}$ is in $\cT$. The inradius of $C$ is the supremum of $\dist(x,\R^{2}\setminus C)$ over the rational $x$, and the area is measurable by the proof of Lemma~\ref{l:profile}(ii). Both are invariant under translations, and $G$ is invariant under dilations as well; a function on $\sC'$ whose lift to $\sC$ is $\cT$-measurable is measurable. A disc of radius the inradius has an area at most that of $C$. The last assertion follows from (a), since $A_{i}$ is the image of a unit-area representative of $\sigma_{i}$ under a dilation of ratio $\sqrt{L_{i}}$ and a translation.
\end{proof}

\begin{proof}[Proof of Proposition~\ref{p:inr}]
Let $\Phi(q):=\cL(G>q)$, a nonincreasing function that vanishes on $[\pi^{-1/2},\infty)$; by Tonelli's theorem $\int_{\tau}^{\infty}2t\,\Phi(t)\,dt=\int(G^{2}-\tau^{2})_{+}d\cL$ for $\tau\ge0$. By Lemma~\ref{l:cav}(a),(f), the inradius of $A_{i}$ is $\sup_{A_{i}}d=G(\sigma_{i})\sqrt{L_{i}}$, so $\Nin(\varepsilon)=\#\{i:G(\sigma_{i})>t_{i}\}$. Fix an outcome in $\Ofg$, $Q>0$ and $\theta>0$, and let $q_{j}:=Q^{-1/2}(1+\theta)^{j}$, $j\in\mathbb{Z}$, and $J_{j}(\varepsilon):=\{i:q_{j}\le t_{i}<q_{j+1}\}$, $j\ge0$; only finitely many $j$ have $q_{j}<\pi^{-1/2}$. Choose rational numbers $u_{j}^{-}\in[q_{j-1},q_{j}]$ and $u_{j}^{+}\in[q_{j+1},q_{j+2}]$. For $i\in J_{j}(\varepsilon)$,
\[
\mathbf 1\{G(\sigma_{i})>u_{j}^{+}\}\ \le\ \mathbf 1\{G(\sigma_{i})>t_{i}\}\ \le\ \mathbf 1\{G(\sigma_{i})>u_{j}^{-}\},
\]
and by Input~(II) and Lemma~\ref{l:block}, $a_{\varepsilon}^{-1}\#\{i\in J_{j}(\varepsilon):G(\sigma_{i})>u\}\to(q_{j+1}^{2}-q_{j}^{2})\Phi(u)$ for rational $u$. So the lower and the upper limits of $a_{\varepsilon}^{-1}\#\{i:t_{i}\ge Q^{-1/2},\ G(\sigma_{i})>t_{i}\}$ lie between
\begin{align*}
\sum_{j\ge0}(q_{j+1}^{2}-q_{j}^{2})\,\Phi(q_{j+2})\ &\ge\ (1+\theta)^{-4}\int_{q_{2}}^{\infty}2t\,\Phi(t)\,dt\qquad\text{and}\\
\sum_{j\ge0}(q_{j+1}^{2}-q_{j}^{2})\,\Phi(q_{j-1})\ &\le\ (1+\theta)^{4}\int_{q_{-2}}^{\infty}2t\,\Phi(t)\,dt,
\end{align*}
because $q_{j+1}^{2}-q_{j}^{2}=(1+\theta)^{\mp4}(q_{j+1\pm2}^{2}-q_{j\pm2}^{2})$ and $\Phi$ is nonincreasing. Let $\theta\downarrow0$: the limit is $\int_{Q^{-1/2}}^{\infty}2t\,\Phi(t)\,dt=\int(G^{2}-Q^{-1})_{+}d\cL$, and $a_{\varepsilon}b_{\varepsilon}=\frac\pi2$. This is the second statement, the condition $t_{i}\ge Q^{-1/2}$ being $L_{i}\le Q\varepsilon^{2}$. The other cavities are $M(Q\varepsilon^{2})$ in number, and $M(Q\varepsilon^{2})/a_{\varepsilon}\to Q^{-1}$ by the first step of the proof of Lemma~\ref{l:block}; let $Q\to\infty$. Finally $G>0$ and $\pi G^{2}\le1$ give $0<\cin\le\frac12$. \emph{In $L^{2}$}: a cavity of inradius larger than $\varepsilon$ contains a hole at the level $\varepsilon/2$ of depth larger than $\varepsilon$, and distinct cavities contain distinct holes; so $\Nin(\varepsilon)\le N(\varepsilon;\frac12,1)$, which converges in $L^{2}$ after normalisation, by Theorem~\ref{t:gap}(a).
\end{proof}

\begin{proof}[Proof of Lemma~\ref{l:log}]
Almost surely $X$ does not visit $y$. Write $X_{t}-y=\varrho_{0}\exp(U_{t}+i\Theta_{t})$ with $\Theta$ continuous. The process $U+i\Theta$ is a conformal local martingale, so by L\'evy's theorem it is $\beta(A_{t})$ for a complex Brownian motion $\beta$ started at $h_{z}+i\Theta_{0}$ and the continuous increasing clock $A_{t}=\int_{0}^{t}|X_{r}-y|^{-2}dr$; $T_{0}$ corresponds to the hitting time $S$ of the imaginary axis by $\beta$, which depends on its real part only. (a) Given $S$, $\operatorname{Im}\beta_{S}-\Theta_{0}$ is centred Gaussian of variance $S$, and $S$ is the hitting time of $0$ by a linear Brownian motion started at $h_{z}$; so $\Theta_{T_{0}}-\Theta_{0}$ has the Cauchy density $\frac1\pi h_{z}/(h_{z}^{2}+x^{2})$. On the circle its density at $x\in[-\pi,\pi]\setminus\{0\}$ is at most $\frac{h_{z}}{\pi}\sum_{k\in\Z}(x+2\pi k)^{-2}=\frac{h_{z}}{\pi}(2\sin\frac x2)^{-2}\le\frac\pi4\,h_{z}/x^{2}$. It is the Poisson kernel $\frac1{2\pi}(1-\varrho^{2})/(1-2\varrho\cos x+\varrho^{2})$ with $\varrho=e^{-h_{z}}$, whose maximum is $\frac1{2\pi}\coth\frac{h_{z}}2\le\frac1{2\pi}(1+2/h_{z})$; and for $|x|\ge\frac12$ its denominator is at least $\sin^{2}\frac12>0.22$ and its numerator at most $1$. (b) On the event $\{\tau<T_{0},\ \hgt(X_{\tau})\le h\}$, by the strong Markov property and (a) for the path after $\tau$, the conditional probability that $|\Theta_{T_{0}}-\Theta_{\tau}|\le h$ is $\frac2\pi\arctan(h/\hgt(X_{\tau}))\ge\frac12$, and on that event $\dir(X_{T_{0}})\in I^{+h}$ if $\dir(X_{\tau})\in I$.
\end{proof}

\begin{proof}[Proof of Lemma~\ref{l:sums}]
The arcs have a length at least $w/(1+w/2\pi)\ge0.86w$. (i) The arcs $I^{+}$ that contain a direction are those of the partition that meet an arc of length $2h\le2w$, at most five. So $\sum_{I}|I^{+}|\le5\cdot2\pi$ and $\sum_{I}2\int_{I^{+}}p_{z}\le10$. (ii) For such $I$ at the distance $d\ge\Delta_{0}$ from $I_{0}$, the gap is $d-\max(h_{0},h)\ge d/2$, because $h\le w\le\Delta_{0}/2$ and $h_{0}\le\Delta_{0}/2$; so $\btr\le2h_{0}\cdot3w\cdot4d^{-2}=24h_{0}w/d^{2}$. On each side of $I_{0}$ the distances are at least $\Delta_{0}+0.86\,nw$, $n\ge0$, and $\sum_{n}w(\Delta_{0}+0.86nw)^{-2}\le w\Delta_{0}^{-2}+1.17\Delta_{0}^{-1}\le1.67/\Delta_{0}$. The two sides give $48\cdot1.67\,h_{0}/\Delta_{0}$. (iii) An arc of length $\omega$ contains at most $1.17\,\omega/w+2$ arcs of the partition, each with $\btr\le24h_{0}w/\Delta_{0}^{2}$.
\end{proof}

\end{document}